\pdfoutput=1
\documentclass[reqno]{amsart}

\usepackage{amsmath,amssymb,amsthm,amsfonts,enumerate,enumitem}
\usepackage{dsfont}
\usepackage[all]{xy}
\usepackage[T1]{fontenc}
\usepackage{tikz}
\usepackage{pgfplots}
\pgfplotsset{compat=1.15}
\usepackage{mathrsfs}
\usetikzlibrary{arrows}
\usetikzlibrary{positioning}

\usepackage[margin=1in]{geometry}

\usepackage[hypertexnames=false,colorlinks=true,linkcolor=blue,citecolor=blue,urlcolor=blue]{hyperref}
\usepackage{cleveref}

\theoremstyle{plain}
\newtheorem{theorem}{Theorem}[section]

\newtheorem{corollary}[theorem]{Corollary}
\AtBeginEnvironment{corollary}{\crefalias{theorem}{corollary}}

\newtheorem{proposition}[theorem]{Proposition}
\AtBeginEnvironment{proposition}{\crefalias{theorem}{proposition}}

\newtheorem{lemma}[theorem]{Lemma}
\AtBeginEnvironment{lemma}{\crefalias{theorem}{lemma}}

\theoremstyle{definition}
\newtheorem{definition}[theorem]{Definition}
\AtBeginEnvironment{definition}{\crefalias{theorem}{definition}}

\newtheorem{remark}[theorem]{Remark}
\AtBeginEnvironment{remark}{\crefalias{theorem}{remark}}

\newtheorem{example}[theorem]{Example}
\AtBeginEnvironment{example}{\crefalias{theorem}{example}}

\crefrangeformat{equation}{(#3#1#4)--(#5#2#6)}

\crefname{theorem}{Theorem}{Theorems}
\crefname{lemma}{Lemma}{Lemmas}
\crefname{corollary}{Corollary}{Corollaries}
\crefname{proposition}{Proposition}{Propositions}
\crefname{definition}{Definition}{Definitions}
\crefname{example}{Example}{Examples}
\crefname{remark}{Remark}{Remarks}
\crefname{conjecture}{Conjecture}{Conjectures}
\crefname{section}{Section}{Sections}
\crefname{equation}{}{}
\crefname{enumi}{}{}
\crefname{subsection}{Subsection}{Subsections}

\DeclareMathOperator{\Aut}{Aut}
\DeclareMathOperator{\HAut}{HAut}

\DeclareMathOperator{\End}{End}

\DeclareMathOperator{\Span}{Span}

\DeclareMathOperator{\Der}{Der}
\DeclareMathOperator{\IDer}{IDer}
\DeclareMathOperator{\hoch}{HH}

\newcommand{\ve}{\varepsilon}
\newcommand{\e}{\epsilon}

\newcommand{\af}{\alpha}

\newcommand{\lb}{\lambda}
\newcommand{\Lb}{\Lambda}
\newcommand{\gm}{\gamma}
\newcommand{\vf}{\varphi}
\newcommand{\vr}{\varrho}

\newcommand{\dl}{\delta}
\newcommand{\Dl}{\Delta}

\newcommand{\sg}{\sigma}

\newcommand{\NN}{\mathds{N}}
\newcommand{\CC}{\mathds{C}}
\newcommand{\ZZ}{\mathds{Z}}

\newcommand{\m}{{}^{-1}}
\newcommand{\sst}{\subseteq}
\newcommand{\impl}{\Rightarrow}
\newcommand{\gen}[1]{\langle #1\rangle}

\newcommand{\ol}{\overline}
\newcommand{\ot}{\otimes}

\newcommand{\pe}{\preceq}
\newcommand{\npe}{\npreceq}

\newcommand{\id}{\mathrm{id}}
\renewcommand{\iff}{\Leftrightarrow}
\newcommand{\dett}[1][_q(n)]{{\operatorname{det}#1}}
\newcommand{\detm}[1][_q(n)]{{\operatorname{DET}#1}}
\newcommand{\de}[1][_q(2)]{{\operatorname{det}#1}}

\begin{document}
	\title[Quantum incidence algebras]{Quantum incidence algebras}	
	\author{\'Erica Z. Fornaroli}
	\address{Departamento de Matem\'atica, Universidade Estadual de Maring\'a, Maring\'a, PR, CEP: 87020--900, Brazil}
	\email{ezancanella@uem.br}
	
	\author{Mykola Khrypchenko}
	\address{Departamento de Matem\'atica, Universidade Federal de Santa Catarina,  Campus Trindade, Florian\'opolis, SC, CEP: 88040--900, Brazil}
	\email{nskhripchenko@gmail.com}
	
	\author{Ednei A. Santulo Jr.}
	\address{Departamento de Matem\'atica, Universidade Estadual de Maring\'a, Maring\'a, PR, CEP: 87020--900, Brazil}
	\email{easjunior@uem.br}
	
    
	
	\begin{abstract}
		We introduce a new construction of quantum incidence algebras associated with finite posets, based on two natural actions on a quantum affine space, one from the left and the other from the right. This construction does not require an involution on the underlying poset. We characterize the occurrence of zero-product relations in the defining presentation and therefore focus on the case where the poset is a chain. The resulting quantum upper triangular matrix algebra $T_q(n)$ is an iterated Ore extension, with a Poincaré--Birkhoff--Witt type basis, and a domain. We also prove that it is isomorphic, as a bialgebra, to a quotient of the Faddeev--Reshetikhin--Takhtajan quantum matrix algebra. We construct two associated Hopf algebras, $UT_q(n)$ and $ST_q(n)$, identifying them as quotients of the quantum general linear group. In the case $n=2$, we characterize the derivations and automorphisms of these algebras and classify their Hopf $*$-algebra structures. 
	\end{abstract}
	
	\maketitle
	
	\tableofcontents
	
	\section*{Introduction}

Quantum matrix algebras are among the fundamental objects in the theory of quantum groups. They provide noncommutative deformations of coordinate algebras of matrix spaces and algebraic groups, while retaining much of the structure of their classical counterparts. An example is the quantum matrix algebra $M_q(n)$, introduced through the Faddeev--Reshetikhin--Takhtajan (FRT) construction, which carries a natural bialgebra structure induced by matrix multiplication; see, for instance, \cite{Faddeev-Reshetikhin-Takhtadzhan89,Takeuchi90,Kassel}. Various quotients and localizations of quantum matrix algebras give rise to quantum analogues of important matrix subgroups and monoids. In particular, the upper triangular matrix algebra and its group of invertible elements are natural objects to consider in this context.

Incidence algebras of finite posets provide another important class of algebras related to upper triangular matrices. Indeed, given a finite poset $P$, its incidence algebra can be realized as a subalgebra of the algebra of upper triangular matrices after choosing a linear extension of the order on $P$. This connection suggests the problem of constructing quantum analogues of incidence algebras, with the aim of preserving not only their algebraic structure but also the coalgebraic structure arising from the underlying poset. The present paper is devoted to this problem.

In our previous paper \cite{FKLS}, we proposed a quantization of the algebra of upper triangular matrices by requiring suitable transformations of a uniparameter quantum affine space to preserve its defining relations. A key ingredient in that construction was the natural involution
$$\{1,\ldots,n\}\to\{1,\ldots,n\},
\quad i\mapsto n+1-i,$$
which induces the reflection across the antidiagonal on the set of upper triangular matrix entries. In particular, the second family of transformations considered there was obtained from the first one through this reflection. Although this approach is natural for a totally ordered set, it relies on a symmetry that need not be available for an arbitrary finite poset: a general poset does not necessarily admit an involution.

The construction developed here avoids this restriction altogether. Rather than using an involution on the underlying set, we consider two transformations corresponding to a left action on a column of variables and a right action on the corresponding row. More precisely, let $K$ be a field, $(P,\preceq)$ a finite poset with $|P|=n$, and let $A_n(q)$ be the uniparameter quantum affine $K$-space generated by $x_i$, $i\in P$. For noncommuting variables $a_{ij}$, indexed by comparable pairs $i\preceq j$, we consider
$$x'_i=\sum_{i\preceq j}a_{ij}\otimes x_j,
\quad
x''_i=\sum_{j\preceq i}x_j\otimes a_{ji}.$$
We require both families $(x'_i)_{i\in P}$ and $(x''_i)_{i\in P}$ to satisfy the same commutation relations as the original generators of $A_n(q)$. The resulting compatibility conditions determine an algebra which we call the \emph{quantum incidence algebra} $I_q(P)$ (\cref{def-qinc}). Thus, the present approach is intrinsically independent of any involution or other symmetry of the poset and applies to arbitrary finite posets.

However, for general posets, the defining relations can include zero-product relations between certain generators. We establish a combinatorial characterization of when such relations are absent: this happens precisely when every connected component of the poset is a chain and the distinct connected components are uniformly ordered with respect to the chosen linear extension (\cref{no-relations-prod=0}). In particular, no zero-product relations occur when $P$ itself is a chain. Since the presence of these additional relations leads to a substantially different algebraic situation, in this paper we concentrate on the case in which $P$ is a chain. A systematic investigation of the general case, including the algebras with zero-product relations, is left for future work.

When $P=\{1,\ldots,n\}$ with its usual linear order, we write $T_q(n)$ for the resulting quantum incidence algebra. One of our first results is an explicit presentation of $T_q(n)$ (\cref{relations-in-T_q(n)}), together with a description of its algebraic structure. In particular, we prove that $T_q(n)$ is an iterated Ore extension (\cref{T_q(n)-is-iterated-Ore-extension}) with a Poincaré--Birkhoff--Witt type basis. Consequently, $T_q(n)$ is a domain (\cref{basis_T_q(n)}). We also show that it is isomorphic, as a bialgebra, to the quotient of the standard quantum matrix algebra $M_q(n)$ by the ideal generated by the entries below the main diagonal (\cref{bialgebra_isomorphism}). This identifies the present construction with the natural upper triangular quotient of the FRT quantum matrix algebra, and distinguishes it from the reflection-based quantization studied in \cite{FKLS}. Furthermore, we compute the center of $T_q(n)$ when $q$ is not a root of unity, showing that it is generated by the product of the diagonal entries (\cref{center_T_q(n)}).

By inverting this diagonal product, we obtain an algebra $UT_q(n)$ (\cref{def-UTqn}), which we prove to be a Hopf algebra. More precisely, $UT_q(n)$ is isomorphic to the quotient of the standard quantum general linear group $GL_q(n)$ by the Hopf ideal generated by the entries below the main diagonal (\cref{cor:delta-epsilon-S-on-UT}). We also consider the quotient $ST_q(n)$ obtained by imposing the relation that the diagonal product is equal to $1$ (\cref{def-STqn}). We show that this quotient is again a Hopf algebra and that it can be equivalently obtained directly from $T_q(n)$ by imposing the same relation (\cref{T_q(n)-over-(det-1)-cong-ST_q(n)}). These constructions provide quantum analogues of the monoid of upper triangular matrices, the group of invertible upper triangular matrices, and the corresponding special upper triangular group.

The remaining sections are devoted to a more detailed study of these algebras in the smallest nontrivial dimension, namely $n=2$. Assuming throughout this study that $q$ is not a root of unity whenever required, we first investigate the derivations of $T_q(2)$, $UT_q(2)$ and $ST_q(2)$. We obtain explicit decompositions of their $K$-spaces of derivations into inner derivations and complementary summands generated by natural derivations. As a consequence, we determine the corresponding first Hochschild cohomology groups. In particular, $\hoch^1(T_q(2))$ and $\hoch^1(UT_q(2))$ are free modules of rank three over the centers of the respective algebras, whereas $\hoch^1(ST_q(2))$ is two-dimensional over $K$ (\cref{D_ij-and-E-for-T_q(2),Der(ST_q(2))-decomp,teo-Der-UTq2}).

We next determine the automorphism groups of $T_q(2)$, $UT_q(2)$ and $ST_q(2)$, as well as their subgroups of bialgebra or Hopf algebra automorphisms. In the first case, every automorphism is diagonal, so that $\Aut(T_q(2))\cong (K^*)^3$ (\cref{T:aut:Tq2}). For $UT_q(2)$, we obtain a semidirect product description of the full automorphism group as $\mathcal G\rtimes\mathds Z_2$, where $\mathcal G$ is an explicitly described subgroup (\cref{Aut(UT_q(2))-cong-G-rtimes-<rho>}). We also determine its Hopf automorphism group, which is isomorphic to $K^*\times\mathds Z_2$ (\cref{Hopf-aut-UT_q(2)}). Finally, for $ST_q(2)$, we describe the full automorphism group (\cref{Aut(ST_q(2))-cong-G_1}) and show that its Hopf automorphism group is isomorphic to $K^*$ (\cref{Hopf-aut-ST_q(2)}).

In the last section, we classify Hopf $*$-algebra structures on $UT_q(2)$ and $ST_q(2)$, assuming that $K$ is endowed with a nontrivial involution. We establish that the existence of such structures is characterized by the unitarity of the deformation parameter $q$. For $UT_q(2)$, when $q$ is not a root of unity, we obtain two distinct families of Hopf $*$-structures and determine when the members of these families are isomorphic (\cref{teo-Hopf-UTq2}). For $ST_q(2)$, we obtain a single family of Hopf $*$-structures and describe their isomorphism classes in the generic case (\cref{teo-Hopf-STq2}). In particular, over the complex numbers with the usual complex conjugation, these results yield exactly two isomorphism classes for $UT_q(2)$ (\cref{complex-UTqn}) and one for $ST_q(2)$, under the corresponding genericity assumptions (\cref{complex-STqn}).
	
\section{Preliminaries}\label{sec-prelim}

Throughout the paper, $K$ will denote a field and $K^*$ its multiplicative group of units. The word ``algebra'' will mean an associative unital algebra over $K$. All homomorphisms and tensor products will be considered over $K$. Let $A$ be an algebra. We will use the notation $Z(A)$ for the center of $A$, $\Aut(A)$ for its automorphism group, $\Der(A)$ for its Lie algebra of derivations, $\IDer(A)$ for the ideal of inner derivations and $\hoch^k(A)$ for the $k$-th Hochschild cohomology group of $A$. So, in particular, $\hoch^0(A)=Z(A)$ and $\hoch^1(A)=\Der(A)/\IDer(A)$. If $A$ is a Hopf algebra, then $\HAut(A)$ will mean the subgroup of $\Aut(A)$ consisting of Hopf algebra automorphisms of $A$.
	
Given a set $X=\{x_i: i\in I\}$, the free algebra over $X$ will be denoted by $K\gen{X}$ or $K\gen{x_i: i\in I}$. The identity map on a set $S$ is written as $\id_S$ or $\id$, if the set $S$ is clear from the context. We denote by $\ZZ$ the set of integers and by $\NN$ the set of nonnegative integers.
	
Recall that a (multiparameter) \textit{quantum affine $K$-space}~\cite{Alev-Chamarie} of dimension $n$ is the quotient of $K\gen{x_1,\dots,x_n}$ by the relations 
	\begin{align*}
		x_ix_j=q_{ij}x_jx_i,\ 1\le i,j\le n,
	\end{align*}
where $Q:=(q_{ij})_{i,j=1}^n\in (K^*)^{n^2}$, $q_{ii}=1$ for all $1\le i\le n$ and $q_{ji}=q\m_{ij}$ for all $1\le i\ne j\le n$. We denote this algebra by $A_n(Q)$. When $q_{ij}=q$ for all $i>j$, we write $A_n(q)$ instead of $A_n(Q)$.
	
\begin{remark}
	Observe that $A_n(Q)$ is isomorphic to the iterated Ore extension $K[x_1][x_2;\sg_2 ]\dots[x_n;\sg_n]$, where $\sg_i$ is the algebra automorphism given by $\sg_i(x_j)=q_{ij}x_j$ for all $1\le j<i\le n$. In particular, $A_n(Q)$ is a Noetherian domain with $K$-basis formed by the monomials $x^\nu:=x_1^{\nu_1}\cdots x_n^{\nu_n}$, where $\nu\in\NN^n$. Moreover, $A_n(Q)$ is a $\ZZ^n$-graded algebra whose homogeneous components are $A_n(Q)_\nu=\Span_K\{x^\nu\}$, whenever $\nu\in\NN^n$, and $A_n(Q)_\nu=\{0\}$, otherwise.
\end{remark}
	
\section{Quantum incidence algebra $I_q(P)$}\label{sec-Quantum-IqP}
	
Let $(P,\pe)$ be a finite poset with $|P|=n$. Without loss of generality we can take $P=\{1,\dots,n\}$ with $i\pe j\impl i\le j$ for $i,j\in P$, where $\le$ is the natural order on $\{1,\dots,n\}$. 
	
Let $a_{ij}$, $i\pe j$, be variables. Fix $q\in K^*$ and consider the algebras $K\gen{a_{ij}:i,j\in P,i\pe j}\otimes_K A_n(q)$ and $A_n(q)\otimes_K K\gen{a_{ij}:i,j\in P,i\pe j}$.
For all $i\in P$, define 
\begin{align*}
		x'_i=\sum_{i\pe j}a_{ij}\otimes x_j
		\text{ and }
		x''_i=\sum_{j\pe i}x_j\otimes a_{ji}.
\end{align*}
	
\begin{lemma}\label{relations-in-I_q(n)}
	Assume that $q^4\ne 1$. One has
		$x'_jx'_i=qx'_ix'_j$ and $x''_jx''_i=qx''_ix''_j$, $1\le i<j\le n$,
		if and only if
	\begin{align}
			a_{jk}a_{ik}&=qa_{ik}a_{jk},&& i<j\text{ and } i,j\pe k,\label{a_jka_ik=qa_ika_jk}\\
			a_{kj}a_{ki}&=qa_{ki}a_{kj},&& i<j\text{ and }k\pe i,j,\label{a_kja_ki=qa_kia_kj}\\
			a_{jl}a_{ik}&=a_{ik}a_{jl},&& i<j,\ k<l,\ i\pe k,\ j\pe l\text{ and either }i\npe l\text{ or }j\npe k,\label{a_jla_ik=a_ika_jl}\\
			a_{jk}a_{il}&=a_{il}a_{jk}=0,&& i<j,\ k<l,\ i\pe l,\ j\pe k\text{ and either }i\npe k\text{ or }j\npe l,\label{a_jka_il=a_ila_jk=0}\\
			a_{jk}a_{il}&=a_{il}a_{jk},&& i<j,\ k<l,\ i,j\pe k\text{ and }i,j\pe l,\label{a_jka_il=a_ila_jk}\\
			a_{ik}a_{jl}-a_{jl}a_{ik}&=(q\m-q)a_{jk}a_{il},&& i<j,\ k<l,\ i,j\pe k\text{ and }i,j\pe l.\label{a_ika_jl-a_jla_ik=(q-inv-q)a_jka_il}
	\end{align}
\end{lemma}
\begin{proof}
		Let $i<j$. We have $x'_i=\sum_{i\pe k} a_{ik}\ot x_k$ and $x'_j=\sum_{j\pe l} a_{jl}\ot x_l$, so
		\begin{align*}
			x'_ix'_j&=\sum_{i\pe k}\sum_{j\pe l}a_{ik}a_{jl}\ot x_kx_l\\
			&=\sum_{i,j\pe k}a_{ik}a_{jk}\ot x_k^2+\sum_{i\pe k<l,\ j\pe l}a_{ik}a_{jl}\ot x_kx_l+\sum_{j\pe l<k,\ i\pe k}a_{ik}a_{jl}\ot x_kx_l\\
			&=\sum_{i,j\pe k}a_{ik}a_{jk}\ot x_k^2+\sum_{i\pe k<l,\ j\pe l}a_{ik}a_{jl}\ot x_kx_l+\sum_{j\pe l<k,\ i\pe k}qa_{ik}a_{jl}\ot x_lx_k\\
			&=\sum_{i,j\pe k}a_{ik}a_{jk}\ot x_k^2+\sum_{i\pe k<l,\ j\pe l}a_{ik}a_{jl}\ot x_kx_l+\sum_{j\pe k<l,\ i\pe l}qa_{il}a_{jk}\ot x_kx_l\\
			&=\sum_{i,j\pe k}a_{ik}a_{jk}\ot x_k^2+\sum_{i,j\pe k<l,\ i,j\pe l}(a_{ik}a_{jl}+qa_{il}a_{jk})\ot x_kx_l\\
			&\quad+\sum_{i\pe k<l,\ j\pe l\text{ and either }j\npe k\text{ or }i\npe l}a_{ik}a_{jl}\ot x_kx_l+\sum_{j\pe k<l,\ i\pe l\text{ and either } i\npe k\text{ or }j\npe l}qa_{il}a_{jk}\ot x_kx_l.
		\end{align*}
		Similarly,
		\begin{align*}
			x'_jx'_i&=\sum_{i\pe k}\sum_{j\pe l}a_{jl}a_{ik}\ot x_lx_k\\
			&=\sum_{i,j\pe k}a_{jk}a_{ik}\ot x_k^2+\sum_{i\pe k<l,\ j\pe l}a_{jl}a_{ik}\ot x_lx_k+\sum_{j\pe l<k,\ i\pe k}a_{jl}a_{ik}\ot x_lx_k\\
			&=\sum_{i,j\pe k}a_{jk}a_{ik}\ot x_k^2+\sum_{i\pe k<l,\ j\pe l}qa_{jl}a_{ik}\ot x_kx_l+\sum_{j\pe l<k,\ i\pe k}a_{jl}a_{ik}\ot x_lx_k\\
			&=\sum_{i,j\pe k}a_{jk}a_{ik}\ot x_k^2+\sum_{i\pe k<l,\ j\pe l}qa_{jl}a_{ik}\ot x_kx_l+\sum_{j\pe k<l,\ i\pe l}a_{jk}a_{il}\ot x_kx_l\\
			&=\sum_{i,j\pe k}a_{jk}a_{ik}\ot x_k^2+\sum_{i,j\pe k<l,\ i,j\pe l}(qa_{jl}a_{ik}+a_{jk}a_{il})\ot x_kx_l\\
			&\quad+\sum_{i\pe k<l,\ j\pe l\text{ and either }j\npe k\text{ or }i\npe l}qa_{jl}a_{ik}\ot x_kx_l+\sum_{j\pe k<l,\ i\pe l\text{ and either }i\npe k\text{ or }j\npe l}a_{jk}a_{il}\ot x_kx_l.
		\end{align*}
		Thus, $x'_jx'_i=qx'_ix'_j$ if and only if 
		\begin{align}
				a_{jk}a_{ik}&=qa_{ik}a_{jk},&& i<j\text{ and } i,j\pe k,\notag\\
				a_{jl}a_{ik}&=a_{ik}a_{jl},&& i<j,\ k<l,\ i\pe k,\ j\pe l\text{ and either }i\npe l\text{ or }j\npe k,\label{a_jla_ik=a_ika_jl-temp}\\
				a_{jk}a_{il}&=q^2a_{il}a_{jk},&& i<j,\ k<l,\ i\pe l,\ j\pe k\text{ and either }i\npe k\text{ or }j\npe l,\label{a_jka_il=q^2a_ila_jk-temp}\\
				a_{ik}a_{jl}-a_{jl}a_{ik}&=q\m a_{jk}a_{il}-qa_{il}a_{jk},&& i<j,\ k<l,\ i,j\pe k\text{ and }i,j\pe l.\label{a_ika_jl-a_jla_ik=q-inv.a_jka_il-qa_ila_jk-temp}
		\end{align}

		Now consider $x''_i=\sum_{k\pe i}x_k\otimes a_{ki}$ and $x''_j=\sum_{l\pe j}x_l\otimes a_{lj}$. Then
		\begin{align*}
			x''_ix''_j&=\sum_{k\pe i}\sum_{l\pe j}x_kx_l\ot a_{ki}a_{lj}\\
			&=\sum_{k\pe i,j}x_k^2\ot a_{ki}a_{kj}+\sum_{k<l\pe j,\ k\pe i}x_kx_l\ot a_{ki}a_{lj}+\sum_{l<k\pe i,\ l\pe j}x_kx_l\ot a_{ki}a_{lj}\\
			&=\sum_{k\pe i,j}x_k^2\ot a_{ki}a_{kj}+\sum_{k<l\pe j,\ k\pe i}x_kx_l\ot a_{ki}a_{lj}+\sum_{l<k\pe i,\ l\pe j}qx_lx_k\ot a_{ki}a_{lj}\\
			&=\sum_{k\pe i,j}x_k^2\ot a_{ki}a_{kj}+\sum_{k<l\pe j,\ k\pe i}x_kx_l\ot a_{ki}a_{lj}+\sum_{k<l\pe i,\ k\pe j}qx_kx_l\ot a_{li}a_{kj}\\
			&=\sum_{k\pe i,j}x_k^2\ot a_{ki}a_{kj}+\sum_{k<l\pe i,j,\ k\pe i,j}x_kx_l\ot (a_{ki}a_{lj}+qa_{li}a_{kj})\\
			&\quad+\sum_{k<l\pe j,\ k\pe i\text{ and either }l\npe i\text{ or }k\npe j}x_kx_l\ot a_{ki}a_{lj}+\sum_{k<l\pe i,\ k\pe j\text{ and either } l\npe j\text{ or }k\npe i}qx_kx_l\ot a_{li}a_{kj}.
		\end{align*}
		Similarly,
		\begin{align*}
			x''_jx''_i&=\sum_{k\pe i}\sum_{l\pe j}x_lx_k\ot a_{lj}a_{ki}\\
			&=\sum_{k\pe i,j}x_k^2\ot a_{kj}a_{ki}+\sum_{k<l\pe j,\ k\pe i}x_lx_k\ot a_{lj}a_{ki}+\sum_{l<k\pe i,\ l\pe j}x_lx_k\ot a_{lj}a_{ki}\\
			&=\sum_{k\pe i,j}x_k^2\ot a_{kj}a_{ki}+\sum_{k<l\pe j,\ k\pe i}qx_kx_l\ot a_{lj}a_{ki}+\sum_{l<k\pe i,\ l\pe j}x_lx_k\ot a_{lj}a_{ki}\\
			&=\sum_{k\pe i,j}x_k^2\ot a_{kj}a_{ki}+\sum_{k<l\pe j,\ k\pe i}qx_kx_l\ot a_{lj}a_{ki}+\sum_{k<l\pe i,\ k\pe j}x_kx_l\ot a_{kj}a_{li}\\
			&=\sum_{k\pe i,j}x_k^2\ot a_{ki}a_{kj}+\sum_{k<l\pe i,j,\ k\pe i,j}x_kx_l\ot (qa_{lj}a_{ki}+a_{kj}a_{li})\\
			&\quad+\sum_{k<l\pe j,\ k\pe i\text{ and either }l\npe i\text{ or }k\npe j}qx_kx_l\ot a_{lj}a_{ki}+\sum_{k<l\pe i,\ k\pe j\text{ and either } l\npe j\text{ or }k\npe i}x_kx_l\ot a_{kj}a_{li}.
		\end{align*}
		Thus, $x''_jx''_i=qx''_ix''_j$ if and only if
		\begin{align}
			a_{kj}a_{ki}&=qa_{ki}a_{kj},&& i<j\text{ and }k\pe i,j,\notag\\
			a_{lj}a_{ki}&=a_{ki}a_{lj},&& i<j,\ k<l,\ k\pe i,\ l\pe j\text { and either }l\npe i\text{ or }k\npe j,\label{a_lja_ki=a_kia_lj-temp}\\
			a_{kj}a_{li}&=q^2a_{li}a_{kj},&& i<j,\ k<l,\ l\pe i,\ k\pe j\text{ and either } l\npe j\text{ or }k\npe i,\label{a_kja_li=q^2a_lia_kj-temp}\\
			a_{ki}a_{lj}-a_{lj}a_{ki}&=q\m a_{kj}a_{li}-qa_{li}a_{kj},&& i<j,\ k<l,\ k\pe i,j\text{ and }l\pe i,j.\label{a_kia_lj-a_lja_ki=q-inv.a_kja_li-qa_lia_kj-temp}
		\end{align}
		Let us replace $(i,j,k,l)$ by $(k,l,i,j)$ in \cref{a_lja_ki=a_kia_lj-temp,a_kja_li=q^2a_lia_kj-temp,a_kia_lj-a_lja_ki=q-inv.a_kja_li-qa_lia_kj-temp}. Then \cref{a_lja_ki=a_kia_lj-temp} becomes \cref{a_jla_ik=a_ika_jl-temp}, and \cref{a_kja_li=q^2a_lia_kj-temp} gives
		\begin{align}\label{a_ila_jk=q^2a_jka_il-temp}
			a_{il}a_{jk}=q^2a_{jk}a_{il},\ k<l,\ i<j,\ j\pe k,\ i\pe l\text{ and either } j\npe l\text{ or }i\npe k.
		\end{align} 
		Since $q^4\ne 1$, combining \cref{a_jka_il=q^2a_ila_jk-temp,a_ila_jk=q^2a_jka_il-temp}, we obtain \cref{a_jka_il=a_ila_jk=0}. Finally, \cref{a_kia_lj-a_lja_ki=q-inv.a_kja_li-qa_lia_kj-temp} takes the form 
		\begin{align}\label{a_ika_jl-a_jla_ik=q-inv.a_ila_jk-qa_jka_il-temp}
			a_{ik}a_{jl}-a_{jl}a_{ik}&=q\m a_{il}a_{jk}-qa_{jk}a_{il},\ k<l,\ i<j,\ i\pe k,l\text{ and }j\pe k,l.
		\end{align}
		Since $q^4\ne 1$ (in particular, $q^2\ne -1$), \cref{a_ika_jl-a_jla_ik=q-inv.a_jka_il-qa_ila_jk-temp,a_ika_jl-a_jla_ik=q-inv.a_ila_jk-qa_jka_il-temp} together are equivalent to \cref{a_jka_il=a_ila_jk,a_ika_jl-a_jla_ik=(q-inv-q)a_jka_il}.
	\end{proof}
    
\begin{remark}
    To make reading easier, we rename the indices and refine the conditions on them in \cref{a_jka_ik=qa_ika_jk,a_kja_ki=qa_kia_kj,a_jla_ik=a_ika_jl,a_jka_il=a_ila_jk=0,a_jka_il=a_ila_jk,a_ika_jl-a_jla_ik=(q-inv-q)a_jka_il} as follows:
    \begin{align}
        a_{kj}a_{ij}&=qa_{ij}a_{kj},&& i<k\text{ and } i,k\pe j,\label{a_kja_ij=qa_ija_kj}\\
        a_{il}a_{ij}&=qa_{ij}a_{il},&& j<l\text{ and }i\pe j,l,\label{a_ila_ij=qa_ija_il}\\
        a_{kl}a_{ij}&=a_{ij}a_{kl},&& i<k,\ j<l,\ i\pe j,\ k\pe l\text{ and either }i\npe l\text{ or }k\npe j,\label{a_kla_ij=a_ija_kl-j<l}\\        
        a_{kl}a_{ij}&=a_{ij}a_{kl}=0,&& i<k,\ l<j,\ i\pe j,\ k\pe l\text{ and either }i\npe l\text{ or }k\npe j,\label{a_kla_ij=a_ija_kl=0}\\
		a_{kl}a_{ij}&=a_{ij}a_{kl},&& i<k,\ l<j,\ i\prec l,\ k\pe l\text{ and }i,k\prec j,\label{a_kla_ij=a_ija_kl-l<j}\\
        a_{kl}a_{ij}-a_{ij}a_{kl}&=(q-q\m)a_{il}a_{kj},&& i<k,\ j<l,\ k\pe j,\ i\prec j\text{ and }i,k\prec l.\label{a_kla_ij-a_ija_kl=(q-knv-q)a_ila_kj}
    \end{align}
\end{remark}

\begin{definition}\label{def-qinc}
	Define the \textit{quantum incidence algebra} $I_q(P)$ as the quotient of $K\gen{a_{ij}:i,j\in P,i\pe j}$ by the ideal generated by \cref{a_kja_ij=qa_ija_kj,a_ila_ij=qa_ija_il,a_kla_ij=a_ija_kl-j<l,a_kla_ij=a_ija_kl=0,a_kla_ij=a_ija_kl=0,a_kla_ij=a_ija_kl-l<j,a_kla_ij-a_ija_kl=(q-knv-q)a_ila_kj}.
\end{definition}

\begin{proposition}\label{no-relations-prod=0}
	The set of defining relations of $I_q(P)$ does not contain \cref{a_kla_ij=a_ija_kl=0} if and only if the following two conditions hold:
	\begin{enumerate}
		\item\label{conn-comp-chains} each connected component of $(P,\pe)$ is a chain;
		\item\label{one-conn-comp-below-another} for any two distinct connected components $C$ and $D$ of $P$ either $i<j$ for all $i\in C$ and $j\in D$ or $i>j$ for all $i\in C$ and $j\in D$.
	\end{enumerate} 
\end{proposition}
\begin{proof}
	\textit{The ``if'' part.} Assume \cref{conn-comp-chains,one-conn-comp-below-another} and there are $i,j,k,l\in P$ such that $i<k$, $l<j$, $i\pe j$, $k\pe l$ and either $i\npe l$ or $k\npe j$. 
	
	\textit{Case 1:} $i,j,k,l$ belong to a same connected component $C$ of $P$. By \cref{conn-comp-chains} the poset $(C,\pe)$ is a chain. If $i\npe l$, then $l\pe i$. Since $k\pe l$, we get $k\pe i$ by transitivity. It follows that $k\le i$, contradicting $i<k$. Similarly, $k\npe j$ implies $j\pe k$, which together with $k\pe l$ yields $j\pe l$. Then $j\le l$, a contradiction with $l<j$.
	
	\textit{Case 2:} $i,j,k,l$ belong to distinct connected components of $P$, say $i,j\in C$ and $k,l\in D$. Since $i<k$ and $j>l$, \cref{one-conn-comp-below-another} cannot hold, a contradiction.
    
	
	
	
	\textit{The ``only if'' part.} Assume that $I_q(P)$ has no relations of type \cref{a_kla_ij=a_ija_kl=0}. We first prove \cref{conn-comp-chains}. Let $C$ be a connected component of $P$ and assume that there are $x,y\in C$ such that $x\npe y$ and $y\npe x$. There is a sequence $x=x_1,\dots,x_n=y$ in $P$ such that for all $1\le s\le n-1$ either $x_s$ covers $x_{s+1}$ (under $\pe$) or $x_s$ is covered by $x_{s+1}$ (under $\pe$). Moreover, we may assume that $x_s\ne x_t$ for all $s\ne t$.
	
	\textit{Case 1:} $x_1\prec x_2$. Observe that the set $S=\{1\le s\le n-1: x_{s+1}\prec x_s\}$ is not empty, since otherwise $x=x_1\prec\dots\prec x_n=y$. Let $t=\min S$. Then $t>1$, and we have both $x_{t-1}\prec x_t$ and $x_{t+1}\prec x_t$. 
	
	\textit{Case 1.1:} $x_{t-1}<x_{t+1}$. Then put $i=x_{t-1}$, $k=l=x_{t+1}$ and $j=x_t$. We have $i<k$ and $l\prec j\impl l<j$. Furthermore, clearly $i\pe j$ and $k\pe l$. Finally, $i\npe l$ since otherwise $x_{t-1}\prec x_{t+1}\prec x_t$, meaning that $x_{t-1}$ is not covered by $x_t$. Hence, \cref{a_kla_ij=a_ija_kl=0} holds in $I_q(P)$ for the chosen quadruple $(i,j,k,l)$, a contradiction.
	
	\textit{Case 1.2:} $x_{t+1}<x_{t-1}$. This case is symmetric to Case 1.1. We put $i=x_{t+1}$, $k=l=x_{t-1}$ and $j=x_t$ and see that the conditions of \cref{a_kla_ij=a_ija_kl=0} hold for $(i,j,k,l)$, a contradiction.
	
	\textit{Case 2:} $x_2\prec x_1$. Then $S=\{1\le s\le n-1: x_s\prec x_{s+1}\}$ is not empty, since otherwise $y=x_n\prec\dots\prec x_1=x$. Let $t=\min S$. Then $t>1$, and we have both $x_t\prec x_{t-1}$ and $x_t\prec x_{t+1}$. 
	
	\textit{Case 2.1:} $x_{t-1}<x_{t+1}$. Then put $i=x_t$, $k=l=x_{t-1}$ and $j=x_{t+1}$. We have $l<j$ and $i\prec k\impl i<k$. Furthermore, clearly $i\pe j$ and $k\pe l$. Finally, $k\npe j$ since otherwise $x_t\prec x_{t-1}\prec x_{t+1}$, meaning that $x_t$ is not covered by $x_{t+1}$. Hence, \cref{a_kla_ij=a_ija_kl=0} holds in $I_q(P)$ for the chosen quadruple $(i,j,k,l)$, a contradiction.
	
	\textit{Case 2.2:} $x_{t+1}<x_{t-1}$. This case is symmetric to Case 2.1. We put $i=x_t$, $k=l=x_{t+1}$ and $j=x_{t-1}$ and see that the conditions of \cref{a_kla_ij=a_ija_kl=0} hold for $(i,j,k,l)$, a contradiction.
	
	We now proceed with a proof of \cref{one-conn-comp-below-another}. Assume that there are two distinct connected components $C$ and $D$ of $(P,\pe)$ and $x\in C$, $y,z\in D$ such that $x<y$ and $x>z$. Then $z<y$, and since $D$ is a chain by \cref{conn-comp-chains}, it follows that $z\prec y$. Taking $i=z$, $k=l=x$ and $j=y$, we see that the conditions of \cref{a_kla_ij=a_ija_kl=0} hold for $(i,j,k,l)$, a contradiction.
\end{proof}	

\begin{example}
Let $P$ be the poset with the following Hasse diagram.
\begin{center}
    \begin{tikzpicture}[
    node distance=1cm,
    every node/.style={circle, fill=black, inner sep=1.4pt}
]
    \node[label=below:{$1$}] (1) {};
    \node[above left=of 1, label=above:{$2$}] (2) {};
    \node[above right=of 1, label=above:{$3$}] (3) {};

    \draw (1) -- (2);
    \draw (1) -- (3);
\end{tikzpicture}
\end{center}
Then by \cref{a_kja_ij=qa_ija_kj,a_ila_ij=qa_ija_il,a_kla_ij=a_ija_kl-j<l,a_kla_ij=a_ija_kl=0} we have
\begin{align*}
a_{22}a_{12}&=qa_{12}a_{22}, &
a_{33}a_{13}&=qa_{13}a_{33}, &
a_{12}a_{11}&=qa_{11}a_{12}, &
a_{13}a_{11}&=qa_{11}a_{13}, &
a_{13}a_{12}&=qa_{12}a_{13},\\
a_{22}a_{11}&=a_{11}a_{22}, &
a_{33}a_{11}&=a_{11}a_{33}, &
a_{33}a_{12}&=a_{12}a_{33}, &
a_{33}a_{22}&=a_{22}a_{33}, &
a_{22}a_{13}&=a_{13}a_{22}=0.
\end{align*}
\end{example}

\begin{example}
	Let $P_1$ and $P_2$ be the posets  with the following Hasse diagrams.
    \begin{center}
   \begin{tikzpicture}[
    node distance=1cm,
    vertex/.style={circle, fill=black, inner sep=1.4pt}
]
    \begin{scope}
        \node[vertex, label=above:{$5$}] (a5) {};
        \node[vertex, below left=of a5, label=above:{$3$}] (a3) {};
        \node[vertex, below right=of a5, label=above:{$4$}] (a4) {};
        \node[vertex, below left=of a3, label=below:{$1$}] (a1) {};
        \node[vertex, below right=of a4, label=below:{$2$}] (a2) {};

        \draw (a1) -- (a3) -- (a5);
        \draw (a2) -- (a4) -- (a5);

        \node[below=2.2cm of a5] {$P_1$};
    \end{scope}

    \begin{scope}[xshift=6cm]
        \node[vertex, label=above:{$5$}] (b5) {};
        \node[vertex, below left=of b5, label=above:{$4$}] (b4) {};
        \node[vertex, below right=of b5, label=above:{$3$}] (b3) {};
        \node[vertex, below left=of b4, label=below:{$1$}] (b1) {};
        \node[vertex, below right=of b3, label=below:{$2$}] (b2) {};

        \draw (b1) -- (b4) -- (b5);
        \draw (b2) -- (b3) -- (b5);

        \node[below=2.2cm of b5] {$P_2$};
    \end{scope}
\end{tikzpicture}
\end{center}
Then in $I_q(P_1)$ we have $a_{24}a_{13}=a_{13}a_{24}$ by \cref{a_kla_ij=a_ija_kl-j<l}, while in $I_q(P_2)$ we have $a_{23}a_{14}=a_{14}a_{23}=0$ by \cref{a_kla_ij=a_ija_kl=0}. Hence, an isomorphism between posets may not preserve the relations between $a_{ij}$.
\end{example}	

\section{Quantum upper triangular matrix algebra}\label{sec-Quantum-triangular}

Let $n$ be a positive integer. Define the \textit{quantum upper triangular $n\times n$ matrix algebra} to be $I_q(P)$, where $P=\{1,\dots,n\}$ with the usual linear order $\le$. We denote this algebra by $T_q(n)$.

\begin{remark}\label{relations-in-T_q(n)}
	The algebra $T_q(n)$ is the quotient of $K\gen{a_{ij}:1\le i\le j\le n
	}$ modulo the relations
	\begin{align}
		a_{kj}a_{ij}&=qa_{ij}a_{kj},\hskip-3cm&& i<k\le j,\label{a_jka_ik=qa_ika_jk-upper-triang}\\
		a_{il}a_{ij}&=qa_{ij}a_{il},\hskip-3cm&& i\le j<l,\label{a_kja_ki=qa_kia_kj-upper-triang}\\
		a_{kl}a_{ij}&=a_{ij}a_{kl},\hskip-3cm&& i\le j<k\le l,\label{a_jla_ik=a_ika_jl-upper-triang}\\
		a_{kl}a_{ij}&=a_{ij}a_{kl},\hskip-3cm&& i<k\le l<j,\label{a_jka_il=a_ila_jk-upper-triang}\\
		a_{kl}a_{ij}-a_{ij}a_{kl}&=(q-q\m)a_{kj}a_{il},\hskip-3cm&& i<k\le j<l.\label{a_ika_jl-a_jla_ik=(q-inv-q)a_jka_il-upper-triang}
	\end{align}
	For, there are no relations of type \cref{a_kla_ij=a_ija_kl=0} by \cref{no-relations-prod=0}. Moreover, the relations of type \cref{a_kla_ij=a_ija_kl-j<l} become \cref{a_jla_ik=a_ika_jl-upper-triang}. Indeed, assume that $i<k$, $j<l$, $i\le j$ and $k\le l$. If $i\not\le l$, then $l\le i$, whence $l\le j$ by transitivity, a contradiction with $j<l$. If $k\not\le j$, then $j<k$, whence $i\le j<k\le l$.
	
	Observe also that the assumption $q^4\ne 1$ used in the proof of \cref{relations-in-I_q(n)} becomes superfluous because there are no relations \cref{a_jka_il=q^2a_ila_jk-temp,a_ila_jk=q^2a_jka_il-temp} whenever $P$ is a chain. So, $q^4\ne 1$ can be replaced by the weaker condition $q^2\ne -1$.
\end{remark}

\begin{example}
	The algebra $T_q(2)$ is the quotient of $K\gen{a_{11},a_{12},a_{22}}$ modulo the relations
	\begin{align}\label{ident-T_q(2)}
		a_{22}a_{12}=qa_{12}a_{22},\quad 
		a_{12}a_{11}=qa_{11}a_{12},\quad 
		a_{22}a_{11}=a_{11}a_{22}.
	\end{align}
\end{example}

\begin{example}
	The algebra $T_q(3)$ is the quotient of  $K\gen{a_{11},a_{12},a_{13},a_{22},a_{23},a_{33}}$ modulo the relations
        \begin{align*}
		a_{22}a_{12}&=qa_{12}a_{22},&
		a_{23}a_{13}&=qa_{13}a_{23},& 
		a_{33}a_{13}&=qa_{13}a_{33},& 
		a_{33}a_{23}&=qa_{23}a_{33},\\
		a_{12}a_{11}&=qa_{11}a_{12},& 
		a_{13}a_{11}&=qa_{11}a_{13},& 
		a_{13}a_{12}&=qa_{12}a_{13},& 
		a_{23}a_{22}&=qa_{22}a_{23},\\
		a_{22}a_{11}&=a_{11}a_{22},&  
		a_{23}a_{11}&=a_{11}a_{23},& 
		a_{33}a_{11}&=a_{11}a_{33},& 
		a_{33}a_{12}&=a_{12}a_{33},\\ 
		a_{33}a_{22}&=a_{22}a_{33},&
		a_{22}a_{13}&=a_{13}a_{22},&
        a_{23}a_{12}-a_{12}a_{23}&=(q-q^{-1})a_{22}a_{13}.
	\end{align*}
\end{example}

Let $P^2_\le=\{(i,j): 1\le i\le j\le n\}$ ordered lexicographically. This induces an order on $\{a_{ij}:1\le i\le j\le n\}$, where $a_{ij}\le a_{kl}\iff (i,j)\le (k,l)$. Given a (non-commutative) polynomial $p\in K\gen{a_{ij}:1\le i\le j\le n}$, define its \textit{leading variable} to be the greatest $a_{ij}$ among all the variables appearing in the monomials of $p$. The leading variable of a relation $p=0$ is by definition the leading variable of $p$. For any $(k,l)\in P^2_\le$ denote by $R_{kl}$ the set of relations \cref{a_jka_ik=qa_ika_jk-upper-triang,a_kja_ki=qa_kia_kj-upper-triang,a_jla_ik=a_ika_jl-upper-triang,a_jka_il=a_ila_jk-upper-triang,a_ika_jl-a_jla_ik=(q-inv-q)a_jka_il-upper-triang} whose leading variable is $a_{kl}$. More explicitly, 
for any $1\le k\le l\le n$, the set $R_{kl}$ consists of
\begin{align}
	a_{kl}a_{sl}&=qa_{sl}a_{kl},\hspace{-3cm}&& s<k\le l,\label{a_ija_kj=qa_kja_ij}\\
	a_{kl}a_{ks}&=qa_{ks}a_{kl},\hspace{-3cm}&& k\le s<l,\label{a_ija_ik=qa_ika_ij}\\
	a_{kl}a_{st}&=a_{st}a_{kl},\hspace{-3cm}&& s\le t<k\le l,\label{a_ija_kl=a_kla_ij-for-k<=l<i<=j}\\
	a_{kl}a_{st}&=a_{st}a_{kl},\hspace{-3cm}&& s<k\le l<t,\label{a_ija_kl=a_kla_ij-for-k<i<=j<l}\\
	a_{kl}a_{st}-a_{st}a_{kl}&=(q-q\m)a_{kt}a_{sl},\hspace{-3cm}&& s<k\le t<l.\label{a_kla_ij-a_ija_kl=(q-inv-q)a_ila_kj}
\end{align}
Given $(i,j)\in P^2_\le\cup\{(n,n+1)\}$, denote by $J_{ij}$ the ideal of $K\gen{a_{kl}:a_{kl}<a_{ij}}$ generated by $\bigcup_{(k,l)<(i,j)}R_{kl}$ and let $A_{ij}$ be the quotient of $K\gen{a_{kl}:a_{kl}<a_{ij}}$ by $J_{ij}$. Obviously $R_{11}=\emptyset$ and $A_{11}=K$. For $(i,j)>(1,1)$ set
\begin{align*}
	(i,j)^-=\max\{(k,l)\in P^2_\le: (k,l)<(i,j)\}.
\end{align*}

\begin{lemma}\label{classes-ord-mon-span-A_ij}
	The elements $a_{11}^{\e_{11}}a_{12}^{\e_{12}}\cdots a_{ij^-}^{\e_{ij^-}}+J_{ij}$, where $\e_{11},\e_{12},\dots,\e_{ij^-}\in\NN$, span $A_{ij}$ as a vector space.
\end{lemma}
\begin{proof}
	Given a monomial $p=a_{i_1j_1}a_{i_2j_2}\cdots a_{i_mj_m}\in K\gen{a_{kl}:a_{kl}<a_{ij}}$, let $a_{k_0l_0}$ be its leading variable. We are going to prove by induction on $a_{k_0l_0}$ that $p+J_{ij}$ can be written as a linear combination of $J_{ij}$-classes of ordered monomials (i.e. those, whose variables appear in the ascending order).
	
	\textit{The base case:} $a_{k_0l_0}=a_{11}$. Then $p\in K[a_{11}]$, and $p$ is already ordered.
	
	\textit{The induction step:} let $a_{k_0l_0}>a_{11}$ and assume that the $J_{ij}$-class of any monomial whose leading variable is less than $a_{k_0l_0}$ can be written as a linear combination of $J_{ij}$-classes of ordered monomials. Let $p=a_{i_1j_1}a_{i_2j_2}\cdots a_{i_mj_m}$ with leading variable $a_{k_0l_0}$ and $s=\max\{1\le t\le m:a_{i_tj_t}=a_{k_0l_0}\}$. 
	
	 Without loss of generality one may assume that $s<m$, otherwise replace $p$ by $a_{i_1j_1}a_{i_2j_2}\cdots a_{i_{m-1}j_{m-1}}$. Then $(i_s,j_s)>(i_{s+1},j_{s+1})$. Consider the following cases.
	
	\textit{Case 1:} $i_s=i_{s+1}$. Then $j_s>j_{s+1}$. By \cref{a_ija_ik=qa_ika_ij} we have
		\begin{align*}
				p+J_{ij}=qa_{i_1j_1}\cdots a_{i_{s+1}j_{s+1}}a_{i_sj_s}\cdots a_{i_mj_m}+J_{ij}.
			\end{align*}
	
		\textit{Case 2:} $i_s>i_{s+1}$. We have the following subcases depending on $j_{s+1}$.
		
		\textit{Case 2.1:} $j_{s+1}<i_s$. Then $i_{s+1}\le j_{s+1}<i_s\le j_s$, so by \cref{a_ija_kl=a_kla_ij-for-k<=l<i<=j} we have
		\begin{align*}
				p+J_{ij}=a_{i_1j_1}\cdots a_{i_{s+1}j_{s+1}}a_{i_sj_s}\cdots a_{i_mj_m}+J_{ij}.
			\end{align*}
		
		\textit{Case 2.2:} $i_s\le j_{s+1}<j_s$. Then $i_{s+1}<i_s\le j_{s+1}<j_s$, so by \cref{a_kla_ij-a_ija_kl=(q-inv-q)a_ila_kj,a_ija_kl=a_kla_ij-for-k<i<=j<l} we have
		\begin{align*}
				p+J_{ij}=a_{i_1j_1}\cdots a_{i_{s+1}j_{s+1}}a_{i_sj_s}\cdots a_{i_mj_m}+(q-q\m)a_{i_1j_1}\cdots a_{i_{s+1}j_s}a_{i_sj_{s+1}}\cdots a_{i_mj_m}+J_{ij}.
			\end{align*}
		Observe that $a_{i_{s+1}j_s}<a_{i_sj_s}$ and $a_{i_sj_{s+1}}<a_{i_sj_s}$.
		
		\textit{Case 2.3:} $j_{s+1}=j_s$. Then by \cref{a_ija_kj=qa_kja_ij} we have 
		\begin{align*}
				p+J_{ij}=qa_{i_1j_1}\cdots a_{i_{s+1}j_{s+1}}a_{i_sj_s}\cdots a_{i_mj_m}+J_{ij}.
			\end{align*}
		
		\textit{Case 2.4:} $j_{s+1}>j_s$. Then $i_{s+1}<i_s\le j_s<j_{s+1}$, so by \cref{a_ija_kl=a_kla_ij-for-k<i<=j<l} we have 
		\begin{align*}
				p+J_{ij}=a_{i_1j_1}\cdots a_{i_{s+1}j_{s+1}}a_{i_sj_s}\cdots a_{i_mj_m}+J_{ij}.
			\end{align*}
	
After a finite number of steps, we can move $a_{i_sj_s}=a_{k_0l_0}$ to the end of $p$ and write
	\begin{align*}
			p+J_{ij}=(\af p_1a_{k_0l_0}+p_2)+J_{ij},
		\end{align*}
	where $\af\in K^*$, $p_1$ is the monomial obtained from $p$ by removing $a_{i_sj_s}$ and $p_2$ is a polynomial whose monomials have leading variables $\le a_{k_0l_0}$, where the number of variables equal to $a_{k_0l_0}$ is strictly less than that in $p$. We can now apply the procedure to $p_1$ and the monomials of $p_2$, and so on until we get $\hat p\in K\gen{a_{uv}:a_{uv}<a_{k_0l_0}}[a_{k_0l_0}]$ such that
	$
		p+J_{ij}=\hat p+J_{ij}.
	$
	By the induction hypothesis, the coefficients of $\hat p$ are $J_{ij}$-equivalent to linear combinations of ordered monomials. Then so is $p$.
\end{proof}

Let $(i,j)\in P^2_\le$ with $(i,j)>(1,1)$. Consider the algebra homomorphism $\sg_{ij}:K\gen{a_{kl}:a_{kl}<a_{ij}}\to A_{ij}$ such that
\begin{align}\label{sg_ij(a_kl)=qa_kl-or-a_kl}
	\sg_{ij}(a_{kl})=
	\begin{cases}
		qa_{kl}, & k=i\text{ or }l=j,\\
		a_{kl}, & \text{otherwise},
	\end{cases}
\end{align}
where on the right-hand side by $a_{kl}$ we mean the equivalence class of $a_{kl}$ in $A_{ij}$.

\begin{proposition}\label{sg_ij-pres-R_kl}
	For all $(i,j)\in P^2_\le$ with $(i,j)>(1,1)$, we have $J_{ij}\sst \ker{\sg_{ij}}$.
\end{proposition}
\begin{proof}
	Let $(k,l)<(i,j)$. It is obvious that $\sg_{ij}$ preserves  \cref{a_ija_kj=qa_kja_ij,a_ija_ik=qa_ika_ij,a_ija_kl=a_kla_ij-for-k<=l<i<=j,a_ija_kl=a_kla_ij-for-k<i<=j<l}. Let us show that $\sg_{ij}$ preserves \cref{a_kla_ij-a_ija_kl=(q-inv-q)a_ila_kj}. Take $s<k\le t<l$. Note that $s<i$. 
	
	\textit{Case 1:} $k=i$. Then $t<l<j$, so $\sg_{ij}(a_{st})=a_{st}$, $\sg_{ij}(a_{kl})=qa_{kl}$, $\sg_{ij}(a_{kt})=qa_{kt}$ and $\sg_{ij}(a_{sl})=a_{sl}$ by \cref{sg_ij(a_kl)=qa_kl-or-a_kl}. Hence,
	\begin{align}\label{sg_ij-preserves-a_sta_kl-a_kla_st=(q-inv-q)a_kta_sl-1}
		\sg_{ij}(a_{st}a_{kl}-a_{kl}a_{st}-(q\m-q)a_{kt}a_{sl})=q(a_{st}a_{kl}-a_{kl}a_{st}-(q\m-q)a_{kt}a_{sl})=0.
	\end{align}
	
	\textit{Case 2:} $k<i$ and $l=j$. Then $t<j$, so $\sg_{ij}(a_{st})=a_{st}$, $\sg_{ij}(a_{kl})=qa_{kl}$, $\sg_{ij}(a_{kt})=a_{kt}$ and $\sg_{ij}(a_{sl})=qa_{sl}$ by \cref{sg_ij(a_kl)=qa_kl-or-a_kl}. Hence, we again have \cref{sg_ij-preserves-a_sta_kl-a_kla_st=(q-inv-q)a_kta_sl-1}.
	
	\textit{Case 3:} $k<i$ and $l<j$. Then $t<j$, so $\sg_{ij}(a_{st})=a_{st}$, $\sg_{ij}(a_{kl})=a_{kl}$, $\sg_{ij}(a_{kt})=a_{kt}$ and $\sg_{ij}(a_{sl})=a_{sl}$ by \cref{sg_ij(a_kl)=qa_kl-or-a_kl}. Hence,
	\begin{align}\label{sg_ij-preserves-a_sta_kl-a_kla_st=(q-inv-q)a_kta_sl-2}
		\sg_{ij}(a_{st}a_{kl}-a_{kl}a_{st}-(q\m-q)a_{kt}a_{sl})=a_{st}a_{kl}-a_{kl}a_{st}-(q\m-q)a_{kt}a_{sl}=0.
	\end{align}
	
	\textit{Case 4:} $k<i$ and $l>j$. If $t=j$, then $\sg_{ij}(a_{st})=qa_{st}$, $\sg_{ij}(a_{kl})=a_{kl}$, $\sg_{ij}(a_{kt})=qa_{kt}$ and $\sg_{ij}(a_{sl})=a_{sl}$ by \cref{sg_ij(a_kl)=qa_kl-or-a_kl}, whence \cref{sg_ij-preserves-a_sta_kl-a_kla_st=(q-inv-q)a_kta_sl-1}. Otherwise, $\sg_{ij}(a_{st})=a_{st}$, $\sg_{ij}(a_{kl})=a_{kl}$, $\sg_{ij}(a_{kt})=a_{kt}$ and $\sg_{ij}(a_{sl})=a_{sl}$ by \cref{sg_ij(a_kl)=qa_kl-or-a_kl}, whence \cref{sg_ij-preserves-a_sta_kl-a_kla_st=(q-inv-q)a_kta_sl-2}.
\end{proof}

\begin{corollary}\label{sg_ij-is-auto}
	There is a unique endomorphism of $A_{ij}$ whose value at (the equivalence class of) $a_{kl}$ is given by the right-hand side of \cref{sg_ij(a_kl)=qa_kl-or-a_kl}. It is in fact an automorphism of $A_{ij}$, whose inverse acts on $a_{kl}$ as in \cref{sg_ij(a_kl)=qa_kl-or-a_kl} with $q$ replaced by $q\m$. 
\end{corollary}
We will use the same notation $\sg_{ij}$ for the automorphism of $A_{ij}$ from \cref{sg_ij-is-auto}.

Now we are going to construct a family of skew-derivations of $A_{ij}$. Let $(i,j)\in P^2_\le$ with $(i,j)>(1,1)$. We define $d_{ij}(1)=0\in A_{ij}$. Furthermore, for any $(k,l)<(i,j)$ we define $d_{ij}(a_{kl})\in A_{ij}$ as follows:
\begin{align}\label{d_ij(a_kl)=(q-q-inv)a_ila_kj-or-0}
	d_{ij}(a_{kl})=
	\begin{cases}
		(q-q\m)a_{il}a_{kj}, & k<i\le l<j,\\
		0, & \text{otherwise},
	\end{cases}
\end{align}
where on the right-hand side by $a_{il}a_{kj}$ we mean the equivalence class of $a_{il}a_{kj}$ in $A_{ij}$. Now, if $w$ is an arbitrary non-empty word over $\{a_{kl}:a_{kl}<a_{ij}\}$, we define inductively
\begin{align}\label{d_ij(a_klw)=d_ij(a_kl)w+sg_ij(a_kl)d_ij(w)}
	d_{ij}(a_{kl}w)=d_{ij}(a_{kl})w+\sg_{ij}(a_{kl})d_{ij}(w),
\end{align}
where the right-hand side is considered as an element of $A_{ij}$. Finally, we extend $d_{ij}$ to a $K$-linear map $d_{ij}:K\gen{a_{kl}:a_{kl}<a_{ij}}\to A_{ij}$.

\begin{lemma}
	For arbitrary $u,v\in K\gen{a_{kl}:a_{kl}<a_{ij}}$ we have
	\begin{align}\label{d_ij(uv)=d_ij(u)v+sg_ij(u)d_ij(v)}
		d_{ij}(uv)=d_{ij}(u)v+\sg_{ij}(u)d_{ij}(v),
	\end{align}
	where the right-hand side is considered as an element of $A_{ij}$.
\end{lemma}
\begin{proof}
	Thanks to the linearity of $d_{ij}$ and $\sg_{ij}$ it is enough to consider the case, where $u$ and $v$ are non-empty words over $\{a_{kl}:a_{kl}<a_{ij}\}$ (the case $u=1$ or $v=1$ is trivial in view of $d_{ij}(1)=0$). Let $|w|$ denote the length of a word $w$. The proof of \cref{d_ij(uv)=d_ij(u)v+sg_ij(u)d_ij(v)} will be by induction on $|u|$.
	
	The base case $|u|=1$ is \cref{d_ij(a_klw)=d_ij(a_kl)w+sg_ij(a_kl)d_ij(w)}. Now assume that \cref{d_ij(uv)=d_ij(u)v+sg_ij(u)d_ij(v)} holds for all $u$ with $|u|\le m$ and take $u$ with $|u|=m+1>1$. Then $u=a_{kl}u'$ for some $(k,l)<(i,j)$ and a word $u'$ with $|u'|=m>0$. By \cref{d_ij(a_klw)=d_ij(a_kl)w+sg_ij(a_kl)d_ij(w)} and the induction hypothesis we have
	\begin{align*}
		d_{ij}(uv)&=d_{ij}(a_{kl}u'v)=d_{ij}(a_{kl})u'v+\sg_{ij}(a_{kl})d_{ij}(u'v)=d_{ij}(a_{kl})u'v+\sg_{ij}(a_{kl})(d_{ij}(u')v+\sg_{ij}(u')d_{ij}(v))\\
		&=(d_{ij}(a_{kl})u'+\sg_{ij}(a_{kl})d_{ij}(u'))v+\sg_{ij}(a_{kl})\sg_{ij}(u')d_{ij}(v)=d_{ij}(a_{kl}u')v+\sg_{ij}(a_{kl}u')d_{ij}(v)\\
		&=d_{ij}(u)v+\sg_{ij}(u)d_{ij}(v).
	\end{align*}
\end{proof}

Now, we are going to show that $J_{ij}\sst\ker{d_{ij}}$ for all $(i,j)\in P^2_\le$ with $(i,j)>(1,1)$. This will be accomplished in \cref{d_ij-pres-R_kl}, whose proof will be based on \cref{d_ij-pres-a_ija_kj=qa_kja_ij,d_j-pres-a_ija_ik=qa_ika_ij,d_ij-pres-a_ija_kl=a_kla_ij-for-k<=l<i<=j,d_ij-pres-a_ija_kl=a_kla_ij-for-k<i<=j<l,d_ij-pres-a_kla_ij-a_ija_kl=(q-inv-q)a_ila_kj}.

\begin{lemma}\label{d_ij-pres-a_ija_kj=qa_kja_ij}
	The map $d_{ij}$ preserves \cref{a_ija_kj=qa_kja_ij} for all $(k,l)<(i,j)$ and $s<k$.
\end{lemma}
\begin{proof}
	Write
	\begin{align}\label{d_ij(a_kla_sl-qa_sla_kl)}
		d_{ij}(a_{kl}a_{sl}-qa_{sl}a_{kl})=d_{ij}(a_{kl})a_{sl}+\sg_{ij}(a_{kl})d_{ij}(a_{sl})-q(d_{ij}(a_{sl})a_{kl}+\sg_{ij}(a_{sl})d_{ij}(a_{kl})).
	\end{align}
	
	\textit{Case 1:} $k<i\le l<j$. Then $s<i\le l<j$, so $d_{ij}(a_{kl})=(q-q\m)a_{il}a_{kj}$ and $d_{ij}(a_{sl})=(q-q\m)a_{il}a_{sj}$ by \cref{d_ij(a_kl)=(q-q-inv)a_ila_kj-or-0}. Moreover, $\sg_{ij}(a_{kl})=a_{kl}$ and $\sg_{ij}(a_{sl})=a_{sl}$ by \cref{sg_ij(a_kl)=qa_kl-or-a_kl}. Hence, the right-hand side of \cref{d_ij(a_kla_sl-qa_sla_kl)} equals
	\begin{align}\label{d_ij(a_kla_sl-qa_sla_kl)-expanded}
		(q-q\m)(a_{il}a_{kj}a_{sl}+a_{kl}a_{il}a_{sj}-q(a_{il}a_{sj}a_{kl}+a_{sl}a_{il}a_{kj})).
	\end{align}
	By \cref{a_ija_kj=qa_kja_ij,a_kla_ij-a_ija_kl=(q-inv-q)a_ila_kj} we have
	\begin{align}\label{d_ij(a_kla_sl-qa_sla_kl)-part1}
		a_{il}a_{kj}a_{sl}-qa_{sl}a_{il}a_{kj}=a_{il}a_{kj}a_{sl}-a_{il}a_{sl}a_{kj}=a_{il}(a_{kj}a_{sl}-a_{sl}a_{kj})=(q-q\m)a_{il}a_{kl}a_{sj}=(q^2-1)a_{kl}a_{il}a_{sj}.
	\end{align}
	Furthermore, by \cref{a_ija_kl=a_kla_ij-for-k<i<=j<l,a_ija_kj=qa_kja_ij},
	\begin{align}\label{d_ij(a_kla_sl-qa_sla_kl)-part2}
		a_{il}a_{sj}a_{kl}=a_{il}a_{kl}a_{sj}=qa_{kl}a_{il}a_{sj}.
	\end{align}
	Combining \cref{d_ij(a_kla_sl-qa_sla_kl)-part1,d_ij(a_kla_sl-qa_sla_kl)-part2}, we see that \cref{d_ij(a_kla_sl-qa_sla_kl)-expanded} equals $0$. Thus, \cref{d_ij(a_kla_sl-qa_sla_kl)} is zero.
	
	\textit{Case 2:} $k<i$, but $i\le l<j$ does not hold. Then $d_{ij}(a_{kl})=d_{ij}(a_{sl})=0$ by \cref{d_ij(a_kl)=(q-q-inv)a_ila_kj-or-0}, whence \cref{d_ij(a_kla_sl-qa_sla_kl)} is zero.
	
	\textit{Case 3:} $k=i$. Then $l<j$, so $s<k=i\le l<j$. We have $d_{ij}(a_{kl})=0$ and $d_{ij}(a_{sl})=(q-q\m)a_{il}a_{sj}$ by \cref{d_ij(a_kl)=(q-q-inv)a_ila_kj-or-0}. Moreover, $\sg_{ij}(a_{kl})=qa_{kl}$ by \cref{sg_ij(a_kl)=qa_kl-or-a_kl}. Hence, using \cref{a_ija_kl=a_kla_ij-for-k<i<=j<l}, we see that the right-hand side of \cref{d_ij(a_kla_sl-qa_sla_kl)} equals
	\begin{align*}
		(q-q\m)(qa_{kl}a_{il}a_{sj}-qa_{il}a_{sj}a_{kl})=(q-q\m)(qa_{il}^2a_{sj}-qa_{il}a_{sj}a_{il})=(q-q\m)(qa_{il}^2a_{sj}-qa_{il}^2a_{sj})=0.
	\end{align*}
\end{proof}

\begin{lemma}\label{d_j-pres-a_ija_ik=qa_ika_ij}
	The map $d_{ij}$ preserves \cref{a_ija_ik=qa_ika_ij} for all $(k,l)<(i,j)$ and $k\le s<l$.
\end{lemma}
\begin{proof}
	Write
	\begin{align}\label{d_ij(a_kla_ks-qa_ksa_kl)}
		d_{ij}(a_{kl}a_{ks}-qa_{ks}a_{kl})=d_{ij}(a_{kl})a_{ks}+\sg_{ij}(a_{kl})d_{ij}(a_{ks})-q(d_{ij}(a_{ks})a_{kl}+\sg_{ij}(a_{ks})d_{ij}(a_{kl})).
	\end{align}
	
	\textit{Case 1:} $k<i\le l<j$. Then $d_{ij}(a_{kl})=(q-q\m)a_{il}a_{kj}$ by \cref{d_ij(a_kl)=(q-q-inv)a_ila_kj-or-0} and $\sg_{ij}(a_{kl})=a_{kl}$, $\sg_{ij}(a_{ks})=a_{ks}$ by \cref{sg_ij(a_kl)=qa_kl-or-a_kl}. Regarding $d_{ij}(a_{ks})$, we have the following $2$ subcases depending on whether $s\ge i$ or $s<i$.
	
	\textit{Case 1.1:} $k<i\le s<l<j$. Then $d_{ij}(a_{ks})=(q-q\m)a_{is}a_{kj}$ by \cref{d_ij(a_kl)=(q-q-inv)a_ila_kj-or-0}. Hence, the right-hand side of \cref{d_ij(a_kla_ks-qa_ksa_kl)} equals
	\begin{align}\label{d_ij(a_kla_ks-qa_ksa_kl)-expanded-1}
		(q-q\m)(a_{il}a_{kj}a_{ks}+a_{kl}a_{is}a_{kj}-q(a_{is}a_{kj}a_{kl}+a_{ks}a_{il}a_{kj})).
	\end{align}
	By \cref{a_ija_ik=qa_ika_ij,a_kla_ij-a_ija_kl=(q-inv-q)a_ila_kj} we have
	\begin{align*}
		a_{il}a_{kj}a_{ks}-qa_{ks}a_{il}a_{kj}=qa_{il}a_{ks}a_{kj}-qa_{ks}a_{il}a_{kj}=q(a_{il}a_{ks}-a_{ks}a_{il})a_{kj}=(q^2-1)a_{is}a_{kl}a_{kj}.
	\end{align*}
	Since $a_{kl}a_{is}a_{kj}=a_{is}a_{kl}a_{kj}$ by \cref{a_ija_kl=a_kla_ij-for-k<i<=j<l}, and $a_{is}a_{kj}a_{kl}=qa_{is}a_{kl}a_{kj}$ by \cref{a_ija_ik=qa_ika_ij}, it follows that \cref{d_ij(a_kla_ks-qa_ksa_kl)-expanded-1} equals $0$. Thus, \cref{d_ij(a_kla_ks-qa_ksa_kl)} is zero.
	
	\textit{Case 1.2:} $k\le s<i\le l<j$. Then $d_{ij}(a_{ks})=0$ by \cref{d_ij(a_kl)=(q-q-inv)a_ila_kj-or-0}, whence the right-hand side of \cref{d_ij(a_kla_ks-qa_ksa_kl)} simplifies to
	\begin{align}\label{d_ij(a_kla_ks-qa_ksa_kl)-expanded-2}
		(q-q\m)(a_{il}a_{kj}a_{ks}-qa_{ks}a_{il}a_{kj}).
	\end{align}
	Since $a_{il}a_{kj}a_{ks}=qa_{il}a_{ks}a_{kj}=qa_{ks}a_{il}a_{kj}$ by \cref{a_ija_ik=qa_ika_ij,a_ija_kl=a_kla_ij-for-k<=l<i<=j}, then \cref{d_ij(a_kla_ks-qa_ksa_kl)-expanded-2} equals $0$. Thus, \cref{d_ij(a_kla_ks-qa_ksa_kl)} is zero.
	
	\textit{Case 2:} $k<i$, but $i\le l<j$ does not hold. Then $d_{ij}(a_{kl})=0$ by \cref{d_ij(a_kl)=(q-q-inv)a_ila_kj-or-0}. We have the following $3$ subcases depending on whether $l<i$, $l>j$ or $l=j$.
	
	\textit{Case 2.1:} $k\le s<l<i\le j$. Then $d_{ij}(a_{ks})=0$ by \cref{d_ij(a_kl)=(q-q-inv)a_ila_kj-or-0}, whence \cref{d_ij(a_kla_ks-qa_ksa_kl)} is zero.
	
	\textit{Case 2.2:} $k<i\le j<l$. Then $\sg_{ij}(a_{kl})=a_{kl}$ by \cref{sg_ij(a_kl)=qa_kl-or-a_kl}. We have the following $2$ subcases depending on whether $i\le s<j$ or not.
	
	\textit{Case 2.2.1:} $k<i\le s<j<l$. Then $d_{ij}(a_{ks})=(q-q\m)a_{is}a_{kj}$ by \cref{d_ij(a_kl)=(q-q-inv)a_ila_kj-or-0}. Hence, the right-hand side of \cref{d_ij(a_kla_ks-qa_ksa_kl)} equals
	\begin{align}\label{d_ij(a_kla_ks-qa_ksa_kl)-expanded-3}
		(q-q\m)(a_{kl}a_{is}a_{kj}-qa_{is}a_{kj}a_{kl}).
	\end{align}
	Since $a_{kl}a_{is}a_{kj}=a_{is}a_{kl}a_{kj}=qa_{is}a_{kj}a_{kl}$ by \cref{a_ija_kl=a_kla_ij-for-k<i<=j<l,a_ija_ik=qa_ika_ij}, then \cref{d_ij(a_kla_ks-qa_ksa_kl)-expanded-3} equals $0$. Thus, \cref{d_ij(a_kla_ks-qa_ksa_kl)} is zero.
	
	\textit{Case 2.2.2:} $k<i\le j<l$, but $i\le s<j$ does not hold. Then $d_{ij}(a_{ks})=0$ by \cref{d_ij(a_kl)=(q-q-inv)a_ila_kj-or-0}, whence \cref{d_ij(a_kla_ks-qa_ksa_kl)} is zero.
	
	\textit{Case 2.3:} $k<i\le j=l$. Then $\sg_{ij}(a_{kl})=qa_{kl}$ by \cref{sg_ij(a_kl)=qa_kl-or-a_kl}. We have the following $2$ subcases depending on whether $i\le s<j$ or not.
	
	\textit{Case 2.3.1:} $k<i\le s<j=l$. Then $d_{ij}(a_{ks})=(q-q\m)a_{is}a_{kj}$ by \cref{d_ij(a_kl)=(q-q-inv)a_ila_kj-or-0}. Since $a_{kl}a_{is}=a_{is}a_{kl}$ by \cref{a_ija_kl=a_kla_ij-for-k<i<=j<l}, then the right-hand side of \cref{d_ij(a_kla_ks-qa_ksa_kl)} equals
	\begin{align*}
		(q-q\m)(qa_{kl}a_{is}a_{kj}-qa_{is}a_{kj}a_{kl})=(q-q\m)(qa_{is}a_{kl}a_{kj}-qa_{is}a_{kj}a_{kl})=(q-q\m)(qa_{is}a_{kj}^2-qa_{is}a_{kj}^2)=0.
	\end{align*}
	
	\textit{Case 2.3.2:} $k<i\le j=l$, but $i\le s<j$ does not hold. Then $d_{ij}(a_{ks})=0$ by \cref{d_ij(a_kl)=(q-q-inv)a_ila_kj-or-0}, whence \cref{d_ij(a_kla_ks-qa_ksa_kl)} is zero.
	
	\textit{Case 3:} $k=i$. Then $l<j$, so we have $i=k\le s<l<j$. Then $d_{ij}(a_{kl})=d_{ij}(a_{ks})=0$ by \cref{d_ij(a_kl)=(q-q-inv)a_ila_kj-or-0}, whence \cref{d_ij(a_kla_ks-qa_ksa_kl)} is zero.
\end{proof}

\begin{lemma}\label{d_ij-pres-a_ija_kl=a_kla_ij-for-k<=l<i<=j}
	The map $d_{ij}$ preserves \cref{a_ija_kl=a_kla_ij-for-k<=l<i<=j} for all $(k,l)<(i,j)$ and $s\le t<k\le l$.
\end{lemma}
\begin{proof}
	Write
	\begin{align}\label{d_ij(a_kla_st-a_sta_kl)-s<=t<k<=l}
		d_{ij}(a_{kl}a_{st}-a_{st}a_{kl})=d_{ij}(a_{kl})a_{st}+\sg_{ij}(a_{kl})d_{ij}(a_{st})-d_{ij}(a_{st})a_{kl}-\sg_{ij}(a_{st})d_{ij}(a_{kl}).
	\end{align}
	
	\textit{Case 1:} $k<i\le l<j$. Then $s\le t<k<i\le l<j$, so $d_{ij}(a_{kl})=(q-q\m)a_{il}a_{kj}$, $d_{ij}(a_{st})=0$ by \cref{d_ij(a_kl)=(q-q-inv)a_ila_kj-or-0} and $\sg_{ij}(a_{st})=a_{st}$ by \cref{sg_ij(a_kl)=qa_kl-or-a_kl}. Hence, by \cref{a_ija_kl=a_kla_ij-for-k<=l<i<=j,a_ija_kl=a_kla_ij-for-k<i<=j<l} the right-hand side of \cref{d_ij(a_kla_st-a_sta_kl)-s<=t<k<=l} equals
	\begin{align*}
		(q-q\m)(a_{il}a_{kj}a_{st}-a_{st}a_{il}a_{kj})=(q-q\m)(a_{il}a_{st}a_{kj}-a_{st}a_{il}a_{kj})=(q-q\m)(a_{st}a_{il}a_{kj}-a_{st}a_{il}a_{kj})=0.
	\end{align*}
	
	\textit{Case 2:} $k<i$, but $i\le l<j$ does not hold. Then $d_{ij}(a_{kl})=0$ by \cref{d_ij(a_kl)=(q-q-inv)a_ila_kj-or-0}. Since $s\le t<k<i\le j$, then $d_{ij}(a_{st})=0$ as well. Thus, \cref{d_ij(a_kla_st-a_sta_kl)-s<=t<k<=l} is zero.
	
	\textit{Case 3:} $k=i$. Then $l<j$, so $s\le t<i=k\le l<j$. We have $d_{ij}(a_{kl})=d_{ij}(a_{st})=0$ by \cref{d_ij(a_kl)=(q-q-inv)a_ila_kj-or-0}, whence \cref{d_ij(a_kla_st-a_sta_kl)-s<=t<k<=l} is zero.
\end{proof}

\begin{lemma}\label{d_ij-pres-a_ija_kl=a_kla_ij-for-k<i<=j<l}
	The map $d_{ij}$ preserves \cref{a_ija_kl=a_kla_ij-for-k<i<=j<l} for all $(k,l)<(i,j)$ and $s<k\le l<t$.
\end{lemma}
\begin{proof}
	Write
	\begin{align}\label{d_ij(a_kla_st-a_sta_kl)-s<k<=l<t}
		d_{ij}(a_{kl}a_{st}-a_{st}a_{kl})=d_{ij}(a_{kl})a_{st}+\sg_{ij}(a_{kl})d_{ij}(a_{st})-d_{ij}(a_{st})a_{kl}-\sg_{ij}(a_{st})d_{ij}(a_{kl}).
	\end{align}
	
	\textit{Case 1:} $k<i\le l<j$. Then $d_{ij}(a_{kl})=(q-q\m)a_{il}a_{kj}$ by \cref{d_ij(a_kl)=(q-q-inv)a_ila_kj-or-0} and $\sg_{ij}(a_{kl})=a_{kl}$ by \cref{sg_ij(a_kl)=qa_kl-or-a_kl}. Regarding $d_{ij}(a_{st})$ and $\sg_{ij}(a_{st})$, we have the following $3$ subcases depending on whether $t<j$, $t>j$ or $t=j$.
	
	\textit{Case 1.1:} $k<i\le l<t<j$. Since $s<k$, then $d_{ij}(a_{st})=(q-q\m)a_{it}a_{sj}$ by \cref{d_ij(a_kl)=(q-q-inv)a_ila_kj-or-0} and $\sg_{ij}(a_{st})=a_{st}$ by \cref{sg_ij(a_kl)=qa_kl-or-a_kl}. Hence, the right-hand side of \cref{d_ij(a_kla_st-a_sta_kl)-s<k<=l<t} equals
	\begin{align}\label{d_ij(a_kla_st-a_sta_kl)-s<k<=l<t-expanded-1}
		(q-q\m)(a_{il}a_{kj}a_{st}+a_{kl}a_{it}a_{sj}-a_{it}a_{sj}a_{kl}-a_{st}a_{il}a_{kj}).
	\end{align}
		By \cref{a_ija_kl=a_kla_ij-for-k<i<=j<l,a_kla_ij-a_ija_kl=(q-inv-q)a_ila_kj} we have
		\begin{align*}
			a_{il}a_{kj}a_{st}-a_{st}a_{il}a_{kj}&=a_{il}a_{kj}a_{st}-a_{il}a_{st}a_{kj}=a_{il}(a_{kj}a_{st}-a_{st}a_{kj})=(q-q\m)a_{il}a_{kt}a_{sj},
			\\
			a_{kl}a_{it}a_{sj}-a_{it}a_{sj}a_{kl}&=a_{kl}a_{it}a_{sj}-a_{it}a_{kl}a_{sj}=(a_{kl}a_{it}-a_{it}a_{kl})a_{sj}=(q\m-q)a_{il}a_{kt}a_{sj},
		\end{align*}
		whence \cref{d_ij(a_kla_st-a_sta_kl)-s<k<=l<t-expanded-1} equals $0$. Thus, \cref{d_ij(a_kla_st-a_sta_kl)-s<k<=l<t} is zero.
		
	\textit{Case 1.2:} $k<i\le l<j<t$. Since $s<k$, then $d_{ij}(a_{st})=0$ by \cref{d_ij(a_kl)=(q-q-inv)a_ila_kj-or-0} and $\sg_{ij}(a_{st})=a_{st}$ by \cref{sg_ij(a_kl)=qa_kl-or-a_kl}. Hence, by \cref{a_ija_kl=a_kla_ij-for-k<i<=j<l} the right-hand side of \cref{d_ij(a_kla_st-a_sta_kl)-s<k<=l<t} equals
	\begin{align*}
		(q-q\m)(a_{il}a_{kj}a_{st}-a_{st}a_{il}a_{kj})=(q-q\m)(a_{il}a_{kj}a_{st}-a_{il}a_{st}a_{kj})=(q-q\m)(a_{il}a_{kj}a_{st}-a_{il}a_{kj}a_{st})=0.
	\end{align*}
	
	\textit{Case 1.3:} $k<i\le l<j=t$. Then $d_{ij}(a_{st})=0$ by \cref{d_ij(a_kl)=(q-q-inv)a_ila_kj-or-0} and $\sg_{ij}(a_{st})=qa_{st}$ by \cref{sg_ij(a_kl)=qa_kl-or-a_kl}. Hence, by \cref{a_ija_kj=qa_kja_ij,a_ija_kl=a_kla_ij-for-k<i<=j<l} the right-hand side of \cref{d_ij(a_kla_st-a_sta_kl)-s<k<=l<t} equals
	\begin{align*}
		(q-q\m)(a_{il}a_{kj}a_{st}-qa_{st}a_{il}a_{kj})=(q^2-1)(a_{il}a_{sj}a_{kj}-a_{sj}a_{il}a_{kj})=(q^2-1)(a_{sj}a_{il}a_{kj}-a_{sj}a_{il}a_{kj})=0.
	\end{align*}
	
	\textit{Case 2:} $k<i$, but $i\le l<j$ does not hold. Then $d_{ij}(a_{kl})=0$ by \cref{d_ij(a_kl)=(q-q-inv)a_ila_kj-or-0}. We have the following $2$ subcases depending on whether $l<i$ or $l\ge j$.
	
	\textit{Case 2.1:} $k\le l<i\le j$. We have the following $2$ subcases depending on whether $i\le t<j$ or not.
	
	\textit{Case 2.1.1:} $k\le l<i\le t<j$. Since $s<k$, we have $d_{ij}(a_{st})=(q-q\m)a_{it}a_{sj}$ by \cref{d_ij(a_kl)=(q-q-inv)a_ila_kj-or-0} and $\sg_{ij}(a_{st})=a_{st}$ by \cref{sg_ij(a_kl)=qa_kl-or-a_kl}. Hence, by \cref{a_ija_kl=a_kla_ij-for-k<=l<i<=j,a_ija_kl=a_kla_ij-for-k<i<=j<l} the right-hand side of \cref{d_ij(a_kla_st-a_sta_kl)-s<k<=l<t} equals
	\begin{align*}
		(q-q\m)(a_{kl}a_{it}a_{sj}-a_{it}a_{sj}a_{kl})=(q-q\m)(a_{it}a_{kl}a_{sj}-a_{it}a_{sj}a_{kl})=(q-q\m)(a_{it}a_{sj}a_{kl}-a_{it}a_{sj}a_{kl})=0.
	\end{align*}
	
	\textit{Case 2.1.2:} $k\le l<i\le j$, but $i\le t<j$ does not hold. Then $d_{ij}(a_{st})=0$ by \cref{d_ij(a_kl)=(q-q-inv)a_ila_kj-or-0}, whence \cref{d_ij(a_kla_st-a_sta_kl)-s<k<=l<t} is zero.
	
	\textit{Case 2.2:} $k<i\le j\le l$. Since $t>l$, then $d_{ij}(a_{st})=0$ by \cref{d_ij(a_kl)=(q-q-inv)a_ila_kj-or-0}, whence \cref{d_ij(a_kla_st-a_sta_kl)-s<k<=l<t} is zero.
	
	\textit{Case 3:} $k=i$. Then $l<j$, so we have $s<i=k\le l<j$. It follows that $d_{ij}(a_{kl})=0$ by \cref{d_ij(a_kl)=(q-q-inv)a_ila_kj-or-0} and $\sg_{ij}(a_{kl})=qa_{kl}$ by \cref{sg_ij(a_kl)=qa_kl-or-a_kl}. We have the following $2$ subcases depending on whether $t<j$ or $t\ge j$.
	
	\textit{Case 3.1:} $s<i=k\le l<t<j$. Then $d_{ij}(a_{st})=(q-q\m)a_{it}a_{sj}$ by \cref{d_ij(a_kl)=(q-q-inv)a_ila_kj-or-0}. Hence, by \cref{a_ija_ik=qa_ika_ij,a_ija_kl=a_kla_ij-for-k<i<=j<l} the right-hand side of \cref{d_ij(a_kla_st-a_sta_kl)-s<k<=l<t} equals
	\begin{align*}
		(q-q\m)(qa_{kl}a_{it}a_{sj}-a_{it}a_{sj}a_{kl})=(q-q\m)(a_{it}a_{il}a_{sj}-a_{it}a_{sj}a_{il})=(q-q\m)(a_{it}a_{sj}a_{il}-a_{it}a_{sj}a_{il})=0.
	\end{align*}
	
	\textit{Case 3.2:} $s<i=k\le l<j\le t$. Then $d_{ij}(a_{st})=0$ by \cref{d_ij(a_kl)=(q-q-inv)a_ila_kj-or-0}, whence \cref{d_ij(a_kla_st-a_sta_kl)-s<k<=l<t} is zero.
\end{proof}

\begin{lemma}\label{d_ij-pres-a_kla_ij-a_ija_kl=(q-inv-q)a_ila_kj}
	The map $d_{ij}$ preserves \cref{a_kla_ij-a_ija_kl=(q-inv-q)a_ila_kj} for all $(k,l)<(i,j)$ and $s<k\le t<l$.
\end{lemma}
\begin{proof}
	Write
	\begin{align}\label{d_ij(a_kla_st-a_sta_kl-(q-q-inv)a_kta_sl)}
		d_{ij}(a_{kl}a_{st}-a_{st}a_{kl}-(q-q\m)a_{kt}a_{sl})&=d_{ij}(a_{kl})a_{st}+\sg_{ij}(a_{kl})d_{ij}(a_{st})-d_{ij}(a_{st})a_{kl}-\sg_{ij}(a_{st})d_{ij}(a_{kl})\notag\\
		&\quad -(q-q\m)(d_{ij}(a_{kt})a_{sl}+\sg_{ij}(a_{kt})d_{ij}(a_{sl})).
	\end{align}
	
	\textit{Case 1:} $k<i\le l<j$. Then $s<k<i\le l<j$, so $d_{ij}(a_{kl})=(q-q\m)a_{il}a_{kj}$, $d_{ij}(a_{sl})=(q-q\m)a_{il}a_{sj}$ by \cref{d_ij(a_kl)=(q-q-inv)a_ila_kj-or-0} and $\sg_{ij}(a_{kl})=a_{kl}$ by \cref{sg_ij(a_kl)=qa_kl-or-a_kl}. Regarding $d_{ij}(a_{st})$, $d_{ij}(a_{kt})$, $\sg_{ij}(a_{st})$ and $\sg_{ij}(a_{kt})$, we have the following $2$ subcases depending on whether $t\ge i$ or $t<i$.
	
	\textit{Case 1.1:} $k<i\le t<l<j$. Since $s<k$, then $d_{ij}(a_{st})=(q-q\m)a_{it}a_{sj}$, $d_{ij}(a_{kt})=(q-q\m)a_{it}a_{kj}$ by \cref{d_ij(a_kl)=(q-q-inv)a_ila_kj-or-0} and $\sg_{ij}(a_{st})=a_{st}$, $\sg_{ij}(a_{kt})=a_{kt}$ by \cref{sg_ij(a_kl)=qa_kl-or-a_kl}. Hence, the right-hand side of \cref{d_ij(a_kla_st-a_sta_kl-(q-q-inv)a_kta_sl)} equals
	\begin{align}\label{d_ij(a_kla_st-a_sta_kl-(q-q-inv)a_kta_sl)-expanded-1}
		(q-q\m)(a_{il}a_{kj}a_{st}+a_{kl}a_{it}a_{sj}-a_{it}a_{sj}a_{kl}-a_{st}a_{il}a_{kj}-(q-q\m)(a_{it}a_{kj}a_{sl}+a_{kt}a_{il}a_{sj})).
	\end{align}
	By \cref{a_ija_kl=a_kla_ij-for-k<i<=j<l} we have $a_{kl}a_{it}a_{sj}-a_{it}a_{sj}a_{kl}=a_{it}a_{kl}a_{sj}-a_{it}a_{kl}a_{sj}=0$. Furthermore, by \cref{a_ija_kl=a_kla_ij-for-k<i<=j<l,a_kla_ij-a_ija_kl=(q-inv-q)a_ila_kj} we have
	\begin{align*}
		a_{il}a_{kj}a_{st}-a_{kj}a_{st}a_{il}&=a_{kj}a_{il}a_{st}-a_{kj}a_{st}a_{il}=a_{kj}(a_{il}a_{st}-a_{st}a_{il})=(q-q\m)a_{kj}a_{it}a_{sl}=(q-q\m)a_{it}a_{kj}a_{sl},\\
		a_{kj}a_{st}a_{il}-a_{st}a_{il}a_{kj}&=a_{kj}a_{st}a_{il}-a_{st}a_{kj}a_{il}=(a_{kj}a_{st}-a_{st}a_{kj})a_{il}=(q-q\m)a_{kt}a_{sj}a_{il}=(q-q\m)a_{kt}a_{il}a_{sj}.
	\end{align*}
	It follows that \cref{d_ij(a_kla_st-a_sta_kl-(q-q-inv)a_kta_sl)-expanded-1} equals $0$. Thus, \cref{d_ij(a_kla_st-a_sta_kl-(q-q-inv)a_kta_sl)} is zero.
	
	\textit{Case 1.2:} $k\le t<i\le l<j$. Then $d_{ij}(a_{st})=d_{ij}(a_{kt})=0$ by \cref{d_ij(a_kl)=(q-q-inv)a_ila_kj-or-0} and $\sg_{ij}(a_{st})=a_{st}$, $\sg_{ij}(a_{kt})=a_{kt}$ by \cref{sg_ij(a_kl)=qa_kl-or-a_kl}. Hence, the right-hand side of \cref{d_ij(a_kla_st-a_sta_kl-(q-q-inv)a_kta_sl)} equals
	\begin{align}\label{d_ij(a_kla_st-a_sta_kl-(q-q-inv)a_kta_sl)-expanded-2}
		(q-q\m)(a_{il}a_{kj}a_{st}-a_{st}a_{il}a_{kj}-(q-q\m)a_{kt}a_{il}a_{sj}).
	\end{align}
	By \cref{a_ija_kl=a_kla_ij-for-k<=l<i<=j,a_kla_ij-a_ija_kl=(q-inv-q)a_ila_kj} we have
	\begin{align*}
		a_{il}a_{kj}a_{st}-a_{st}a_{il}a_{kj}=a_{il}a_{kj}a_{st}-a_{il}a_{st}a_{kj}=a_{il}(a_{kj}a_{st}-a_{st}a_{kj})=(q-q\m)a_{il}a_{kt}a_{sj}=(q-q\m)a_{kt}a_{il}a_{sj},
	\end{align*}
	whence \cref{d_ij(a_kla_st-a_sta_kl-(q-q-inv)a_kta_sl)-expanded-2} equals $0$. Thus, \cref{d_ij(a_kla_st-a_sta_kl-(q-q-inv)a_kta_sl)} is zero.
	
	\textit{Case 2:} $k<i$, but $i\le l<j$ does not hold. Then $d_{ij}(a_{kl})=d_{ij}(a_{sl})=0$ by \cref{d_ij(a_kl)=(q-q-inv)a_ila_kj-or-0}. We have the following $2$ subcases depending on whether $l<i$ or $l\ge j$.
	
	\textit{Case 2.1:} $k<l<i\le j$. Then $s<k\le t<l<i\le j$, whence $d_{ij}(a_{st})=d_{ij}(a_{kt})=0$ by \cref{d_ij(a_kl)=(q-q-inv)a_ila_kj-or-0}. Thus, \cref{d_ij(a_kla_st-a_sta_kl-(q-q-inv)a_kta_sl)} is zero.
	
	\textit{Case 2.2:} $k<i\le j\le l$. We have the following $2$ subcases depending on whether $i\le t<j$ or not.
	
	\textit{Case 2.2.1:} $k<i\le t<j\le l$. Since $s<k$, then $d_{ij}(a_{st})=(q-q\m)a_{it}a_{sj}$ and $d_{ij}(a_{kt})=(q-q\m)a_{it}a_{kj}$ by \cref{d_ij(a_kl)=(q-q-inv)a_ila_kj-or-0}. 

    \textit{Case 2.2.1.1:} $j<l$. Then $\sg_{ij}(a_{kl})=a_{kl}$ by \cref{sg_ij(a_kl)=qa_kl-or-a_kl}. Hence, the right-hand side of \cref{d_ij(a_kla_st-a_sta_kl-(q-q-inv)a_kta_sl)} equals
	\begin{align}\label{d_ij(a_kla_st-a_sta_kl-(q-q-inv)a_kta_sl)-expanded-3}
		(q-q\m)(a_{it}a_{sj}a_{kl}-a_{kl}a_{it}a_{sj}-(q\m-q)a_{it}a_{kj}a_{sl}).
	\end{align}
	By \cref{a_ija_kl=a_kla_ij-for-k<i<=j<l,a_kla_ij-a_ija_kl=(q-inv-q)a_ila_kj} we have
	\begin{align*}
		a_{it}a_{sj}a_{kl}-a_{kl}a_{it}a_{sj}=a_{it}a_{sj}a_{kl}-a_{it}a_{kl}a_{sj}=a_{it}(a_{sj}a_{kl}-a_{kl}a_{sj})=(q\m-q)a_{it}a_{kj}a_{sl},
	\end{align*}
	whence \cref{d_ij(a_kla_st-a_sta_kl-(q-q-inv)a_kta_sl)-expanded-3} equals $0$. Thus, \cref{d_ij(a_kla_st-a_sta_kl-(q-q-inv)a_kta_sl)} is zero.

    \textit{Case 2.2.1.2:} $j=l$. Then $\sg_{ij}(a_{kl})=qa_{kj}$ by \cref{sg_ij(a_kl)=qa_kl-or-a_kl}. Hence, the right-hand side of \cref{d_ij(a_kla_st-a_sta_kl-(q-q-inv)a_kta_sl)} equals
    \begin{align}\label{d_ij(a_kla_st-a_sta_kl-(q-q-inv)a_kta_sl)-expanded-3.1}
		(q-q\m)(a_{it}a_{sj}a_{kj}-qa_{kj}a_{it}a_{sj}-(q\m-q)a_{it}a_{kj}a_{sj}).
	\end{align}
	By \cref{a_ija_kj=qa_kja_ij,a_ija_kl=a_kla_ij-for-k<i<=j<l} we have
    \begin{align*}
        a_{it}a_{sj}a_{kj}-qa_{kj}a_{it}a_{sj}=q\m a_{it}a_{kj}a_{sj}-qa_{it}a_{kj}a_{sj}=(q\m-q)a_{it}a_{kj}a_{sj},
    \end{align*}
    whence \cref{d_ij(a_kla_st-a_sta_kl-(q-q-inv)a_kta_sl)-expanded-3.1} equals zero. Thus, \cref{d_ij(a_kla_st-a_sta_kl-(q-q-inv)a_kta_sl)} is zero.
    
	\textit{Case 2.2.2:} $k<i\le j\le l$, but $i\le t<j$ does not hold. Then $d_{ij}(a_{st})=d_{ij}(a_{kt})=0$ by \cref{d_ij(a_kl)=(q-q-inv)a_ila_kj-or-0}. Thus, \cref{d_ij(a_kla_st-a_sta_kl-(q-q-inv)a_kta_sl)} is zero.
	
	\textit{Case 3:} $k=i$. Then $l<j$, so we have $s<k=i\le t<l<j$. Then $d_{ij}(a_{kl})=d_{ij}(a_{kt})=0$, $d_{ij}(a_{st})=(q-q\m)a_{it}a_{sj}$, $d_{ij}(a_{sl})=(q-q\m)a_{il}a_{sj}$ by \cref{d_ij(a_kl)=(q-q-inv)a_ila_kj-or-0} and $\sg_{ij}(a_{kt})=qa_{kt}$, $\sg_{ij}(a_{kl})=qa_{kl}$ by \cref{sg_ij(a_kl)=qa_kl-or-a_kl}. Hence, the right-hand side of \cref{d_ij(a_kla_st-a_sta_kl-(q-q-inv)a_kta_sl)} equals
	\begin{align}\label{d_ij(a_kla_st-a_sta_kl-(q-q-inv)a_kta_sl)-expanded-4}
		(q-q\m)(qa_{kl}a_{it}a_{sj}-a_{it}a_{sj}a_{kl}-(q^2-1)a_{kt}a_{il}a_{sj}).
	\end{align}
	By \cref{a_ija_ik=qa_ika_ij,a_ija_kl=a_kla_ij-for-k<i<=j<l} we have
	\begin{align*}
		qa_{kl}a_{it}a_{sj}-a_{it}a_{sj}a_{kl}=q^2a_{it}a_{kl}a_{sj}-a_{it}a_{kl}a_{sj}=(q^2-1)a_{it}a_{kl}a_{sj}=(q^2-1)a_{kt}a_{il}a_{sj},
	\end{align*}
	whence \cref{d_ij(a_kla_st-a_sta_kl-(q-q-inv)a_kta_sl)-expanded-4} equals $0$. Thus, \cref{d_ij(a_kla_st-a_sta_kl-(q-q-inv)a_kta_sl)} is zero.
\end{proof}

\begin{proposition}\label{d_ij-pres-R_kl}
	For all $(i,j)\in P^2_\le$ with $(i,j)>(1,1)$, we have $J_{ij}\sst \ker{d_{ij}}$.
\end{proposition}
\begin{proof}
	We know by \cref{d_ij-pres-a_ija_kj=qa_kja_ij,d_ij-pres-a_ija_kl=a_kla_ij-for-k<=l<i<=j,d_ij-pres-a_ija_kl=a_kla_ij-for-k<i<=j<l,d_ij-pres-a_kla_ij-a_ija_kl=(q-inv-q)a_ila_kj,d_j-pres-a_ija_ik=qa_ika_ij} that $d_{ij}(p)=0$ for any relation $p=0$ from $\bigcup_{(k,l)<(i,j)}R_{kl}$. Then for any word $w$ over $\{a_{kl}:a_{kl}<a_{ij}\}$ by \cref{d_ij(uv)=d_ij(u)v+sg_ij(u)d_ij(v),sg_ij-pres-R_kl} we have
	\begin{align*}
		d_{ij}(pw)=d_{ij}(p)w+\sg_{ij}(p)d_{ij}(w)=0\text{ and }d_{ij}(wp)=d_{ij}(w)p+\sg_{ij}(w)d_{ij}(p)=0.
	\end{align*}
	By linearity, $d_{ij}(f)=0$ for any $f\in J_{ij}$. 
\end{proof}

\begin{corollary}\label{d_ij-is-dg_ij-der}
	There is a unique $\sg_{ij}$-derivation of $A_{ij}$ whose value at (the equivalence class of) $a_{kl}$ is given by the right-hand side of \cref{d_ij(a_kl)=(q-q-inv)a_ila_kj-or-0} in $A_{ij}$.
\end{corollary}
\begin{proof}
	By \cref{d_ij-pres-R_kl}, $d_{ij}$ induces a well-defined linear map $A_{ij}\to A_{ij}$ whose value at $a_{kl}+J_{ij}$ is given by the right-hand side of \cref{d_ij(a_kl)=(q-q-inv)a_ila_kj-or-0}. In view of \cref{d_ij(uv)=d_ij(u)v+sg_ij(u)d_ij(v)} the induced map is a $\sg_{ij}$-derivation of $A_{ij}$. Since $\{a_{kl}+J_{ij}:a_{kl}<a_{ij}\}$ generates $A_{ij}$, such a $\sg_{ij}$-derivation is unique.
\end{proof}

\begin{theorem}\label{T_q(n)-is-iterated-Ore-extension}
	The algebra $T_q(n)$ is isomorphic to  $K[a_{11};\sg_{11},d_{11}][a_{12};\sg_{12},d_{12}]\dots[a_{nn};\sg_{nn},d_{nn}]$, where $\sg_{11}=\id_K$ and $d_{11}=0$.
\end{theorem}
\begin{proof}
	For all $(i,j)\in P^2_\le$ denote
	\begin{align*}
		O_{ij}&=K[a_{11};\sg_{11},d_{11}][a_{12};\sg_{12},d_{12}]\dots[a_{ij};\sg_{ij},d_{ij}],\\
		(i,j)^+&=\min\{(s,t)\in P^2_\le\cup\{(n,n+1)\}: (s,t)>(i,j)\}.
	\end{align*}
	Since $T_q(n)=A_{n,n+1}=A_{nn^+}$, the theorem will be proved if we show that
	$
		A_{ij^+}\cong O_{ij}
	$
    for all $(i,j)\in P^2_\le$.
	More precisely, we are going to show by induction on $(i,j)$ that there is a (unique) algebra isomorphism 
	\begin{align*}
		\vf_{ij}:A_{ij^+}\to O_{ij}
	\end{align*}
	sending the equivalence class of $a_{kl}$ to $a_{kl}$ for all $(k,l)<(i,j)^+$, i.e. for all $(k,l)\le(i,j)$. 

	\textit{The base case:} $(i,j)=(1,1)$. Then $(i,j)^+=(1,2)$. Since the unique $(k,l)\in P^2_\le$ with $(k,l)<(1,2)$ is $(1,1)$ and $R_{11}=\emptyset$, we have
	\begin{align*}
		A_{11^+}=A_{12}=K\gen{a_{11}}=K[a_{11}]=K[a_{11};\id,0].
	\end{align*}
	The last algebra is $O_{11}$, because $A_{11}=K$, $\sg_{11}=\id$ and $d_{11}=0$. Thus, $\vf_{11}=\id_{K[a_{11}]}$.
	
\textit{The induction step.} Let $(i,j)>(1,1)$ and assume that there is an isomorphism $\vf_{kl}:A_{kl^+}\to O_{kl}$ for all $(k,l)<(i,j)$. 
	Obviously, $((i,j)^-)^+=(i,j)$, so by the induction hypothesis there is a unique algebra isomorphism 
	$
		\vf_{ij^-}:A_{ij}\to O_{ij^-}
	$
	sending the equivalence class of $a_{kl}$ to $a_{kl}$ for all $(k,l)<(i,j)$. 
	 Observe that $A_{ij^+}$ is the quotient of $K\gen{a_{kl}:(k,l)\le(i,j)}$ by $\bigcup_{(k,l)\le(i,j)}R_{kl}$. Define the homomorphism
	\begin{align*}
		\psi_{ij}:K\gen{a_{kl}:(k,l)\le(i,j)}\to O_{ij}=O_{ij^-}[a_{ij};\sg_{ij},d_{ij}]
	\end{align*}
	by $\psi_{ij}(a_{kl})=a_{kl}$ for all $(k,l)\le(i,j)$. By the induction hypothesis the elements $a_{kl}$ with $(k,l)<(i,j)$ satisfy all the relations from $\bigcup_{(k,l)<(i,j)}R_{kl}$ in $O_{ij^-}$, and hence in $O_{ij}$. Let us show that the relations from $R_{ij}$ (involving $a_{ij}$) also hold in $O_{ij}$. Indeed, by \cref{sg_ij(a_kl)=qa_kl-or-a_kl,d_ij(a_kl)=(q-q-inv)a_ila_kj-or-0} we have
	\begin{align*}
		a_{ij}a_{kj}&=\sg_{ij}(a_{kj})a_{ij}+d_{ij}(a_{kj})=qa_{kj}a_{ij},\ k<i\le j,\\
		a_{ij}a_{ik}&=\sg_{ij}(a_{ik})a_{ij}+d_{ij}(a_{ik})=qa_{ik}a_{ij},\ i\le k<j,\\
		a_{ij}a_{kl}&=\sg_{ij}(a_{kl})a_{ij}+d_{ij}(a_{kl})=a_{kl}a_{ij},\ k\le l<i\le j\text{ or }k<i\le j<l,\\
		a_{ij}a_{kl}&=\sg_{ij}(a_{kl})a_{ij}+d_{ij}(a_{kl})=a_{kl}a_{ij}+(q-q\m)a_{il}a_{kj},\ k<i\le l<j.
	\end{align*}
	Hence, there is a well-defined algebra homomorphism $\vf_{ij}:A_{ij^+}\to O_{ij}$ sending the equivalence class of $a_{kl}$ to $a_{kl}$ for all $(k,l)\le(i,j)$. It is obviously surjective, because $\{a_{kl}:(k,l)\le (i,j)\}$ generates $O_{ij}$. Since the ordered monomials $a_{11}^{\e_{11}}a_{12}^{\e_{12}}\cdots a_{ij}^{\e_{ij}}$ form a $K$-linear basis of $O_{ij}$, we can define a $K$-linear map $\eta_{ij}:O_{ij}\to A_{ij^+}$ sending such a monomial to its equivalence class in $A_{ij^+}$. Since $\eta_{ij}\circ\vf_{ij}$ acts as the identity map on the $J_{ij}$-classes of ordered monomials, then $\eta_{ij}\circ\vf_{ij}=\id$ by \cref{classes-ord-mon-span-A_ij}, so that $\vf_{ij}$ is injective. Thus, $\vf_{ij}$ is an isomorphism.
\end{proof}

The following is a consequence of \cref{T_q(n)-is-iterated-Ore-extension} and \cite[Proposition 2.1.1]{Cohn-Skew}.

\begin{corollary}\label{basis_T_q(n)} 
The algebra $T_q(n)$ is a (non-commutative) domain. The ordered monomials $a_{11}^{\e_{11}}a_{12}^{\e_{12}}\cdots a_{nn}^{\e_{nn}}$ with $\e_{ij}\in\NN$, $1\le i\le j\le n$, form a $K$-linear basis of $T_q(n)$.
\end{corollary}
    
Recall from~\cite{Faddeev-Reshetikhin-Takhtadzhan89} (and, more explicitly, from~\cite[IV.10]{Kassel}) that the \textit{quantum (full) $n\times n$ matrix algebra $M_q(n)$} is the quotient of $K\gen{a_{ij}:1\le i,j\le n}$ by the relations
\begin{align}
	a_{kj}a_{ij}&=qa_{ij}a_{kj},\hspace{-3cm}&& i<k,\ \forall j,\label{a_jka_ik=qa_ika_jk-full}\\
	a_{il}a_{ij}&=qa_{ij}a_{il},\hspace{-3cm}&& j<l,\ \forall i,\label{a_kja_ki=qa_kia_kj-full}\\
	a_{kl}a_{ij}&=a_{ij}a_{kl},\hspace{-3cm}&& i<k,\  l<j,\label{a_jka_il=a_ila_jk-full}\\
	a_{kl}a_{ij}-a_{ij}a_{kl}&=(q-q\m)a_{kj}a_{il},\hspace{-3cm}&& i<k,\  j<l.\label{a_ika_jl-a_jla_ik=(q-inv-q)a_jka_il-full}
\end{align}
Moreover, $M_q(n)$ is a bialgebra with comultiplication $\Dl:M_q(n)\to M_q(n)\otimes M_q(n)$ and counit $\ve:M_q(n)\to K$, given by $\Dl(a_{ij})=\sum_{k=1}^n a_{ik}\otimes a_{kj}$ and $\ve(a_{ij})=\dl_{ij}$, $1\le i,j\le n$.

\begin{proposition}\label{T_iso_M}
	The algebra $T_q(n)$ is isomorphic to the quotient of $M_q(n)$ by the ideal generated by $\{a_{ij}: i>j\}$.
\end{proposition}
\begin{proof}
	Let $\vf:K\gen{a_{ij}:1\le i,j\le n}\to T_q(n)$ be the unique algebra homomorphism such that
	\begin{align}\label{vf(a_ij)=a_ij-or-0}
		\vf(a_{ij})=
		\begin{cases}
			a_{ij}, & i\le j,\\
			0, & i>j.
		\end{cases}
	\end{align}
	We are going to show that $\vf$ preserves the relations \cref{a_jka_ik=qa_ika_jk-full,a_kja_ki=qa_kia_kj-full,a_jka_il=a_ila_jk-full,a_ika_jl-a_jla_ik=(q-inv-q)a_jka_il-full}.
	
	Let $1\le i<k\le n$ and $1\le j\le n$. If $k\le j$, then $i<j$, so $\vf(a_{kj}a_{ij}-qa_{ij}a_{kj})=a_{kj}a_{ij}-qa_{ij}a_{kj}=0$ by \cref{a_jka_ik=qa_ika_jk-upper-triang}. Otherwise, $\vf(a_{kj})=0$, so $\vf(a_{jk}a_{ik})=\vf(a_{ik}a_{jk})=0$. Thus, $\vf$ preserves \cref{a_jka_ik=qa_ika_jk-full}.
    
    Similarly, let $1\le j<l\le n$ and $1\le i\le n$. If $i\le j$, then $i<l$, whence $\vf(a_{il}a_{ij}-qa_{ij}a_{il})=a_{il}a_{ij}-qa_{ij}a_{il}=0$ by \cref{a_kja_ki=qa_kia_kj-upper-triang}. Otherwise, $\vf(a_{ij})=0$, and we have $\vf(a_{il}a_{ij})=\vf(a_{ij}a_{il})=0$. Thus, $\vf$ preserves \cref{a_kja_ki=qa_kia_kj-full}.
	
	Let $1\le i<k\le n$ and $1\le l<j\le n$. If $k\le l$, then $i<j$, so $\vf(a_{kl}a_{ij}-a_{ij}a_{kl})=a_{kl}a_{ij}-a_{ij}a_{kl}=0$ by \cref{a_jka_il=a_ila_jk-upper-triang}. Now let $k>l$. Then $\vf(a_{kl})=0$, and we have $\vf(a_{kl}a_{ij})=\vf(a_{ij}a_{kl})=0$. Thus, $\vf$ preserves \cref{a_jka_il=a_ila_jk-full}.
    
    Let $1\le i<k\le n$ and $1\le j<l\le n$.
    If $k\le j$, then $i<j$, $i<l$ and $k<l$, whence
	\begin{align*}
		\vf(a_{kl}a_{ij}-a_{ij}a_{kl}-(q-q\m)a_{kj}a_{il})=a_{kl}a_{ij}-a_{ij}a_{kl}-(q-q\m)a_{kj}a_{il}=0
	\end{align*}
	by \cref{a_ika_jl-a_jla_ik=(q-inv-q)a_jka_il-upper-triang}. Now let $k>j$. Then $\vf(a_{kj})=0$, so $\vf(a_{kj}a_{il})=0$. If $i\le j$ and $k\le l$, then $\vf(a_{kl}a_{ij}-a_{ij}a_{kl})=a_{kl}a_{ij}-a_{ij}a_{kl}=0$ by \cref{a_jla_ik=a_ika_jl-upper-triang}. Otherwise, $\vf(a_{ij})=0$ or $\vf(a_{kl})=0$, so $\vf(a_{ij}a_{kl})=\vf(a_{kl}a_{ij})=0$. Thus, $\vf$ preserves \cref{a_ika_jl-a_jla_ik=(q-inv-q)a_jka_il-full}.
	
	It follows that there is a unique homomorphism $M_q(n)\to T_q(n)$ whose value at $a_{ij}\in M_q(n)$ is given by the right-hand side of \cref{vf(a_ij)=a_ij-or-0}. We denote it by the same letter $\vf$. Obviously, $\vf$ is surjective, because the elements $a_{ij}$, $1\le i\le j\le n$, generate $T_q(n)$. Let us find the kernel of $\vf$. By \cite[Theorem I.2.7]{Brown-Goodearl} the ordered monomials $a_{11}^{\e_{11}}a_{12}^{\e_{12}}\cdots a_{nn}^{\e_{nn}}$ with $1\le i,j\le n$ and $\e_{11},\e_{12},\dots,\e_{nn}\in\NN$ form a $K$-linear basis of $M_q(n)$. Let $p$ be a linear combination of such monomials and write $p=p_1+p_2$, where $p_1$ is the part of $p$ corresponding to the monomials involving only $a_{ij}$ with $i\le j$ and $p_2$ is the part of $p$ corresponding to the monomials having at least one variable $a_{ij}$ with $i>j$. By \cref{vf(a_ij)=a_ij-or-0} we have $\vf(p)=p_1$ seen as an element of $T_q(n)$. So, if $\vf(p)=0$, then by \cref{T_q(n)-is-iterated-Ore-extension} the coefficients of $p_1$ are zero, whence $p=p_2$. This shows that $\ker(\vf)$ is contained in the ideal generated by $\{a_{ij}: i>j\}$. The converse inclusion is obvious by \cref{vf(a_ij)=a_ij-or-0}.
\end{proof}

Let $\bar\vf: \frac{M_q(n)}{\langle a_{ij} : i>j\rangle}\to  T_q(n)$ be the isomorphism given in \cref{T_iso_M}. We denote the class of $a_{ij}$ in $M_q(n)/\langle a_{ij} : i>j\rangle$ by $a_{ij}$ too. So $\bar\vf(a_{ij})=a_{ij}$ for $1\le i\le j\le n$.

\begin{corollary}\label{bialgebra_isomorphism}
There are algebra morphisms $\Dl_T:T_q(n)\to T_q(n)\otimes T_q(n)$ and $\ve_T:T_q(n)\to K$, such that 
$$\Dl_T(a_{ij})=\sum_{k=i}^ja_{ik}\otimes a_{kj} \ \text{ and } \ \ve_T(a_{ij})=\dl_{ij}, \ 1\le i\le j\le n.$$
These define a bialgebra structure on $T_q(n)$ and $\bar\vf: \frac{M_q(n)}{\langle a_{ij} : i>j\rangle}\to  T_q(n)$ is a bialgebra isomorphism.
\end{corollary}
\begin{proof}
    Denote by $I=\langle a_{ij} : i>j\rangle$. Then $I$ is a coideal of $M_q(n)$, as for all $i>j$,
\begin{align*}
\Dl(a_{ij})&=\sum_{k=1}^n a_{ik}\otimes a_{kj}=\sum_{k=1}^j a_{ik}\otimes a_{kj}+\sum_{k=j+1}^n a_{ik}\otimes a_{kj}\in I\otimes M_q(n)+M_q(n)\otimes I
\end{align*}
and $\ve(a_{ij})=0$. It follows that $M_q(n)/I$ is a bialgebra. Thus, if we define $\Dl_T:T_q(n)\to T_q(n)\otimes T_q(n)$ and $\ve_T:T_q(n)\to K$ by $\Dl_T=(\bar\vf\otimes \bar\vf)\circ\Dl\circ\bar\vf\m$ and $\ve_T=\ve\circ\bar\vf\m$, then $T_q(n)$ becomes a bialgebra such that $\bar\vf$ is a bialgebra isomorphism. Moreover, for $1\le i\le j\le n$,
\begin{align*}
\Dl_T(a_{ij})&=(\bar\vf\otimes \bar\vf)(\Dl(\bar\vf\m(a_{ij})))=(\bar\vf\otimes \bar\vf)(\Dl(a_{ij}))=(\bar\vf\otimes \bar\vf)\left(\sum_{k=i}^ja_{ik}\otimes a_{kj}\right)=\sum_{k=i}^ja_{ik}\otimes a_{kj}
\end{align*}
and $\ve_T(a_{ij})=(\ve\circ\bar\vf\m)(a_{ij})=\ve(a_{ij})=\dl_{ij}$. 
\end{proof}

We conclude this section by computing the center of $T_q(n)$.

Observe firstly that
\begin{align}
		a_{ii}a_{jj}&=a_{jj}a_{ii},\ 1\le i,j\le n, \label{a_iia_jj=a_jja_ii}
\end{align}
by \cref{a_jla_ik=a_ika_jl-upper-triang}.

\begin{lemma}\label{commut-a_ij-prod-a_xx}
Let $J\sst \{1,\dots,n\}$ and $1\le i<j\le n$. Then the following equality holds in $T_q(n)$:
\begin{align}\label{a_ij.prod-a_kk=q^(-2|X-cap-[i_j]|).prod-a_kk.a_ij}
	a_{ij}\left(\prod_{k\in J}a_{kk}\right)=q^m\left(\prod_{k\in J}a_{kk}\right)a_{ij},
\end{align}
where $m=|J\cap\{i\}|-|J\cap\{j\}|$.
\end{lemma}
\begin{proof}
We have $a_{ij}a_{ii}=qa_{ii}a_{ij}$ by \cref{a_kja_ki=qa_kia_kj-upper-triang}, $a_{ij}a_{jj}=q^{-1}a_{jj}a_{ij}$ by \cref{a_jka_ik=qa_ika_jk-upper-triang}, $a_{ij}a_{kk}=a_{kk}a_{ij}$ for all $i<k<j$, by \cref{a_jka_il=a_ila_jk-upper-triang} and $a_{ij}a_{kk}=a_{kk}a_{ij}$ whenever $k<i$ or $k>j$, by \cref{a_jla_ik=a_ika_jl-upper-triang}, whence \cref{a_ij.prod-a_kk=q^(-2|X-cap-[i_j]|).prod-a_kk.a_ij}.
\end{proof}
	
Set $\dett:=\prod_{i=1}^n a_{ii}\in T_q(n)$.
	
\begin{corollary}\label{det_a_ij}
	We have $\dett \in Z( T_q(n))$.	
\end{corollary}
\begin{proof}
By \cref{commut-a_ij-prod-a_xx}, $\dett a_{ij}=a_{ij}\dett$ for all $1\le i<j\le n$, and $\dett a_{ii}=a_{ii}\dett$ for all $i=1,\ldots,n$ by \cref{a_iia_jj=a_jja_ii}. Thus $\dett \in Z( T_q(n))$.	
\end{proof}

\begin{proposition}\label{center_T_q(n)}
If $q$ is not a root of unity, then $Z(T_q(n))=K[\dett]$.
\end{proposition}
\begin{proof}
By \cref{det_a_ij}, $K[\dett]\subseteq Z(T_q(n))$. Lef $f\in Z(T_q(n))$. By \cref{basis_T_q(n)}, $f=\sum_{\e}\alpha_\e a^\e$ with $\alpha_\e\in K$, $a^\e:=a_{11}^{\e_{11}}a_{12}^{\e_{12}}\cdots a_{nn}^{\e_{nn}}$ with $\e_{ij}\in\NN$, $1\le i\le j\le n$. By \cref{a_iia_jj=a_jja_ii,a_ij.prod-a_kk=q^(-2|X-cap-[i_j]|).prod-a_kk.a_ij}, we have
$$0=[f,a_{11}]=\sum_{\e}(q^{\e_{12}+\cdots+\e_{1n}}-1)\alpha_\e a_{11} a^\e$$
and, therefore,
\begin{align}
    \e_{12}=\cdots=\e_{1n}=0 \text{ for all } \e \text{ such that } \alpha_{\e}\neq 0. \label{e_1j=0}
\end{align}
Analogously, if $n>2$ then it follows from \cref{a_iia_jj=a_jja_ii,a_ij.prod-a_kk=q^(-2|X-cap-[i_j]|).prod-a_kk.a_ij,e_1j=0} that
$$0=[f,a_{22}]=\sum_{\e}(q^{\e_{23}+\cdots+\e_{2n}}-1)\alpha_\e a_{22} a^\e$$
and, therefore,
$$\e_{23}=\cdots=\e_{2n}=0 \text{ for all } \e \text{ such that } \alpha_{\e}\neq 0.$$
Proceeding in this way, we obtain
\begin{align}
    \e_{ij}=0, \ 1\le i<j\le n, \text{ for all } \e \text{ such that } \alpha_{\e}\neq 0. \label{e_ij=0}
\end{align}
Now, if $1\le k<l\le n$, then by \cref{e_ij=0,a_ij.prod-a_kk=q^(-2|X-cap-[i_j]|).prod-a_kk.a_ij}, 
$$0 =[f,a_{kl}]=\sum_{\e}(1-q^{\e_{kk}-\e_{ll}})\alpha_\e a^\e a_{kl}.$$
Thus
\begin{align}
    \e_{kk}=\e_{ll}, \ 1\le k,l\le n, \text{ for all } \e \text{ such that } \alpha_{\e}\neq 0. \label{e_kk=e_ll}
\end{align}
Therefore, $f\in K[\dett]$, by \cref{e_ij=0,e_kk=e_ll}. 
\end{proof}

\section{The Hopf algebras $UT_q(n)$ and $ST_q(n)$}\label{sec-Hopf-U-S}

\subsection{The Hopf algebra $UT_q(n)$}

Now, we will use some notations and results about Ore localization that can be found in \cite[pp.~299-302]{Lam_LMR}.
As an immediate consequence of \cref{det_a_ij} we get the following.

\begin{corollary}
    The set $\Sigma=\{\dett,\dett^2,\dett^3,\ldots\}$ is a denominator set of $T_q(n)$.
\end{corollary}

\begin{definition}\label{def-UTqn}
      Define $UT_q(n)$ to be the localization $T_q(n)\Sigma^{-1}$ of $T_q(n)$ by $\Sigma$. 
\end{definition}

\begin{remark}
   Since $T_q(n)$ is a domain, then so is $UT_q(n)$.
\end{remark}

\begin{proposition}\label{center_UT_q(n)}
If $q$ is not a root of unity, then $Z(UT_q(n))=K[\dett^{\pm 1}]$.
\end{proposition}
\begin{proof}
Since $\dett \in Z(T_q(n))$, then $K[\dett^{\pm 1}]\subseteq Z(UT_q(n))$. On the other hand, if $f\in T_q(n)$ and $m\in\mathds N$ are such that $f\dett^{-m}\in Z(UT_q(n))$, then in particular $f\dett^{-m}g=gf\dett^{-m}$ for all $g\in T_q(n)$, i.e. $(fg)\dett^{-m}=(gf)\dett^{-m}$. Thus $f\in Z(T_q(n))$ and therefore $f\dett^{-m} \in K[\dett^{\pm 1}]$, by \cref{center_T_q(n)}.
\end{proof}

In $M_q(n)$, consider the quantum determinant $\detm=\sum_{\sigma\in S_n}(-q)^{-l(\sigma)}a_{1\sigma(1)}\cdots a_{n\sigma(n)}$ (where $l(\sigma)$ is the length of a minimal decomposition of the permutation $\sigma$ in product of transpositions). Recall (from~\cite{Takeuchi90} and \cite[IV.10]{Kassel}) that $M_q(n)$ is domain and $\detm$ is a group-like element, i.e., $\Delta(\detm)=\detm\otimes \detm$, and $\ve(\detm)=1$. Moreover, $\detm\in Z(M_q(n))$ which implies that $\Gamma=\{\detm,\detm^2,\detm^3,\ldots\}$ is a denominator set of $M_q(n)$ and the localization $=M_q(n)\Gamma^{-1}$ is denoted by $GL_q(n)$. Then $GL_q(n)$ is a domain and $\detm\m\in Z(GL_q(n))$. The bialgebra structure on $M_q(n)$ extends uniquely to $GL_q(n)$. Moreover, $GL_q(n)$ has an antipode $S$ given by
$$S(a_{ij})=(-q)^{j-i}\detm\m |A_{ji}|=(-q)^{j-i}|A_{ji}|\detm\m,$$
where $|A_{ji}|$ denotes the quantum determinant of the $(n-1)\times(n-1)$ minor obtained by removing the $j$-th row and the $i$-th column of the matrix $(a_{ij})$.

\begin{lemma}\label{J_Hopf_ideal}
Consider the ideal $J=\langle a_{ij} : i>j\rangle$ of $GL_q(n)$. Then $J$ is a Hopf ideal of $GL_q(n)$.
\end{lemma}
\begin{proof}
    For all $i>j$,
\begin{align*}
\Dl(a_{ij})&=\sum_{k=1}^n a_{ik}\otimes a_{kj}=\sum_{k=1}^j a_{ik}\otimes a_{kj}+\sum_{k=j+1}^n a_{ik}\otimes a_{kj}\in J\otimes M_q(n)+M_q(n)\otimes J
\end{align*}
and $\ve(a_{ij})=0$. It follows that $J$ is a coideal of $GL_q(n)$. Now, we shall prove that $S(a_{ij})\in J$ for all $i>j$. To do so it is enough to prove that there exists in each summand of $|A_{ji}|$ a factor $a_{kl}$ such that $k>l$. Fixed $i>j$ both in $\{1,\ldots,n\}$, denote by $S_{ij}$ the set of bijections from $C_j=\{1,\ldots,n\}\setminus \{j\}$ to $C_i=\{1,\ldots,n\}\setminus\{i\}$. We can write
$$|A_{ji}|=\sum_{\sigma\in S_{ij}}\left(\prod_{k\in C_j}a_{k\sigma(k)}\right),$$
where $\prod_{k\in C_j}a_{k\sigma(k)}=a_{1\sigma(1)}\cdots a_{j-1,\sigma(j-1)}a_{j+1,\sigma(j+1)}\cdots a_{n\sigma(n)}$. Let us use induction on $n$. For $n=2$, necessarily $j=1$ and $i=2$ and there is only one $a_{k\sigma(k)}=a_{21}$ which is already in the ideal. Suppose now that the result holds for $n$ and let us prove it for $n+1$. For $n+1$, since $i>j$, necessarily $j<n+1$ and every summand has a factor $a_{n+1,\sigma(n+1)}$. For all $\sigma\in S_{ij}$ such that $\sigma(n+1)\neq n+1$, $a_{n+1,\sigma(n+1)}\in J$ and so is the summand that contains that factor. The remaining summands may be written as $|Y_{ji}|a_{n+1,n+1}$ where $|Y_{ji}|$ denotes the quantum determinant of the matrix of order $(n-1)\times (n-1)$ obtained from $A_{ji}$ by the removal of the last line and the last column and the result follows by the inductive step.
\end{proof}

\begin{proposition}\label{UT_iso_GL}
	The algebra $UT_q(n)$ is isomorphic to the quotient of $GL_q(n)$ by the ideal generated by $\{a_{ij}: i>j\}$.
\end{proposition}
\begin{proof}
Since $UT_q(n)$ and $GL_q(n)$ are domains, the universal $\Sigma$-inverting homomorphism $i_T:T_q(n)\to UT_q(n)$ and the universal $\Gamma$-inverting homomorphism $i_M:M_q(n)\to GL_q(n)$ are injective. So we will identify the image of an element in the domain with itself, for both $i_T$ and $i_M$.
As in \cref{J_Hopf_ideal}, we denote $J=\langle a_{ij} : i>j\rangle$. Consider the homomorphism $\vf: M_q(n)\to T_q(n)$ whose value at $a_{ij}$ is given by the right-hand side of \cref{vf(a_ij)=a_ij-or-0}. Given a permutation $\sg\in S_n$, $\sg\neq\id$, let $m=\max\{k\in\{1,\ldots,n\} : \sg(k)\neq k\}$. Then $\vf(a_{m\sg(m)})=0$. Thus, $\vf(\detm)=\dett$ which is an invertible element in $UT_q(n)$. By the universal property of localization, there exists a homomorphism $\psi: GL_q(n) \to UT_q(n)$ whose value at $a_{ij}$ is given by the right-hand side of \cref{vf(a_ij)=a_ij-or-0}. It follows that $J\subseteq \ker(\psi)$. On the other hand, consider $f\in \ker(\psi)$, $f=p\detm^{-m}$, with $p\in M_q(n)$ and $m$ a non-negative integer. Write $p=p_1+p_2$, where $p_1$ is the part of $p$ corresponding to the monomials involving only $a_{ij}$ with $i\le j$ and $p_2$ is the part of $p$ corresponding to the monomials having at least one variable $a_{ij}$ with $i>j$. By \cref{vf(a_ij)=a_ij-or-0} we have $0=\psi(f)=(\vf(p_1)+\vf(p_2))\vf(\detm)^{-m}=\vf(p_1)\dett^{-m}$, so $p_1=0$. Thus, $f=p_2\detm^{-m}\in J$. Since $\vf$ is surjective and $\dett=\vf(\detm)$, then $\psi$ is surjective. 
\end{proof}

Let $\bar\psi: \frac{GL_q(n)}{\langle a_{ij} : i>j\rangle}\to UT_q(n)$ be the isomorphism given in \cref{UT_iso_GL}. We denote the class of $a_{ij}$ in $GL_q(n)/\langle a_{ij} : i>j\rangle$ by $a_{ij}$ too. So $\bar\psi(a_{ij})=a_{ij}$ for $1\le i\le j\le n$.

\begin{corollary}\label{cor:delta-epsilon-S-on-UT}
There are algebra morphisms $\Dl_U:UT_q(n)\to UT_q(n)\otimes UT_q(n)$ and $\ve_U:UT_q(n)\to K$, and an algebra and co-algebra antimorphism $S_U: UT_q(n)\to UT_q(n)$ such that 
$$\Dl_U(a_{ij})=\sum_{k=i}^ja_{ik}\otimes a_{kj}, \ \ \ve_U(a_{ij})=\dl_{ij}, \ \text{ and } \ S_U(a_{ij})=(-q)^{j-i}\dett\m |A_{ji}|, \ 1\le i\le j\le n,$$
where $|A_{ji}|$ denotes the quantum determinant $\mathrm{DET}_q$ of the $(n-1)\times(n-1)$ minor obtained by removing the $j$-th row and the $i$-th column of the matrix $(a_{ij})$.
These define a Hopf algebra structure on $UT_q(n)$ and $\bar\psi: \frac{GL_q(n)}{\langle a_{ij} : i>j\rangle}\to UT_q(n)$ is a Hopf isomorphism.
\end{corollary}
\begin{proof}
By \cref{J_Hopf_ideal}, $J=\langle a_{ij} : i>j\rangle$ is a Hopf ideal of $GL_q(n)$. Thus, if we define $\Dl_U:UT_q(n)\to UT_q(n)\otimes UT_q(n)$, $\ve_U:UT_q(n)\to K$, and $S_U: UT_q(n)\to UT_q(n)$ by $\Dl_U=(\bar\psi\otimes \bar\psi)\circ\Dl\circ\bar\psi\m$, $\ve_U=\ve\circ\bar\psi\m$, and $S_U=\bar\psi\circ S\circ{\bar\psi}\m$, then $UT_q(n)$ becomes a Hopf algebra such that $\bar\psi$ is a Hopf isomorphism. Moreover, for $1\le i\le j\le n$, $\Dl_U(a_{ij})=\sum_{k=i}^ja_{ik}\otimes a_{kj}$ and $\ve_U(a_{ij})=\dl_{ij}$ as it was done in \cref{bialgebra_isomorphism}, and 
\begin{align*}
 S_U(a_{ij}) & =(\bar\psi\circ S\circ{\bar\psi}\m)(a_{ij})=(\bar\psi\circ S)({\bar\psi}\m(a_{ij}))=\bar\psi(S(a_{ij}))={\bar\psi}((-q)^{j-i}\detm\m|A_{ji}|)\\
             & = (-q)^{j-i}\dett\m|A_{ji}|.
\end{align*}
\end{proof}

\subsection{The Hopf algebra $ST_q(n)$}

\begin{lemma}
		The ideal $(\dett-1)$ is also a Hopf ideal of $UT_q(n)$. 
	\end{lemma}
	\begin{proof}
		Since $\Dl_U(\dett-1)=\dett\otimes \dett-1\otimes 1=\dett\otimes(\dett-1)+(\dett-1)\otimes 1$ and $\ve_U(\dett-1)=1-1=0$, then $(\dett-1)$ is a coideal of $UT_q(n)$. Furthermore, $S_U(\dett)=\prod_{i=1}^n\dett^{-1}|A_{ii}|=\prod_{i=1}^n\dett^{-1}\prod_{j\ne i}a_{jj}=\dett^{-n}\cdot\dett^{n-1}=\dett^{-1}=\dett^{-1}(1-\dett )+1$, so that $(\dett-1)$ is a Hopf ideal.
	\end{proof}

\begin{definition}\label{def-STqn}
     Define $ST_q(n)$ to be the quotient Hopf algebra $UT_q(n)/(\dett-1)$.
\end{definition}

\begin{lemma}
		The ideal $(\dett-1)$ is also a coideal of the coalgebra $T_q(n)$. 
\end{lemma}
\begin{proof}
		Just note that $\Dl_U|_{T_q(n)}=\Dl_T$ and $\ve_U|_{T_q(n)}=\ve_T$.
\end{proof}
	
	\begin{proposition}\label{T_q(n)-over-(det-1)-cong-ST_q(n)}
		The bialgebras $T_q(n)/(\dett-1)$ and $ST_q(n)$ are isomorphic. Therefore, $T_q(n)/(\dett-1)$ is a Hopf algebra, which is isomorphic to the Hopf algebra $ST_q(n)$.
	\end{proposition}
\begin{proof}
    The inclusion $T_q(n)\to UT_q(n)$ composed with the projection $UT_q(n)\to ST_q(n)$ gives a homomorphism $\vf:T_q(n)\to ST_q(n)$ that maps $a_{ij}\in T_q(n)$ to $a_{ij}+(\dett-1)\in ST_q(n)$. Since $\vf(\dett-1)=0$, it induces the homomorphism $\Phi:T_q(n)/(\dett-1)\to ST_q(n)$, $\Phi(a_{ij}+(\dett-1))=a_{ij}+(\dett-1)$. Conversely, the projection $T_q(n)\to T_q(n)/(\dett-1)$ maps $\dett$ to a unit of $T_q(n)/(\dett-1)$, so by the universal property of an Ore localization there is a unique morphism $\psi:UT_q(n)\to T_q(n)/(\dett-1)$ such that $\psi(a_{ij})=a_{ij}+(\dett-1)$. Since $\psi(\dett-1)=0$, we have a well-defined homomorphism $\Psi:ST_q(n)\to T_q(n)/(\dett-1)$, $\Psi(a_{ij}+(\dett-1))=a_{ij}+(\dett-1)$. It is evident that $\Phi\circ\Psi$ and $\Psi\circ\Phi$ are identity maps.
\end{proof}

Denote by $\mathcal P_q$ the subalgebra of $UT_q(2)$ generated by $a_{11}^{\pm1}$ and $a_{12}$.

\begin{proposition}\label{ST_q(2)-cong-P_q}
    The algebra $ST_q(2)$ is isomorphic to $\mathcal P_q$. As a consequence, $ST_q(2)$ is a domain.
\end{proposition}
\begin{proof}
    The map $\vf:\{a_{11},a_{12},a_{22}\}\to \mathcal P_q$ given by $\vf(a_{11})=a_{11}$, $\vf(a_{12})=a_{12}$ and $\vf(a_{22})=a\m_{11}$ extends to a homomorphism of algebras $\vf:T_q(2)\to \mathcal P_q$, because $\vf(a_{22})\vf(a_{12})=a\m_{11} a_{12}=qa_{12}a\m_{11}=q\vf(a_{12})\vf(a_{22})$ and, obviously, $\vf(a_{12})\vf(a_{11})=q\vf(a_{11})\vf(a_{12})$, $\vf(a_{22})\vf(a_{11})=\vf(a_{11})\vf(a_{22})$. Since, moreover, $\vf(\de)=a_{11}a\m_{11}=1$, there is a well-defined homomorphism $T_q(2)/(\de-1)\to \mathcal P_q$, which, in view of \cref{T_q(n)-over-(det-1)-cong-ST_q(n)}, gives a homomorphism $\Phi:ST_q(2)\to \mathcal P_q$, $\Phi(a_{ij}+(\de-1))=\vf(a_{ij})$. Conversely, the inclusion $\mathcal P_q\to UT_q(2)$ composed with the projection $UT_q(2)\to ST_q(2)$ is a homomorphism $\Psi:\mathcal P_q\to ST_q(2)$, such that $\Psi(a_{11}^{\pm})=a_{11}^{\pm}+(\de-1)$ and $\Psi(a_{12})=a_{12}+(\de-1)$. Obviously, $(\Psi\circ\Phi)(a_{ij}+(\de-1))=a_{ij}+(\de-1)$ and $(\Phi\circ\Psi)(a_{ij})=a_{ij}$ for $(i,j)\in\{(1,1),(1,2)\}$. Now, $(\Psi\circ\Phi)(a_{22}+(\de-1))=\Psi(a\m_{11})=a\m_{11}+(\de-1)=a_{22}+(\de-1)$, where the last equality is due to $a\m_{11}=a_{22}-a\m_{11}(\de-1)$ in $UT_q(2)$. Hence, $\Psi\circ\Phi=\id$. Finally, $(\Phi\circ\Psi)(a\m_{11})=\Phi(a\m_{11}+(\de-1))=\Phi(a_{11}+(\de-1))\m=\vf(a_{11})\m=a\m_{11}$. Thus, $\Phi\circ\Psi=\id$.
\end{proof}

\section{Derivations of $T_q(2)$, $UT_q(2)$ and $ST_q(2)$}\label{sec-der}
Throughout this section we assume that $q$ is not a root of unity.

\subsection{Derivations of $T_q(2)$}
Since $T_q(2)$ is a quantum affine space by \cref{ident-T_q(2)}, we may apply~\cite[Theorem 1.2]{Alev-Chamarie} to describe the Lie algebra $\Der(T_q(2))$ of all derivations of $T_q(2)$. 

Given $(s,t)\in\{(1,1),(1,2),(2,2)\}$ and $\nu=(\nu_{11},\nu_{12},\nu_{22})\in\NN^3$, denote by $D_{st,\nu}$ the map $\{a_{11},a_{12},a_{22}\}\to K\gen{a_{11},a_{12},a_{22}}$  
sending $a_{st}$ to $a^\nu:=a_{11}^{\nu_{11}}a_{12}^{\nu_{12}}a_{22}^{\nu_{22}}$ and $a_{ij}$ to $0$ for $(i,j)\ne (s,t)$. By the Leibniz rule, 
$D_{st,\nu}$ uniquely extends to a derivation of $K\gen{a_{11},a_{12},a_{22}}$. Moreover, by \cref{ident-T_q(2)}, $D_{st,\nu}$ defines a derivation of $T_q(2)$ if and only if the following equalities hold in $T_q(2)$:
\begin{align}
	D_{st,\nu}(a_{22})a_{12}+a_{22}D_{st,\nu}(a_{12})&=q(D_{st,\nu}(a_{12})a_{22}+a_{12}D_{st,\nu}(a_{22})),\label{D(a_22a_12)=qD(a_12a_22)}\\
	D_{st,\nu}(a_{12})a_{11}+a_{12}D_{st,\nu}(a_{11})&=q(D_{st,\nu}(a_{11})a_{12}+a_{11}D_{st,\nu}(a_{12})),\label{D(a_12a_11)=qD(a_11a_12)}\\
	D_{st,\nu}(a_{11})a_{22}+a_{11}D_{st,\nu}(a_{22})&=D_{st,\nu}(a_{22})a_{11}+a_{22}D_{st,\nu}(a_{11}).\label{D(a_11a_22)=D(a_22a_11)}
\end{align} 

\begin{lemma}\label{dertypes}
	We have
	\begin{enumerate}
		\item\label{D_1_nu} $D_{11,\nu}$ defines a derivation of $T_q(2)$ if and only if $\nu_{12}=0$ and $\nu_{11}-\nu_{22}=1$;
		\item\label{D_2_nu} $D_{12,\nu}$ defines a derivation of $T_q(2)$ if and only if $\nu_{12}=1$;
		\item\label{D_3_nu} $D_{22,\nu}$ defines a derivation of $T_q(2)$ if and only if $\nu_{12}=0$ and $\nu_{22}-\nu_{11}=1$.
	\end{enumerate}
\end{lemma}
\begin{proof}
	\textit{\cref{D_1_nu}} Let $(s,t)=(1,1)$. Observe that \cref{D(a_12a_11)=qD(a_11a_12)} is equivalent to $a_{12}D_{11,\nu}(a_{11})=q D_{11,\nu}(a_{11})a_{12}$, i.e., $a_{12}\cdot a^\nu=q a^\nu\cdot a_{12}\iff (q^{\nu_{11}}-q^{1+\nu_{22}})a_{11}^{\nu_{11}}a_{12}^{\nu_{12}+1}a_{22}^{\nu_{22}}=0$. Since $q$ is not a root of unity, the latter is equivalent to $\nu_{11}-\nu_{22}=1$. Furthermore, \cref{D(a_11a_22)=D(a_22a_11)} reduces to $D_{11,\nu}(a_{11})a_{22}=a_{22}D_{11,\nu}(a_{11})\iff a^\nu\cdot a_{22}=a_{22}\cdot a^\nu\iff (1-q^{\nu_{12}})a_{11}^{\nu_{11}}a_{12}^{\nu_{12}}a_{22}^{\nu_{22}+1}=0\iff\nu_{12}=0$. Finally, \cref{D(a_22a_12)=qD(a_12a_22)} holds trivially for any $\nu$.
	
	\textit{\cref{D_2_nu}} Let $(s,t)=(1,2)$. We have \cref{D(a_12a_11)=qD(a_11a_12)} $\iff D_{12,\nu}(a_{12})a_{11}=qa_{11}D_{12,\nu}(a_{12})\iff a^\nu\cdot a_{11}=q a_{11}\cdot a^\nu\iff (q^{\nu_{12}}-q)a_{11}^{\nu_{11}+1}a_{12}^{\nu_{12}}a_{22}^{\nu_{22}}=0$, \cref{D(a_22a_12)=qD(a_12a_22)} $\iff a_{22}D_{12,\nu}(a_{12})=qD_{12,\nu}(a_{12})a_{22}\iff a_{22}\cdot a^\nu=qa^\nu\cdot a_{22}\iff (q^{\nu_{12}}-q)a_{11}^{\nu_{11}}a_{12}^{\nu_{12}}a_{22}^{\nu_{22}+1}=0$ and \cref{D(a_11a_22)=D(a_22a_11)} is trivially satisfied, giving the unique condition $\nu_{12}=1$.
	
	\textit{\cref{D_3_nu}} Let $(s,t)=(2,2)$. We have \cref{D(a_11a_22)=D(a_22a_11)} $\iff a_{11}D_{22,\nu}(a_{22})=D_{22,\nu}(a_{22})a_{11}\iff a_{11}\cdot a^\nu=a^\nu\cdot a_{11}\iff (1-q^{\nu_{12}})a_{11}^{\nu_{11}+1}a_{12}^{\nu_{12}}a_{22}^{\nu_{22}}=0$, \cref{D(a_22a_12)=qD(a_12a_22)} $\iff D_{22,\nu}(a_{22})a_{12}=qa_{12}D_{22,\nu}(a_{22})\iff a^\nu\cdot a_{12}=qa_{12} \cdot a^\nu\iff (q^{\nu_{22}}-q^{1+\nu_{11}})a_{11}^{\nu_{11}}a_{12}^{\nu_{12}+1}a_{22}^{\nu_{22}}=0$ and \cref{D(a_12a_11)=qD(a_11a_12)} is trivially satisfied, giving $\nu_{12}=0$ and $\nu_{22}-\nu_{11}=1$.
\end{proof}	

Following~\cite[1.2]{Alev-Chamarie}, set 
\begin{align*}
	D_{11}:=D_{11,(1,0,0)},\quad D_{12}:=D_{12,(0,1,0)},\quad D_{22}:=D_{22,(0,0,1)}.
\end{align*} 
Furthermore, if 
\begin{align*}
	\Lb_{st}=\{\nu\in\NN^3: \nu_{st}=0\text{ and }D_{st,\nu}\in\Der(T_q(2))\},    
\end{align*}
then \cref{dertypes} gives
\begin{align*}
	\Lb_{st}=\emptyset, \text{ for all }(s,t)\in\{(1,1),(1,2),(2,2)\},   
\end{align*}
so that
\begin{align*}
	E:=\Span_K\{D_{st,\nu}: 1\le s\le t\le 2\text{ and }\nu\in\Lb_{st}\}=\{0\}.
\end{align*}

By~\cite[Theorem 1.2]{Alev-Chamarie} and \cref{center_T_q(n)} we have the following characterization of $\Der(T_q(2))$.

\begin{corollary}\label{D_ij-and-E-for-T_q(2)}
We have
\begin{align*}
	\Der(T_q(2))=\IDer(T_q(2))\oplus K[\dett[_q(2)]]D_{11}\oplus K[\dett[_q(2)]]D_{12}\oplus K[\dett[_q(2)]]D_{22}.
\end{align*}
In particular, $\hoch^1(T_q(2))$ is a free module of rank $3$ over $Z(T_q(2))=K[\dett[_q(2)]]$.
\end{corollary}

\subsection{Derivations of $ST_q(2)$}

As in~\cite{FKLS}, let $\mathcal T_q$ be the localization  of $\mathcal P_q$ at the powers of $a_{12}$. Observe that $\mathcal P_q$ and $\mathcal T_q$ are isomorphic to $\mathcal P_{q\m}$ and $\mathcal T_{q\m}$ from~\cite{FKLS}, respectively. The proof of the following lemma is totally analogous to that of~\cite[Lemma 5.3]{FKLS}.
	
\begin{lemma}\label{interm-centers}
We have $Z(\mathcal T_q)=Z(\mathcal P_q)=K$. Moreover, $UT_q(2)=\mathcal P_q[\dett[_q(2)]^{\pm 1}]$.
\end{lemma}

\begin{theorem}\label{Der(ST_q(2))-decomp}
We have 
\begin{align}\label{Der(ST_q(2))=IDer(ST_q(2))-oplus-Kd_11-oplus-Kd_12}
	\Der(ST_q(2))=\IDer(ST_q(2))\oplus K d_{11}\oplus K d_{12},
\end{align}
where $d_{11}(a_{11})=a_{11}$, $d_{11}(a_{12})=0$, $d_{12}(a_{11})=0$ and $d_{12}(a_{12})=a_{12}$. In particular, $\hoch^1(ST_q(2))\cong K^2$.
\end{theorem}
\begin{proof}
We identify $ST_q(2)$ with $\mathcal P_q$ by the isomorphism from \cref{ST_q(2)-cong-P_q}. The monomials $a_{11}^k a_{12}^l$ with $k,l\in\ZZ$ form a $K$-basis of $\mathcal T_q$. Hence, as a $K$-space, $\mathcal T_q$ is isomorphic to $K(\ZZ\times\ZZ)$ via the $K$-linear map $\phi$ that sends $a_{11}^k a_{12}^l$ to $(k,l)$. By transfer of structure, there is a multiplication on $K(\ZZ\times\ZZ)$, which makes $\phi$ an isomorphism of algebras, namely $(k_1,l_1)\cdot(k_2,l_2)=q^{k_2l_1}(k_1+k_2,l_1+l_2)$. This turns $K(\ZZ\times\ZZ)$ into a twisted group algebra $K^t[\ZZ\times\ZZ]$ isomorphic to $\mathcal T_q$. Its subalgebra generated by $(1,0)$, $(0,1)$ and $(-1,0)$ is isomorphic to $\mathcal P_q$. Since $Z(\mathcal T_q)=K$ by \cref{interm-centers}, we get \cref{Der(ST_q(2))=IDer(ST_q(2))-oplus-Kd_11-oplus-Kd_12} by \cite[Corollary 2.6]{OP95}.
\end{proof}

\subsection{Derivations of $UT_q(2)$}

Any derivation $D$ of $T_q(2)$ extends uniquely to a derivation of $UT_q(2)$, still denoted $D$, by $D(x^{-1})=-x^{-1} D(x)x^{-1}$, for $x\in\{a_{11}^{k},a_{22}^{k}\}$ ($k\in\NN$), and the Leibniz rule. In particular, we have $D_{11}, D_{12},D_{22}\in\Der(UT_q(2))$.
	
\begin{theorem}\label{teo-Der-UTq2}
We have
\begin{align*}
	\Der(UT_q(2))=\IDer(UT_q(2))\oplus K[\dett[_q(2)]^{\pm 1}] D_{11}\oplus K[\dett[_q(2)]^{\pm 1}] D_{12}\oplus K[\dett[_q(2)]^{\pm 1}] D_{22}.
\end{align*}
In particular, $\hoch^1(UT_q(2))$ is a free module of rank $3$ over $Z(UT_q(2))=K[\dett[_q(2)]^{\pm 1}]$.
\end{theorem}
\begin{proof}

Let $z=\dett[_q(2)]$. Then it follows from $UT_q(2)=\mathcal P_q[z^{\pm 1}]$ and \cite[Theorem 2.1]{LLO25pr} that
\begin{align*}
	\Der(UT_q(2))=\IDer(UT_q(2))\oplus K[z^{\pm 1}] \overline{d_{11}}\oplus K[z^{\pm 1}] \overline{d_{12}}\oplus K[z^{\pm 1}]\partial_z,
\end{align*}
where $\overline{d_{11}}$ and $\overline{d_{12}}$ are the extensions of the derivations $d_{11}$ and $d_{12}$ of $\mathcal P_q$ from \cref{Der(ST_q(2))=IDer(ST_q(2))-oplus-Kd_11-oplus-Kd_12} to $UT_q(2)=\mathcal P_q[z^{\pm 1}]$ by setting $\overline{d_{11}}(z)=0=\overline{d_{12}}(z)$, $\partial_z(\mathcal P_q)=0$ and $\partial_z(z)=1$. 
		
Since $a_{22}=a_{11}^{-1}z$, we have
\begin{align*}
	\overline{d_{11}}(a_{22})&=\overline{d_{11}}(a_{11}^{-1}z)=\overline{d_{11}}(a_{11}^{-1})z + a_{11}^{-1}\overline{d_{11}}(z)=-a_{11}^{-1}\overline{d_{11}}(a_{11})a_{11}^{-1}z=-a_{22},\\
	\overline{d_{12}}(a_{22})&=\overline{d_{12}}(a_{11}^{-1}z)=\overline{d_{12}}(a_{11}^{-1})z + a_{11}^{-1}\overline{d_{12}}(z) =0,\\
\partial_z(a_{22})&=\partial_z(a_{11}^{-1}z)=\partial_z(a_{11}^{-1})z + a_{11}^{-1}\partial_z(z) =a_{11}^{-1}.
\end{align*}
The next table summarizes all the relevant information:
\begin{center}
	\begin{tabular}{c|ccc}
				&$\overline{d_{11}}$& $\overline{d_{12}}$ & $\partial_z$\\ \hline
				$a_{11}$&$a_{11}$ &0 &0 \\
				$a_{12}$& 0& $a_{12}$&0 \\
				$a_{22}$&$-a_{22}$ &0 & $a_{11}^{-1}$
	\end{tabular}
\end{center}
It follows that $\overline{d_{11}}=D_{11}-D_{22}$, $\overline{d_{12}}=D_{12}$ and $\partial_z=z^{-1}D_{22}$. Conversely, $D_{11}=\overline{d_{11}}+z\partial_z$, $D_{12}=\overline{d_{12}}$ and $D_{22}=z\partial_z$, so 
		\[
		K[z^{\pm 1}] \overline{d_{11}}\oplus K[z^{\pm 1}] \overline{d_{12}}\oplus K[z^{\pm 1}]\partial_z=K[z^{\pm 1}] D_{11}\oplus K[z^{\pm 1}] D_{12}\oplus K[z^{\pm 1}] D_{22}.
		\]
\end{proof}
    
\section{Automorphisms of $T_q(2)$, $UT_q(2)$ and $ST_q(2)$}\label{sec-aut}		

\begin{lemma}\label{L:a12-fixed-by-autos}
	Suppose that $q\neq 1$. Let $A$ be one of the following algebras: $T_q(2)$, $UT_q(2)$ or $ST_q(2)$. Then for any $\vf\in\Aut(A)$ there is a unit $u\in A$ such that $\vf(a_{12})=ua_{12}$.
\end{lemma}
\begin{proof}
    If $A=T_q(2)$ or $A=UT_q(2)$, then the proof is the same as the proof of~\cite[Lemma 6.2]{FKLS} with $q$ replaced by $q\m$ in the formula $\ol 0=(1-q)\ol{a_{12}}\;\ol{a_{11}}$. The case $A=ST_q(2)$ is similar to the previous two, but even simpler, because $a_{22}=a\m_{11}$ in $ST_q(2)$.
\end{proof}

As in \cite{FKLS}, for any triple $(\alpha_{11}, \alpha_{12}, \alpha_{22})\in (K^*)^3$ there are automorphisms of $T_q(2)$ and of $UT_q(2)$ such that $a_{ij}\mapsto \alpha_{ij}a_{ij}$, for all $1\leq i\leq j\leq 2$. Such automorphisms will be called \textit{diagonal}. They form a group isomorphic to $(K^*)^3$.

\subsection{Automorphisms of $T_q(2)$}
\begin{theorem}\label{T:aut:Tq2}
			Suppose that $q$ is not a root of unity. Then any automorphism of $T_q(2)$ is diagonal, in particular,
			\begin{equation*}
				\Aut(T_q(2))\cong(K^*)^3.
			\end{equation*}
		\end{theorem}
		\begin{proof}
			Since the units of $T_q(2)$ are nonzero scalars, by \cref{L:a12-fixed-by-autos} there is $\lb\in K^*$ such that $\vf(a_{12})=\lb a_{12}$. Composing with an appropriate diagonal automorphism, we can assume that $\lb=1$, so that $\vf(a_{12})=a_{12}$.
			
			Write $\vf(a_{11})=\sum_{k, l\geq 0}g_{kl}(a_{12})a_{11}^k a_{22}^l$, for some $g_{kl}(y)\in K[y]$. Then by \cref{ident-T_q(2)} we have
			\begin{align*}
				\sum_{k, l\geq 0}a_{12}g_{kl}(a_{12})a_{11}^k a_{22}^l&=\vf(a_{12})\vf(a_{11})=q\vf(a_{11})\vf(a_{12})=\sum_{k, l\geq 0}q^{l-k+1}a_{12}g_{kl}(a_{12})a_{11}^k a_{22}^l.
			\end{align*}
			Since $q$ is not a root of unity, we conclude that $g_{kl}(y)=0$, whenever $k-l\ne 1$. Hence, $\vf(a_{11})=\sum_{k\geq 1}g_{k,k-1}(a_{12})a_{11}^k a_{22}^{k-1}\in (a_{11})$. Applying the same argument to $\vf\m$, we get $\vf\m(a_{11})\in (a_{11})$. Thus, $(\vf(a_{11}))=(a_{11})$. Since $(a_{11})=a_{11}T_q(2)$, it follows that $(\vf(a_{11}))=\vf(a_{11})T_q(2)$. Then, since $T_q(2)$ is a domain, we conclude that $\vf(a_{11})$ is a scalar multiple of $a_{11}$. Similarly, one proves that $\vf(a_{22})=\sum_{k\geq 1}h_{k-1,k}(a_{12})a_{11}^{k-1} a_{22}^k\in (a_{22})$, which implies that $\vf(a_{22})$ is a scalar multiple of $a_{22}$. 
		\end{proof}		
Denote by $\mathcal H$ the subgroup of $\Aut(T_q(2))$ consisting of the bialgebra automorphisms of $T_q(2)$. Since $a_{ii}$ is group-like for all $i=1,2$, as a consequence of \cref{T:aut:Tq2} we get the following:

\begin{corollary}\label{bialgebra-Tq2}
Suppose that $q$ is not a root of unity. Let $\vf\in\Aut(T_q(2))$. Then $\vf\in\mathcal H$ if and only if 
\begin{align}\label{vf(a_12)=lb.a_12_vf(a_11)=a_11_vf(a_22)=a_22}
      \vf(a_{12})=\lb a_{12},\quad \vf(a_{11})=a_{11},\quad \vf(a_{22})=a_{22}
\end{align}
for some $\lb\in K^*$.  Consequently, $\mathcal H\cong K^*$.    
\end{corollary}

\subsection{Automorphisms of $UT_q(2)$}

\begin{remark}
Let $\vf:\{a_{11},a_{12},a_{22}\}\to UT_q(2)$ given by
\begin{align}\label{vf-End-UT_q(2)-gen-form}
	\vf(a_{12})=\lb_{12}a_{11}^ka_{22}^l a_{12}, \quad \vf(a_{11})=\lb_{11}\dett[_q(2)]^ja_{11}, \quad \vf(a_{22})=\lb_{22}\dett[_q(2)]^{-j}a_{22}
\end{align}
for some $ \lambda_{ij}\in K^*$ and $j, k, l\in\ZZ$. Since $\dett[_q(2)]\in Z(UT_q(2))$, it is easily seen that
\begin{align*}
	\vf(a_{22})\vf(a_{12})=q\vf(a_{12})\vf(a_{22}),\quad 
	\vf(a_{12})\vf(a_{11})=q\vf(a_{11})\vf(a_{12}),\quad 
	\vf(a_{22})\vf(a_{11})=\vf(a_{11})\vf(a_{22}),
\end{align*}
so $\vf$ extends to a homomorphism from $T_q(2)$ to $UT_q(2)$. Moreover, $\vf(\dett[_q(2)])=\lb_{11}\lb_{22}\dett[_q(2)]$, so that $\vf$ induces an endomorphism of the localization $UT_q(2)=T_q(2)[\dett[_q(2)]^{-1}]$.
\end{remark}		
Denote by $\mathcal G$ the set of $\vf\in\End(UT_q(2))$ satisfying \cref{vf-End-UT_q(2)-gen-form}. One similarly shows that the map $\rho:\{a_{11},a_{12},a_{22}\}\to UT_2(2)$ given by
\begin{align*}
	\rho(a_{11})=a_{11},\quad \rho(a_{12})=a_{12},\quad \rho(a_{22})=\dett[_q(2)]^{-2}a_{22}
\end{align*}
 extends to an endomorphism of $UT_q(2)$ satisfying $\rho^2=\id$, so that $\rho\in\Aut(UT_q(2))$.

 \begin{remark}\label{units-UT_q(2)}
The group of units of $UT_q(2)$ is $\{\lambda a_{11}^ka_{22}^l : \lambda\in K^*, k, l\in\ZZ \}\cong K^*\times\ZZ\times\ZZ$.
 \end{remark}
 
\begin{theorem}\label{Aut(UT_q(2))-cong-G-rtimes-<rho>}
The set $\mathcal G$ is a subgroup of $\Aut(UT_q(2))$. Moreover, if $q$ is not a root of unity, then
\begin{align*}
	\Aut(UT_q(2))=\mathcal{G}\rtimes\langle\rho\rangle.
\end{align*}
\end{theorem}
\begin{proof}
It is easy to see that $\mathcal{G}$ is a submonoid of $\End(UT_q(2))$. Let us identify $\vf\in\mathcal G$ with the sextuple $(\lb_{12},\lb_{11},\lb_{22},j,k,l)\in (K^*)^3\times\ZZ^3$. Then $\vf$ is invertible with inverse given by $\psi\in\mathcal G$ corresponding to the sextuple
\begin{align*}
	\left(\lb_{12}^{-1}\lb_{11}^{k+j(l-k)}\lb_{22}^{l+j(l-k)}, \lb_{11}^{-1}(\lb_{11}\lb_{22})^j, \lb_{22}^{-1}(\lb_{11}\lb_{22})^{-j}, -j, j(k-l)-k, j(k-l)-l\right). 
\end{align*}
Hence, $\mathcal G$ is a subgroup of $\Aut(UT_q(2))$. Moreover, if $\vf \in \mathcal{G}$ is represented by $(\lb_{12}, \lb_{11}, \lb_{22}, j, k, l)$, then $\rho\circ\vf\circ\rho$ is represented by $(\lb_{12}, \lb_{11}, \lb_{11}^{-2}\lb_{22}^{-1}, -j, k-2l, -l)$, so $\rho$ normalizes $\mathcal{G}$ and clearly $\mathcal{G}\cap\langle\rho\rangle=\id_{UT_q(2)}$.
			
Assume now that $q$ is not a root of unity. It remains to show that $\Aut(UT_q(2))$ is generated by $\mathcal{G}$ and $\rho$. Note that $\mathcal{G}$ contains the diagonal automorphisms of $UT_q(2)$, so we can work modulo $\rho$ and the diagonal automorphisms. Let $\vf\in\Aut(UT_q(2))$. In view \cref{units-UT_q(2),L:a12-fixed-by-autos} we conclude that, up to a composition with a diagonal automorphism, $\vf(a_{12})= a_{11}^ka_{22}^l a_{12}$, for some $k, l\in\ZZ$. 
			
Since $a_{11}$ is a unit, there exist $i, j\in\ZZ$ and $\lb\in K^*$ such that $\vf(a_{11})=\lambda a_{11}^i a_{22}^{j}$; as before, we can assume that $\lambda=1$. Using $\vf(a_{12})\vf(a_{11})=q\vf(a_{11})\vf(a_{12})$ and the fact that $q$ is not a root of unity, we conclude that $i-j=1$, so 
$\vf(a_{11})= a_{11}^{j+1} a_{22}^j=\dett[_q(2)]^ja_{11}$. Similarly, we have $\vf(a_{22})=a_{11}^{j'} a_{22}^{j'+1}=\dett[_q(2)]^{j'}a_{22}$, for some $j'\in\ZZ$. Then
\begin{align*}
	\vf(\dett[_q(2)])=\vf(a_{11}a_{22}) = \dett[_q(2)]^ja_{11}\dett[_q(2)]^{j'}a_{22}=\dett[_q(2)]^{j+j'+1}.
\end{align*}
Since $\dett[_q(2)]$ and $\dett[_q(2)]^{-1}$ generate  $Z(UT_q(2))=K[\dett[_q(2)]^{\pm 1}]$ in view of \cref{center_UT_q(n)}, the same holds for their images under $\vf$, whence $j+j'+1=\pm 1$. Observe that $\rho(\dett[_q(2)])=\dett[_q(2)]^{-1}$, so, interchanging $\vf$ with $\vf\circ\rho$, if necessary, we can assume that $j+j'+1=1$. Thus $\vf(a_{11})=\dett[_q(2)]^ja_{11}$ and $\vf(a_{22})=\dett[_q(2)]^{-j}a_{22}$, so $\vf\in \mathcal{G}$.
\end{proof}

It can be easily seen that the automorphisms $\vf\in \mathcal{G}$ of the form \cref{vf(a_12)=lb.a_12_vf(a_11)=a_11_vf(a_22)=a_22} belong to $\HAut(UT_q(2))$. We will keep the notation $\mathcal H$ for the subgroup of such automorphisms. Furthermore, let $\psi\in \mathcal{G}$ corresponding to the sextuple $(1,1,1,-1,-1,-1)$ and denote $\vr=\psi\circ\rho\in\Aut(UT_q(2))$. More precisely,
\begin{align*}
    \vr(a_{11})=a\m_{22},\quad \vr(a_{22})=a\m_{11},\quad \vr(a_{12})=\de\m a_{12}.
\end{align*}
Observe that $\vr(a_{ij})=z\m a_{ij}$ for all $1\le i\le j\le 2$, where $z=\de$. Since $z$ is grouplike, we have
\begin{align*}
    (\Dl_U\circ\vr)(a_{ij})=\Dl_U(z\m a_{ij})=(z\m\ot z\m)\Dl_U(a_{ij})=\sum_{i\le k\le j}z\m a_{ik}\ot z\m a_{kj}=((\vr\ot\vr)\circ\Dl_U)(a_{ij})
\end{align*}
and $\ve_U(\vr(a_{ij}))=\ve_U(z)\m\ve_U(a_{ij})=\ve_U(a_{ij})$ for all $1\le i\le j\le 2$. Hence, $\vr\in\HAut(UT_q(2))$. It is easily seen that $\vr^2=\id$.

\begin{corollary}\label{Hopf-aut-UT_q(2)}
Assume that $q$ is not a root of unity. Then 
\begin{align}\label{HAut(UT_q(2))=Hx<vr>}
\HAut(UT_q(2))=\mathcal{H}\times\gen{\vr}\cong K^*\times\ZZ_2.
\end{align}
\end{corollary}
\begin{proof}
Let $\vf\in\Aut(UT_q(2))$. Denote, for simplicity, $z=\dett[_q(2)]$. By \cref{Aut(UT_q(2))-cong-G-rtimes-<rho>} there are two cases.
		
\textit{Case 1:} $\vf\in \mathcal{G}$. Then $\vf(a_{12})=\lb_{12}a_{11}^ka_{22}^l a_{12}$, $\vf(a_{11})=\lb_{11}z^ja_{11}$ and $\vf(a_{22})=\lb_{22}z^{-j}a_{22}$, where $\lb_{ij}\in K^*$ and $j, k, l\in\ZZ$. Then
\begin{align*}
	(\vf\ot\vf)(\Dl_U(a_{11}))&=\vf(a_{11})\ot\vf(a_{11})=\lb_{11}z^ja_{11}\ot \lb_{11}z^ja_{11}=\lb_{11}^2z^ja_{11}\ot z^ja_{11},\\
	\Dl_U(\vf(a_{11}))&=\Dl_U(\lb_{11}z^ja_{11})=\lb_{11}z^ja_{11}\ot z^ja_{11},
\end{align*}
so that $(\vf\ot\vf)(\Dl_U(a_{11}))=\Dl_U(\vf(a_{11}))\iff\lb_{11}=1$. Similarly, $(\vf\ot\vf)(\Dl_U(a_{22}))=\Dl_U(\vf(a_{22}))\iff\lb_{22}=1$. Hence, assume $\lb_{11}=\lb_{22}=1$. Then
\begin{align}
(\vf\ot\vf)(\Dl_U(a_{12}))&=\vf(a_{11})\ot\vf(a_{12})+\vf(a_{12})\ot\vf(a_{22})=z^ja_{11}\ot\lb_{12}a_{11}^ka_{22}^la_{12}+\lb_{12}a_{11}^ka_{22}^l a_{12}\ot z^{-j}a_{22},\notag\\
\Dl_U(\vf(a_{12}))&=\Dl_U(\lb_{12}a_{11}^ka_{22}^la_{12})=\lb_{12}(a_{11}^ka_{22}^l\ot a_{11}^ka_{22}^l)(a_{11}\ot a_{12}+a_{12}\ot a_{22}),\label{Dl(vf(a_12))}
\end{align}
so that $(\vf\ot\vf)(\Dl_U(a_{12}))=\Dl_U(\vf(a_{12}))\iff z^j=a_{11}^ka_{22}^l=z^{-j}$, i.e. $j=k=l=0$. Thus, $\vf$ respects $\Dl_U$ $\iff\vf\in \mathcal{H}$.
		
\textit{Case 2:} $\vf\in \mathcal{G}\rho$. Then $\vf(a_{12})=\lb_{12}a_{11}^ka_{22}^l a_{12}$, $\vf(a_{11})=\lb_{11}z^ja_{11}$ and $\vf(a_{22})=\lb_{11}^{-2}\lb_{22}^{-1}z^{-j-2}a_{22}$, where $\lb_{ij}\in K^*$ and $j, k, l\in\ZZ$. As in Case 1 one has $(\vf\ot\vf)(\Dl_U(a_{ii}))=\Dl_U(\vf(a_{ii})) \text{ for } i=1,2\iff\lb_{11}=\lb_{11}^{-2}\lb_{22}^{-1}=1\iff \lb_{11}=\lb_{22}=1$. Assuming $\lb_{11}=\lb_{22}=1$, we have
\begin{align*}
	(\vf\ot\vf)(\Dl_U(a_{12}))&=\vf(a_{11})\ot\vf(a_{12})+\vf(a_{12})\ot\vf(a_{22})=z^ja_{11}\ot\lb_{12}a_{11}^ka_{22}^la_{12}+\lb_{12}a_{11}^ka_{22}^l a_{12}\ot z^{-j-2}a_{22},
\end{align*}
while $\Dl_U(\vf(a_{12}))$ is given by \cref{Dl(vf(a_12))} as in Case 1. Hence $(\vf\ot\vf)(\Dl_U(a_{12}))=\Dl_U(\vf(a_{12}))\iff z^j=a_{11}^ka_{22}^l$ and $z^{-j-2}=a_{11}^ka_{22}^l$, which holds $\iff j=k=l=-1$. Thus, $\vf$ is the composition of an automorphism of the form~\cref{vf(a_12)=lb.a_12_vf(a_11)=a_11_vf(a_22)=a_22} with $\vr$, so that $\vf\in\mathcal{H}\vr$. 

Thus, $\HAut(UT_q(2))=\mathcal{H}\cup \mathcal{H}\vr$. Since $\vr$ commutes with any element of $\mathcal{H}$, we get \cref{HAut(UT_q(2))=Hx<vr>}.
\end{proof}

\subsection{Automorphisms of $ST_q(2)$}

Let $\mathcal G_1$ be the subgroup of $\Aut(UT_q(2))$ consisting of $\vf\in\mathcal G$ such that $\vf(\dett[_q(2)])=\dett[_q(2)]$. Then each $\vf\in\mathcal G_1$ induces an automorphism of $ST_q(2)$, which we denote by $\vf$, such that
\begin{align*}
	\vf(a_{12})=\lb_{12}a_{11}^k a_{12}, \quad \vf(a_{11})=\lb_{11}a_{11}
\end{align*}
for some $\lb_{11},\lb_{12}\in K^*$ and $k\in\ZZ$. 

\begin{remark}\label{units-ST_q(2)}
The group of units of $ST_q(2)$ is $\{\lambda a_{11}^k : \lambda\in K^*, k\in\ZZ \}\cong K^*\times\ZZ$.
 \end{remark}

\begin{theorem}\label{Aut(ST_q(2))-cong-G_1}
If $q$ is not a root of unity, then
\begin{align*}
	\Aut(ST_q(2))=\mathcal G_1. 
\end{align*}
\end{theorem}
\begin{proof}
Assume that $q$ is not a root of unity. Let $\vf\in\Aut(ST_q(2))$. In view \cref{units-ST_q(2),L:a12-fixed-by-autos} we have $\vf(a_{12})= \lb_{12}a_{11}^ka_{12}$, for some $\lb_{12}\in K^*$ and $k\in\ZZ$. Since $a_{11}$ is a unit, there exist $i\in\ZZ$ and $\lb_{11}\in K^*$ such that $\vf(a_{11})=\lb_{11} a_{11}^i$. Equality $\vf(a_{12})\vf(a_{11})=q\vf(a_{11})\vf(a_{12})$ gives $q^i=q$, whence $i=1$. Thus, 
$\vf(a_{11})= \lb_{11} a_{11}$, i.e. $\vf\in\mathcal G_1$.
\end{proof}

It is easily seen that those $\vf\in\mathcal G_1$ that satisfy \cref{vf(a_12)=lb.a_12_vf(a_11)=a_11_vf(a_22)=a_22} are Hopf algebra automorphism of $ST_q(2)$. Such $\vf\in\mathcal G_1$ form a subgroup of $\mathcal G_1$, which will still be denoted by $\mathcal H$, as above.

\begin{corollary}\label{Hopf-aut-ST_q(2)}
Assume that $q$ is not a root of unity. Then 
\begin{align*}
    \HAut(ST_q(2))=\mathcal{H}\cong K^*.
\end{align*}
\end{corollary}
\begin{proof}
Let $\vf\in\Aut(ST_q(2))$. By \cref{Aut(ST_q(2))-cong-G_1} there are $\lb_{11},\lb_{12}\in K^*$ and $k\in\ZZ$ such that $\vf(a_{12})=\lb_{12}a_{11}^ka_{12}$ and $\vf(a_{11})=\lb_{11}a_{11}$. Then
\begin{align*}
	(\vf\ot\vf)(\Dl(a_{11}))&=\vf(a_{11})\ot\vf(a_{11})=\lb_{11}a_{11}\ot \lb_{11}a_{11}=\lb_{11}^2a_{11}\ot a_{11},\\
	\Dl(\vf(a_{11}))&=\Dl(\lb_{11}a_{11})=\lb_{11}a_{11}\ot a_{11},
\end{align*}
so that $(\vf\ot\vf)(\Dl(a_{11}))=\Dl(\vf(a_{11}))\iff\lb_{11}=1$. Hence, assume $\lb_{11}=1$. Then
\begin{align*}
(\vf\ot\vf)(\Dl(a_{12}))&=\vf(a_{11})\ot\vf(a_{12})+\vf(a_{12})\ot\vf(a_{22})=a_{11}\ot\lb_{12}a_{11}^ka_{12}+\lb_{12}a_{11}^ka_{12}\ot a\m_{11},\notag\\
\Dl(\vf(a_{12}))&=\Dl(\lb_{12}a_{11}^ka_{12})=\lb_{12}(a_{11}^k\ot a_{11}^k)(a_{11}\ot a_{12}+a_{12}\ot a\m_{11}),
\end{align*}
so that $(\vf\ot\vf)(\Dl(a_{12}))=\Dl(\vf(a_{12}))\iff a_{11}^{k+1}=a_{11}$ and $a_{11}^{k-1}=a\m_{11}$, i.e. $k=0$. Thus, $\vf\in \mathcal{H}$. 
\end{proof}

\section{The Hopf $\ast$-algebras $UT_q(2)$ and $ST_q(2)$}\label{sec-Hopf-star}

For an involution $\ast$ on an algebra $A$, we denote $\ast(a)$ by $a^{\ast}$ for each $a\in A$. Recall that a map $\ast: A\to A$ is an \emph{involution} if $(a+b)^\ast=a^\ast+b^\ast$, $(ab)^\ast=b^\ast a^\ast$
and $(a^\ast)^\ast=a$ for all $a,b\in A$.

Consider the field $K$ as a $K$-algebra and suppose that there is an involution $\overline{\phantom{c}} : K\to K$, $\af\mapsto\overline\af$, such that $\overline{\phantom{c}} \neq \id_K$.

For any $K$-vector space $V$, a map $\phi:V\to V$ is \emph{antilinear} if $\phi(u+v)=\phi(u)+\phi(v)$ and $\phi(\alpha u)=\overline\alpha \phi(u)$ for all $u,v\in V$ and $\alpha\in K$. An antilinear map between two algebras $\phi:A\to B$ will be called an \textit{antilinear morphism} if $\phi(ab)=\phi(a)\phi(b)$ for all $a,b\in A$ and $\phi(1)=1$.

\begin{definition}\label{def:Hopf-*}
Let $(H, \mu, \eta, \Dl,\ve, S)$ be a Hopf algebra. We say that $H$ is a \emph{Hopf $\ast$-algebra} if there exists an antilinear involution $\ast$ on $H$ satisfying the following conditions:
	\begin{enumerate}
		\item\label{H*1} $\Dl\circ\ast=(\ast\ot\ast)\circ\Dl$;
        \item\label{H*2} $\ve\circ\ast=\overline{\phantom{c}}\circ\ve$;
		\item\label{H*3} $(\ast\circ S)^2=\id_H$.
	\end{enumerate} 
In this case, the involution $\ast$ is called a \textit{Hopf $*$-algebra} structure on $H$.
\end{definition}

\begin{remark}
	Note that item \cref{H*3} in \cref{def:Hopf-*} implies that $S$ is invertible and $S\circ\ast=\ast\circ S\m$ (equivalently, $\ast\circ S=S\m\circ \ast$).   
\end{remark}

\begin{lemma}\label{*-from-gamma}
	A Hopf algebra $H$ has a Hopf $\ast$-algebra structure if and only if there exists an antilinear morphism $\gamma$ on $H$ such that
	\begin{enumerate}
		\item\label{*-from-gamma1} $\tau\circ(\gm\ot\gm)\circ\Dl=\Dl\circ\gm$;
        \item\label{*-from-gamma2} $\ve\circ\gm=\overline{\phantom{c}}\circ\ve$; 
		\item\label{*-from-gamma3} $\gamma^2=(S\circ \gamma)^2=\id_H$.
	\end{enumerate} 
In this case, the corresponding Hopf $\ast$-algebra structure on $H$ is given by $\ast=S\circ\gm$.
\end{lemma}
\begin{proof}
Suppose that $H$ has a Hopf $\ast$-algebra structure, and let $\gm=S\m\circ \ast$. Then $\gm$ is an antilinear morphism and direct computations show that $\gm$ satisfies \cref{*-from-gamma1,*-from-gamma2,*-from-gamma3}.

Conversely, suppose that there exists an antilinear morphism $\gm: H\to H$ that satisfies \cref{*-from-gamma1,*-from-gamma2,*-from-gamma3}. It is easy to verify that $\ast=S\circ \gm$ is an antilinear involution that turns $H$ into a Hopf $\ast$-algebra. 
\end{proof}

Let $V$ be a $K$-vector space. Then the \textit{conjugate} of $V$ is the $K$-space $\ol V$ which coincides with $(V,+)$ as an abelian group, but is equipped with the following multiplication by scalars: $(\af,v)\mapsto\ol\af v$ for all $\af\in K$ and $v\in V$. Observe that antilinear maps $V\to W$ are exactly the same as linear maps $V\to \ol W$. If $(A,\cdot)$ is a $K$-algebra, then $(\ol A,\cdot)$ is also a $K$-algebra. As a consequence, for any algebra $R$ there is a one-to-one correspondence between antilinear morphisms $UT_q(2)\to R$ and algebra morphisms $UT_q(2)\to \ol R$.

The following result is similar to \cref{L:a12-fixed-by-autos}.

\begin{lemma}\label{L:a12-fixed-by-antilinear-autos}
Suppose that $q\neq 1$. Let $A$ be one of the following algebras: $UT_q(2)$ or $ST_q(2)$. Then for any antilinear automorphism $\vf: A\to A$ there is a unit $u\in A$ such that $\vf(a_{12})=ua_{12}$.
\end{lemma}
\begin{proof}
Let $\vf:UT_q(2)\to UT_q(2)$ be an antilinear automorphism and let $\ol\vf:UT_q(2)\to \ol{UT_q(2)}$ be the $K$-linear automorphism such that $\ol\vf(x)=\vf(x)$ for all $x\in UT_q(2)$. Consider $I=(a_{12})$ the ideal of $UT_q(2)$ generated by $a_{12}$. By \cref{ident-T_q(2)}, $I=a_{12}UT_q(2)=UT_q(2)a_{12}$ and then
\begin{equation}\label{vf-I1}
\ol\vf(I)=\vf(a_{12})\ol{UT_q(2)}=\ol{UT_q(2)}\vf(a_{12}).
\end{equation}

The automorphism $\ol\vf$ induces an isomorphism $UT_q(2)/I \to \ol{UT_q(2)}/\ol\vf(I)$ such that $x+I\mapsto \vf(x)+\ol\vf(I)$. Since $UT_q(2)/I\cong K[a^{\pm1}_{11}, a^{\pm1}_{22}]$ which is a Laurent polynomial algebra in two variables, $\ol{UT_q(2)}/\ol\vf(I)$ is a commutative domain. Thus, in $\ol{UT_q(2)}/\ol\vf(I)$ we have
 \begin{align*}
	0+\ol\vf(I)= [a_{11}+\ol\vf(I),a_{12}+\ol\vf(I)]=[a_{11},a_{12}]+\ol\vf(I)=(1-\ol q)(a_{11}a_{12}+\ol\vf(I)),
 \end{align*}
so $(a_{11}+\ol\vf(I))(a_{12}+\ol\vf(I))=0+\ol\vf(I)$ as $q\neq 1$. Since $a_{11}$ is a unit in $UT_q(2)$, it immediately follows that $a_{12}\in\ol\vf(I)$, and so 
\begin{equation}\label{vf-I2}
I\subseteq \ol\vf(I).
\end{equation}
Since $\vf$ was arbitrary, the same holds for $\vf\m$, that is, 
\begin{equation}\label{vf-I3}
\ol{\vf\m}(I)=\vf\m(a_{12})\ol{UT_q(2)}=\ol{UT_q(2)}\vf\m(a_{12}).
\end{equation}
and 
\begin{equation}\label{vf-I4}
I\subseteq \ol{\vf\m}(I).
\end{equation}
By \cref{vf-I1,vf-I2,vf-I3,vf-I4} there exist $f,g\in \ol{UT_q(2)}$ such that $a_{12}=f\vf(a_{12})$ and $a_{12}=g\vf\m(a_{12})$. Therefore, $a_{12}=f\vf(g)a_{12}$ and so $f\vf(g)=1$ because $\ol{UT_q(2)}$ is a domain. Analogously, $a_{12}=g\vf\m(f)a_{12}$ and so $g\vf\m(f)=1$. Thus, $f$ is a unit in $\ol{UT_q(2)}$ and $\vf(a_{12})=f\m a_{12}$.

The proof for the $ST_q(2)$ case is analogous as $ST_q(2)/(a_{12})\cong K[a^{\pm1}_{11}]$ which is a commutative domain.
\end{proof}

\subsection{The Hopf $\ast$-algebra $UT_q(2)$}

To make the notation shorter, we will denote $\Dl_U$, $\ve_U$ and $S_U$ by $\Dl$, $\ve$ and $S$, respectively. Then, by \cref{cor:delta-epsilon-S-on-UT}, we have

$$S(a_{11})=a_{11}^{-1}, \quad S(a_{22})=a_{22}^{-1}, \quad S(a_{12})=-q\de\m a_{12}.$$

Recall that an element $\lb\in K^*$ is called \emph{unitary} if $\ol\lb=\lb\m$. 

\begin{lemma}\label{sufficient-gamma}
Suppose that $q$ is unitary. For any unitary $\lb\in K^*$, each of the following $2$ sets of equalities defines an antilinear morphism $\gm: UT_q(2)\to UT_q(2)$ satisfying \cref{*-from-gamma1,*-from-gamma2,*-from-gamma3} of \cref{*-from-gamma}:
\begin{alignat}{3}
    \gm(a_{11})&=a_{22}, \hspace{0.5cm}& \gm(a_{22})&=a_{11}, \hspace{0.5cm}& \gm(a_{12})&=\lb a_{12},\label{gamma_1}\\
    \gm(a_{11})&=a_{11}^{-1}, \hspace{0.5cm}& \gm(a_{22})&=a_{22}^{-1}, \hspace{0.5cm}& \gm(a_{12})&=\lb \de\m a_{12}.\label{gamma_2}
\end{alignat} 
\end{lemma}
\begin{proof}
    Let $\gm : K\gen{a_{11},a_{12},a_{22}}\to \ol{UT_q(2)}$ be the algebra homomorphism given by \cref{gamma_1}. Since $\ol q=q\m$, it is easily seen that
\begin{align*}
	\gm(a_{22}a_{12}-qa_{12}a_{22})=0, \quad \gm(a_{12}a_{11}-qa_{11}a_{12})=0, \quad 	\gm(a_{22}a_{11}-a_{11}a_{22})=0,
\end{align*}
so $\gm$ extends to a homomorphism $T_q(2)\to \ol{UT_q(2)}$. Moreover, $\gm(z)=\gm(a_{11})\gm(a_{22})=a_{22}a_{11}=z$, so that $\gm$ induces a homomorphism $UT_q(2)\to\ol{UT_q(2)}$. Therefore, there exists a unique antilinear morphism (which we will also call) $\gm: UT_q(2)\to UT_q(2)$ that satisfies \cref{gamma_1}. 

We have
\begin{align*}
(\tau\circ(\gm\ot\gm)\circ\Dl)(a_{11}) & = (\tau\circ(\gm\ot\gm))(a_{11}\ot a_{11})=a_{22}\ot a_{22}=\Dl(a_{22})=(\Dl\circ \gm)(a_{11}),\\
(\tau\circ(\gm\ot\gm)\circ\Dl)(a_{22}) & = (\tau\circ(\gm\ot\gm))(a_{22}\ot a_{22})=a_{11}\ot a_{11}=\Dl(a_{11})=(\Dl\circ \gm)(a_{22}),\\
(\tau\circ(\gm\ot\gm)\circ\Dl)(a_{12}) & = (\tau\circ(\gm\ot\gm))(a_{11}\ot a_{12}+a_{12}\ot a_{22})=\gm(a_{12})\ot\gm(a_{11})+\gm(a_{22})\ot\gm(a_{12})\\
 & = \lb(a_{12}\ot a_{22}+a_{11}\ot a_{12})=\lb\Dl(a_{12})=\Dl(\lb a_{12})=(\Dl\circ\gm)(a_{12}).
\end{align*}
Since $\tau\circ(\gm\ot\gm)\circ\Dl$ and $\Dl\circ\gm$ are antilinear morphisms it follows that $\tau\circ(\gm\ot\gm)\circ\Dl=\Dl\circ\gm$. Now,
\begin{align*}
    (\ve\circ\gm)(a_{11}) & =\ve(a_{22})=1=\ol1=\ol{\ve(a_{11})},\quad
    (\ve\circ\gm)(a_{22}) =\ve(a_{11})=1=\ol1=\ol{\ve(a_{22})},\\
    (\ve\circ\gm)(a_{12}) & =\ve(\lb a_{12})=\lb\ve(a_{12})=\lb\cdot 0=0=\ol0=\ol{\ve(a_{12})}.
\end{align*}
Since $\ve\circ\gm$ and $\overline{\phantom{c}}\circ\ve$ are antilinear morphisms, then $\ve\circ\gm=\overline{\phantom{c}}\circ\ve$. Thus, $\gm$ satisfies \cref{*-from-gamma1,*-from-gamma2} of \cref{*-from-gamma}.

The following equalities
\begin{align*}
 \gm^2(a_{11}) =\gm(a_{22})=a_{11}, \quad  \gm^2(a_{22}) =\gm(a_{11})=a_{22}, \quad \gm^2(a_{12})=\gm(\lb a_{12})=\ol\lb\gm(a_{12})=\lb\m(\lb a_{12})=a_{12},
\end{align*}
and 
\begin{align*}
    (S\circ\gm)^2(a_{11}) & = (S\circ\gm\circ S)(a_{22})=(S\circ\gm)(a_{22}^{-1})=S(a_{11}^{-1})=a_{11},\\
    (S\circ\gm)^2(a_{22}) & = (S\circ\gm\circ S)(a_{11})=(S\circ\gm)(a_{11}^{-1})=S(a_{22}^{-1})=a_{22},\\
    (S\circ\gm)^2(a_{12}) & = (S\circ\gm\circ S)(\lb a_{12})=\ol\lb(S\circ\gm)(-qz\m a_{12}))=-\ol\lb\ol q S(\gm(z)\m \gm(a_{12}))\\
                          & = -\lb\m q\m S(z\m \lb a_{12})=-\lb\m q\m \lb S(a_{12})S(z)\m = -q\m(-qz\m a_{12})z=a_{12}
\end{align*}
show that $\gm^2=(S\circ\gm)^2=\id_{UT_q(2)}$ as $\gm^2$ and $(S\circ\gm)^2$ are $K$-linear homomorphisms. Thus, $\gm$ satisfies \cref{*-from-gamma3} of \cref{*-from-gamma}.

Similarly, let $\gm :K\gen{a_{11},a_{12},a_{22}}\to \ol{UT_q(2)}$ the algebra homomorphism given by \cref{gamma_2}. Since $\ol q=q\m$ and $z\in Z(UT_q(2))$, it is easily seen that
\begin{align*}
	\gm(a_{22}a_{12}-qa_{12}a_{22})=0, \quad \gm(a_{12}a_{11}-qa_{11}a_{12})=0, \quad \gm(a_{22}a_{11}-a_{11}a_{22})=0,
\end{align*}
so $\gm$ extends to a homomorphism $T_q(2)\to \ol{UT_q(2)}$. Moreover, $\gm(z)=\gm(a_{11})\gm(a_{22})=a_{11}^{-1}a_{22}^{-1}=z\m$, so that $\gm$ induces a homomorphism $UT_q(2)\to\ol{UT_q(2)}$. Therefore, there exists a unique antilinear morphism (which we will also call) $\gm: UT_q(2)\to UT_q(2)$ that satisfies \cref{gamma_2}. 

We have
\begin{align*}
(\tau\circ(\gm\ot\gm)\circ\Dl)(a_{11}) & = (\tau\circ(\gm\ot\gm))(a_{11}\ot a_{11})=a_{11}^{-1}\ot a_{11}^{-1}=\Dl(a_{11})^{-1}=\Dl(a_{11}^{-1})=(\Dl\circ \gm)(a_{11}),\\
(\tau\circ(\gm\ot\gm)\circ\Dl)(a_{22}) & = (\tau\circ(\gm\ot\gm))(a_{22}\ot a_{22})=a_{22}^{-1}\ot a_{22}^{-1}=\Dl(a_{22})^{-1}=\Dl(a_{22}^{-1})=(\Dl\circ \gm)(a_{22}),\\
(\tau\circ(\gm\ot\gm)\circ\Dl)(a_{12}) & = (\tau\circ(\gm\ot\gm))(a_{11}\ot a_{12}+a_{12}\ot a_{22})=\gm(a_{12})\ot\gm(a_{11})+\gm(a_{22})\ot\gm(a_{12})\\
 & = \lb z\m a_{12}\ot a_{11}^{-1}+a_{22}^{-1}\ot \lb z\m a_{12}= \lb(z\m\ot z\m)( a_{12}\ot a_{22}+a_{11}\ot a_{12})\\
 & = \lb\Dl(z)\m\Dl(a_{12})=\Dl(\lb z\m a_{12})=(\Dl\circ\gm)(a_{12}).
\end{align*}
Since $\tau\circ(\gm\ot\gm)\circ\Dl$ and $\Dl\circ\gm$ are antilinear morphisms it follows that $\tau\circ(\gm\ot\gm)\circ\Dl=\Dl\circ\gm$. Now,
\begin{align*}
    (\ve\circ\gm)(a_{11}) & =\ve(a_{11}^{-1})=\ve(a_{11})^{-1}=1=\ol1=\ol{\ve(a_{11})},\quad
    (\ve\circ\gm)(a_{22})  =\ve(a_{22}^{-1})=\ve(a_{22})^{-1}=1=\ol1=\ol{\ve(a_{22})},\\
    (\ve\circ\gm)(a_{12}) & =\ve(\lb z\m a_{12})=\lb\ve(z)^{-1}\ve(a_{12})=\lb\cdot 1\cdot 0=0=\ol0=\ol{\ve(a_{12})}.
\end{align*}
Since $\ve\circ\gm$ and $\overline{\phantom{c}}\circ\ve$ are antilinear morphisms, then $\ve\circ\gm=\overline{\phantom{c}}\circ\ve$. Thus, $\gm$ satisfies \cref{*-from-gamma1,*-from-gamma2} of \cref{*-from-gamma}.

Finally, the following equalities
\begin{align*}
    \gm^2(a_{11}) & =\gm(a_{11}^{-1})=\gm(a_{11})^{-1}=a_{11}, \quad  \gm^2(a_{22})  =\gm(a_{22}^{-1})=\gm(a_{22})^{-1}=a_{22},\\
    \gm^2(a_{12}) & =\gm(\lb z\m a_{12})=\ol\lb\gm(z)^{-1}\gm(a_{12})=\lb\m z\lb z\m a_{12}=a_{12},
\end{align*}
and 
\begin{align*}
    (S\circ\gm)^2(a_{11}) & = (S\circ\gm\circ S)(a_{11}^{-1})=(S\circ\gm)(a_{11})=S(a_{11}^{-1})=a_{11},\\
    (S\circ\gm)^2(a_{22}) & = (S\circ\gm\circ S)(a_{22}^{-1})=(S\circ\gm)(a_{22})=S(a_{22}^{-1})=a_{22},\\
    (S\circ\gm)^2(a_{12}) & = (S\circ\gm\circ S)(\lb z\m a_{12})=\ol\lb(S\circ\gm)(S(a_{12})S(z)^{-1})\\
                          & = \ol\lb(S\circ\gm)(-qz\m a_{12}z)=-\ol\lb\ol q(S\circ \gm)(a_{12})=-\lb\m q\m S(\lb z\m a_{12})\\
                          & =-\lb\m q\m \lb S(a_{12})S(z)\m= -q\m (-qz\m a_{12})z=a_{12}
\end{align*}
show that $\gm^2=(S\circ\gm)^2=\id_{UT_q(2)}$ as $\gm^2$ and $(S\circ\gm)^2$ are $K$-linear homomorphisms. Thus, $\gm$ satisfies \cref{*-from-gamma3} of \cref{*-from-gamma}.
\end{proof}

\begin{corollary}\label{sufficient-Hopf-*}
Suppose that $q$ is unitary. For any unitary $\lb\in K^*$, each of the following $2$ sets of equalities defines a Hopf $\ast$-algebra structure on $UT_q(2)$:
\begin{alignat}{4}
    H_\lb^1 : \quad a_{11}^* &= a_{22}^{-1}, \hspace{0.5cm} & a_{22}^* &= a_{11}^{-1}, \hspace{0.5cm} & a_{12}^* &= -\lb q \de\m a_{12}, \label{H_1} \\
    H_\lb^2 : \quad a_{11}^* &= a_{11}, \hspace{0.5cm} & a_{22}^* &= a_{22}, \hspace{0.5cm} & a_{12}^* &= -\lb q a_{12}.\label{H_2}
\end{alignat}
\end{corollary}
\begin{proof}
  It follows directly from \cref{*-from-gamma,sufficient-gamma}.
\end{proof}

\begin{lemma}\label{there_exist_gamma_iff}
Assume that $q$ is not a root of unity. If $\gm: UT_q(2)\to UT_q(2)$ is an antilinear morphism that satisfies \cref{*-from-gamma1,*-from-gamma2,*-from-gamma3} of \cref{*-from-gamma}, then $q$ is unitary and $\gm$ is given by \cref{gamma_1} or \cref{gamma_2}, for some unitary $\lb\in K^*$.
 \end{lemma}
\begin{proof}
Denote, for simplicity, $z=\de$. Let $\gm: UT_q(2)\to UT_q(2)$ be an antilinear morphism that satisfies \cref{*-from-gamma1,*-from-gamma2,*-from-gamma3} of \cref{*-from-gamma}. Since $a_{11},a_{22}$ are units in $UT_q(2)$, then, by \cref{units-UT_q(2)}, 
$$\gm(a_{11})=\lb_{11}a_{11}^{k_1}a_{22}^{k_2}, \quad \gm(a_{22})=\lb_{22}a_{11}^{l_1}a_{22}^{l_2},$$
 with $\lb_{11},\lb_{22}\in K^*$ and $k_1,k_2,l_1,l_2\in \ZZ$. However, by \cref{*-from-gamma} \cref{*-from-gamma2}, we have
 $$1=\ol 1=\ol{\ve(a_{11})}=(\ve\circ \gm)(a_{11})=\ve(\lb_{11}a_{11}^{k_1}a_{22}^{k_2})=\lb_{11}\ve(a_{11})^{k_1}\ve(a_{22})^{k_2}=\lb_{11}.$$
 Analogously, $\lb_{22}=1$. Therefore, 
 \begin{equation}\label{gamma-a_11-a_22}
     \gm(a_{11})=a_{11}^{k_1}a_{22}^{k_2}, \quad \gm(a_{22})=a_{11}^{l_1}a_{22}^{l_2}.
 \end{equation}
Now, by \cref{units-UT_q(2),L:a12-fixed-by-antilinear-autos}, 
\begin{equation}\label{gamma-a_12-u}
    \gm(a_{12})=ua_{12}, \quad u=\lb a_{11}^ka_{22}^l,
\end{equation}
with $\lambda\in K^*$ and $k, l\in\ZZ$. By \cref{*-from-gamma} \cref{*-from-gamma3}, $a_{12}=\gm^2(a_{12})=\gm(ua_{12})=\gm(u)\gm(a_{12})=\gm(u)ua_{12}$, thus
\begin{equation}\label{gamma-u}
\gm(u)=u\m=\lb\m a_{11}^{-k}a_{22}^{-l}.
\end{equation}
By \cref{*-from-gamma} \cref{*-from-gamma3}, \cref{gamma-a_12-u,gamma-u} it follows that
\begin{align*}
a_{12} & = (S\circ\gm)^2(a_{12})=(S\circ\gm\circ S)(ua_{12})=(S\circ\gm)(S(a_{12})S(u))=(S\circ\gm)(-qz\m a_{12}\lb a_{11}^{-k}a_{22}^{-l})\\
       & = -\ol q\ol\lb(S\circ\gm)(z\m a_{12}a_{11}^{-k}a_{22}^{-l})= -\ol q\ol\lb(S\circ\gm)(z\m a_{12}\lb\gm(u))\\
       & = -\ol q\ol\lb^2(S\circ\gm)(z\m a_{12}\gm(u))=-\ol q\ol\lb^2S(\gm(z\m)ua_{12}u)\\
       & = -\ol q\ol\lb^2S(u)S(a_{12})S(u)S(\gm(z\m))\\
       & = -\ol q\ol\lb^2\lb a_{11}^{-k}a_{22}^{-l}(-qz\m a_{12})\lb a_{11}^{-k}a_{22}^{-l}\gm(S\m(z\m))\\
       & = \ol qq\ol\lb^2\lb^2 a_{11}^{-k}a_{22}^{-l} a_{12} a_{11}^{-k}a_{22}^{-l}z\m \gm(z)\\
       & = a_{12}\ol qq^{1-l+k}(\ol\lb\lb)^2 a_{11}^{-2k}a_{22}^{-2l}z\m \gm(z).
\end{align*}
Thus, $\gm(z)={\ol q}\m q^{l-k-1}(\ol\lb\lb)^{-2} a_{11}^{2k}a_{22}^{2l}z={\ol q}\m q^{l-k-1}(\ol\lb\lb)^{-2} a_{11}^{2k+1}a_{22}^{2l+1}$. Since $\gm(z)\in Z(UT_q(2))$, then $k=l$ by \cref{center_UT_q(n)} and so 
\begin{equation}\label{gamma-det}
    \gm(z)=({\ol q q)}\m(\ol\lb\lb)^{-2} z^{2k+1}.
\end{equation}
Moreover, by \cref{gamma-a_12-u},
\begin{equation}\label{u}
    u=\lb z^k.
\end{equation}
It follows from \cref{gamma-u,gamma-det,u} that $\lb\m z^{-k}=u\m=\gm(u)=\ol\lb\gm(z)^k=\ol\lb ({\ol q q)}^{-k}(\ol\lb\lb)^{-2k}z^{2k^2+k}$, that is, $z^{2k^2+2k}=({\ol q q)}^{k}(\ol\lb\lb)^{2k-1}$. So we must have 
\begin{equation}\label{kqlambda}
2k(k+1)=0 \quad \text{and} \quad ({\ol q q)}^{k}(\ol\lb\lb)^{2k-1}=1.
\end{equation}

\textit{Case 1:} $k=0$. By \cref{kqlambda}, $\ol\lb=\lb\m$ and by \cref{u}, $u=\lb$. Thus, $\gm(z)=({\ol q q)}\m z$, by \cref{gamma-det}. Hence we have by \cref{*-from-gamma} \cref{*-from-gamma2}
\begin{align*}
1 & =\ol 1=\ol 1\cdot\ol 1=\ol{\ve(a_{11})}\;\ol{\ve(a_{22})}=\ol{\ve(a_{11})\ve(a_{22})}=\ol{\ve(a_{11}a_{22})}=\ol{\ve(z)}=(\ve\circ \gm)(z)\\
  & = \ve(({\ol q q)}\m z)=({\ol q q)}\m\ve(z)=({\ol q q)}\m\ve(a_{11})\ve(a_{22})=({\ol q q)}\m.
\end{align*}
Therefore, $\ol q=q\m$ and
\begin{equation}\label{gamma-a12-det-caso1}
    \gm(a_{12})=\lb a_{12} \quad \text{and} \quad \gm(z)=z.
\end{equation}
Thus, by \cref{gamma-a_11-a_22}, $a_{11}a_{22}=z=\gm(z)=\gm(a_{11})\gm(a_{22})=a_{11}^{k_1+l_1}a_{22}^{k_2+l_2}$ and so
\begin{equation}\label{ls=ks-caso1}
    l_1=1-k_1 \quad \text{and} \quad l_2=1-k_2.
\end{equation}
It follows from \cref{gamma-a_11-a_22,ls=ks-caso1} that
\begin{equation}\label{gamma-a_11-a_22-caso1}
     \gm(a_{11})=a_{11}^{k_1}a_{22}^{k_2}, \quad \gm(a_{22})=a_{11}^{1-k_1}a_{22}^{1-k_2}.
 \end{equation}
By \cref{gamma-a12-det-caso1,gamma-a_11-a_22-caso1} we have
\begin{align*}
(\tau\circ(\gm\ot\gm)\circ\Dl)(a_{12}) & = (\tau\circ(\gm\ot\gm))(a_{11}\ot a_{12}+a_{12}\ot a_{22})=\gm(a_{12})\ot\gm(a_{11})+\gm(a_{22})\ot\gm(a_{12})\\
 & = \lb(a_{12}\ot a_{11}^{k_1}a_{22}^{k_2}+a_{11}^{1-k_1}a_{22}^{1-k_2}\ot a_{12}),\\
 (\Dl\circ \gm)(a_{12}) & = \Dl(\lb a_{12})=\lb\Dl(a_{12})=\lb(a_{11}\ot a_{12}+a_{12}\ot a_{22}).
\end{align*}
It follows from \cref{*-from-gamma} \cref{*-from-gamma1} that $k_1=0$ and $k_2=1$. Thus, by \cref{gamma-a_11-a_22-caso1},
$$\gm(a_{11})=a_{22}, \quad \gm(a_{22})=a_{11}.$$
Therefore, in this case, we obtain $\gm$ as in \cref{gamma_1}.

\textit{Case 2:} $k=-1$. By \cref{kqlambda}, $(\ol qq)(\ol\lb\lb)^3=1$ and by \cref{u}, $u=\lb z\m$. Thus, $\gm(z)=\ol\lb\lb z\m$, by \cref{gamma-det}. Hence, we have by \cref{*-from-gamma} \cref{*-from-gamma2}
\begin{align*}
1=\ol{\ve(z)}=(\ve\circ \gm)(z)=\ve(\ol\lb\lb z\m)=\ol\lb\lb\ve(z)\m=\ol\lb\lb(\ve(a_{11})\ve(a_{22}))\m=\ol\lb\lb.
\end{align*}
Therefore, $\ol\lb=\lb\m$ and $\ol q=q\m$. Thus, 
\begin{equation}\label{gamma-a12-det-caso2}
    \gm(a_{12})=\lb z\m a_{12} \quad \text{and} \quad \gm(z)=z\m.
\end{equation}
Thus, by \cref{gamma-a_11-a_22}, $a_{11}^{-1}a_{22}^{-1}=z\m=\gm(z)=\gm(a_{11})\gm(a_{22})=a_{11}^{k_1+l_1}a_{22}^{k_2+l_2}$ and so
\begin{equation}\label{ls=ks-caso2}
    l_1=-1-k_1 \quad \text{and} \quad l_2=-1-k_2.
\end{equation}
It follows from \cref{gamma-a_11-a_22,ls=ks-caso2} that
\begin{equation}\label{gamma-a_11-a_22-caso2}
     \gm(a_{11})=a_{11}^{k_1}a_{22}^{k_2}, \quad \gm(a_{22})=a_{11}^{-1-k_1}a_{22}^{-1-k_2}.
 \end{equation}
By \cref{gamma-a12-det-caso2,gamma-a_11-a_22-caso2} we have
\begin{align*}
(\tau\circ(\gm\ot\gm)\circ\Dl)(a_{12}) & = (\tau\circ(\gm\ot\gm))(a_{11}\ot a_{12}+a_{12}\ot a_{22})=\gm(a_{12})\ot\gm(a_{11})+\gm(a_{22})\ot\gm(a_{12})\\
 & = \lb(z\m a_{12}\ot a_{11}^{k_1}a_{22}^{k_2}+a_{11}^{-1-k_1}a_{22}^{-1-k_2}\ot z\m a_{12}),\\
(\Dl\circ \gm)(a_{12}) & = \Dl(\lb z\m a_{12})=\lb\Dl(z)\m\Dl(a_{12})= \lb(z\m\ot z\m)(a_{11}\ot a_{12}+a_{12}\ot a_{22})\\
 & = \lb(a\m_{22}\ot z\m a_{12}+z\m a_{12}\ot a\m_{11}).
\end{align*}
It follows that $k_1=-1$ and $k_2=0$, by \cref{*-from-gamma} \cref{*-from-gamma1}. Thus, by \cref{gamma-a_11-a_22-caso2},
$$\gm(a_{11})=a_{11}^{-1}, \quad \gm(a_{22})=a_{22}^{-1}.$$
Therefore, in this case, we obtain $\gm$ as in \cref{gamma_2}.
\end{proof}

\begin{corollary}\label{necessary-Hopf-*}
Assume that $q$ is not a root of unity. If there exists a Hopf $\ast$-algebra structure on $UT_q(2)$, then $q$ is unitary. In this case, $\ast$ is given by \cref{H_1} or \cref{H_2}, for some unitary $\lb\in K^*$.
\end{corollary}
\begin{proof}
It follows directly from \cref{*-from-gamma,there_exist_gamma_iff}. 
\end{proof}

\begin{theorem}\label{teo-Hopf-UTq2}
Suppose that $q$ is not a root of unity. There exists a Hopf $\ast$-algebra structure on $UT_q(2)$ if and only if $q$ is unitary. In this case, such structures are given by \cref{H_1,H_2}
for any unitary $\lb\in K^*$. Furthermore,
\begin{enumerate}
    \item\label{H_lb_1^1-ncong-H_lb_2^2} $H_{\lb_1}^1\not\cong H_{\lb_2}^2$ for any unitary $\lb_i\in K^*$, $i=1,2$;
    \item\label{H_lb_1^i-cong-H_lb_2^i} $H_{\lb_1}^1\cong H_{\lb_2}^1$ if and only if $H_{\lb_1}^2\cong H_{\lb_2}^2$ if and only if there exists $\mu\in K^*$ such that $\lb_1=\overline\mu \mu\m\lb_2$. 
\end{enumerate} 
\end{theorem}
\begin{proof}
The first statement follows directly from \cref{sufficient-Hopf-*,necessary-Hopf-*}. 

\cref{H_lb_1^1-ncong-H_lb_2^2} Assume that there is an isomorphism of Hopf $*$-algebras $\vf:H_{\lb_1}^1\to H_{\lb_2}^2$. In particular, $\vf\in\HAut(UT_q(2))$. By \cref{Hopf-aut-UT_q(2)}, for all $i=1,2$ we have $\vf(a_{ii})=z^ja_{ii}$ with $z=\de$ and $j\in\{-1,0\}$. Hence, $\vf(a_{11}^*)=\vf(a_{22}^{-1})=z^{-j}a_{22}^{-1}$ and $\vf(a_{11})^*=a_{11}^*(z^j)^*=a_{11}z^j$, a contradiction. 

\cref{H_lb_1^i-cong-H_lb_2^i} By \cref{Hopf-aut-UT_q(2)} any $\vf\in\HAut(UT_q(2))$ is of the form $\vf(a_{ii})=z^ja_{ii}$, $i=1,2$, and $\vf(a_{12})=\mu z^ja_{12}$ for $z=\de$, $j\in\{-1,0\}$ and $\mu\in K^*$. Then $\vf$ is a Hopf $*$-algebra isomorphism from $H_{\lb_1}^1$ to $H_{\lb_2}^1$ if and only if $-\lb_1q\mu z^{-j-1}a_{12}=-\overline\mu\lb_2 qz^{-j-1}a_{12}\iff\lb_1=\overline\mu \mu\m\lb_2$. Analogously, $\vf$ is a Hopf $*$-algebra isomorphism from $H_{\lb_1}^2$ to $H_{\lb_2}^2$ if and only if $-\lb_1q\mu z^ja_{12}=-q\overline\mu z^j\lb_2 a_{12}\iff\lb_1=\overline\mu \mu\m\lb_2$.
\end{proof}

\begin{corollary}\label{complex-UTqn}
Assume that $q$ is unitary and not a root of unity. Then there are exactly two Hopf $\ast$-algebra structures on $UT_q(2)$, up to isomorphism, if and only if for each unitary $\lb\in K^*$ there exists $\mu\in K^*$ such that $\lb=\overline\mu \mu\m$. In particular, this is the case for $K=\CC$ and $\overline{\phantom{c}}:\CC\to\CC$ being the complex conjugation.
\end{corollary}

\subsection{The Hopf $\ast$-algebra $ST_q(2)$}

\begin{lemma}\label{there_exist_gamma_iff_ST}
Suppose that $q\neq 1$. There exists an antilinear morphism $\gm: ST_q(2)\to ST_q(2)$ that satisfies \cref{*-from-gamma1,*-from-gamma2,*-from-gamma3} of \cref{*-from-gamma} if and only if $q$ is unitary. In this case, such maps $\gm$ are given by
\begin{equation}\label{gamma_ST}
    \gm(a_{11})=a\m_{11}, \quad  \gm(a_{12})=\lb a_{12},
\end{equation}
where $\lb$ is an arbitrary unitary element of $K^*$.
\end{lemma}
\begin{proof}
Suppose that there exists an antilinear morphism $\gm: ST_q(2)\to ST_q(2)$ that satisfies \cref{*-from-gamma1,*-from-gamma2,*-from-gamma3} of \cref{*-from-gamma}. Since $a_{11}$ is a unit in $ST_q(2)$, then, by \cref{units-ST_q(2)}, $\gm(a_{11})=\lb_{11}a_{11}^{k_1}$ with $\lb_{11}\in K^*$ and $k_1\in \ZZ$. However, by \cref{*-from-gamma} \cref{*-from-gamma2}, we have
$$1=\ol 1=\ol{\ve(a_{11})}=(\ve\circ \gm)(a_{11})=\ve(\lb_{11}a_{11}^{k_1})=\lb_{11}\ve(a_{11})^{k_1}=\lb_{11}.$$
Therefore, 
 \begin{equation}\label{gamma-a_11_ST}
     \gm(a_{11})=a_{11}^{k_1}.
 \end{equation}
Now, by \cref{units-ST_q(2),L:a12-fixed-by-antilinear-autos}, 
\begin{equation}\label{gamma-a_12_ST}
    \gm(a_{12})=\lb a_{11}^ka_{12}
\end{equation}
with $\lambda\in K^*$ and $k\in\ZZ$. By \cref{*-from-gamma} \cref{*-from-gamma3}, \cref{gamma-a_11_ST,gamma-a_12_ST},
$$a_{12}=\gm^2(a_{12})=\gm(\lb a_{11}^ka_{12})=\ol\lb\gm(a_{11})^k\gm(a_{12})=\ol\lb a_{11}^{k_1k}\lb a_{11}^ka_{12}=\ol\lb\lb a_{11}^{k(k_1+1)}a_{12},$$ 
thus
\begin{equation}\label{kk_1lambda}
k(k_1+1)=0 \quad \text{and} \quad \ol\lb\lb=1.
\end{equation}

\textit{Case 1:} $k=0$. By \cref{gamma-a_12_ST}, $\gm(a_{12})=\lb a_{12}$. Thus, by \cref{*-from-gamma} \cref{*-from-gamma3} and \cref{kk_1lambda},
\begin{align*}
a_{12}  = (S\circ\gm)^2(a_{12})=(S\circ\gm\circ S)(\lb a_{12})=\ol\lb(S\circ\gm)(-q a_{12})=-\ol\lb \ol qS(\lb a_{12})= -\ol\lb\ol q\lb (-qa_{12})=\ol q qa_{12},
\end{align*}
therefore $\ol q=q\m$. We have
\begin{align*}
(\tau\circ(\gm\ot\gm)\circ\Dl)(a_{12}) & = (\tau\circ(\gm\ot\gm))(a_{11}\ot a_{12}+a_{12}\ot a\m_{11})=\gm(a_{12})\ot\gm(a_{11})+\gm(a_{11})\m\ot\gm(a_{12})\\
 & = \lb(a_{12}\ot a_{11}^{k_1}+a_{11}^{-k_1}\ot a_{12}),\\
 (\Dl\circ \gm)(a_{12}) & = \Dl(\lb a_{12})=\lb\Dl(a_{12})=\lb(a_{11}\ot a_{12}+a_{12}\ot a\m_{11}).
\end{align*}
It follows from \cref{*-from-gamma} \cref{*-from-gamma1} that $k_1=-1$.

\textit{Case 2:} $k_1=-1$. By \cref{gamma-a_11_ST}, $\gm(a_{11})=a\m_{11}$. Thus, by \cref{*-from-gamma} \cref{*-from-gamma3}, \cref{kk_1lambda,{gamma-a_12_ST}},
\begin{align*}
a_{12} & = (S\circ\gm)^2(a_{12})=(S\circ\gm\circ S)(\lb a_{11}^ka_{12})=\ol\lb(S\circ\gm)(S(a_{12})S(a_{11})^k) =\ol\lb(S\circ\gm)(-q a_{12}a_{11}^{-k})\\
       & = -\ol\lb \ol qS(\gm(a_{12})\gm(a_{11})^{-k})=-\ol\lb \ol qS(\lb a_{11}^ka_{12}a_{11}^k)=-\ol\lb\ol q\lb S(q^k a_{11}^{2k}a_{12})=-\ol qq^kS(a_{12})S(a_{11})^{2k}\\
       & = -\ol qq^k(-qa_{12})a_{11}^{-2k}=\ol q q^{k+1}a_{12}a_{11}^{-2k}.
\end{align*}
So we must have $k=0$ and $\ol q=q\m$. 

Therefore, in either case, $\ol q=q\m$ and \cref{gamma_ST} holds, by \cref{gamma-a_11_ST,gamma-a_12_ST}.

Conversely, suppose that $\ol q=q\m$ and let $\lb\in K^*$ such that $\ol\lb=\lb\m$. By \cref{sufficient-gamma}, there exists an antilinear automorphism $\gm: UT_q(2)\to UT_q(2)$ that satisfies \cref{gamma_1}. Since $\gm(\de)=\de$, then $\gm((\de-1))=(\de-1)$. Thus, $\gm$ induces an antilinear automorphism (which will also be denoted by) $\gm: ST_q(2)\to ST_q(2)$ that satisfies \cref{gamma_ST}. Analogously to what was done in the proof of \cref{sufficient-gamma}, it can be shown that $\gm: ST_q(2)\to ST_q(2)$ satisfies \cref{*-from-gamma1,*-from-gamma2,*-from-gamma3} of \cref{*-from-gamma}.    
\end{proof}

\begin{theorem}\label{teo-Hopf-STq2}
Suppose that $q\neq 1$. There exists a Hopf $\ast$-algebra structure on $ST_q(2)$ if and only if $q$ is unitary. In this case, such structures are given by
\begin{equation*}
    H_\lb : \quad a_{11}^* = a_{11}, \quad a_{12}^* = -\lb q a_{12},
\end{equation*}
where $\lb$ is an arbitrary unitary element of $K^*$. Moreover, whenever $q$ is not a root of unity, $H_{\lb_1}\cong H_{\lb_2}$ if and only if there exists $\mu\in K^*$ such that $\lb_1=\overline\mu \mu\m\lb_2$. 
\end{theorem}
\begin{proof}
The first statement follows directly from \cref{*-from-gamma,there_exist_gamma_iff_ST}.

Now, suppose $q$ is not a root of unity. By \cref{Hopf-aut-ST_q(2)}, any Hopf algebra automorphism $\vf$ of $ST_q(2)$ is of the form $\vf(a_{ii})=a_{ii}$ for $i=1,2$, and $\vf(a_{12})=\mu a_{12}$ for some $\mu\in K^*$. Therefore, $H_{\lb_1}$ and $H_{\lb_2}$ are isomorphic if and only if there exists $\mu\in K^*$ such that $-\lb_1q\mu a_{12}=-\overline\mu\lb_2 q a_{12}\Leftrightarrow  \lb=\overline\mu \mu\m$.
\end{proof}

\begin{corollary}\label{complex-STqn}
Assume that $q$ is unitary and not a root of unity. Then there are only one Hopf $\ast$-algebra structure on $ST_q(2)$, up to isomorphism, if and only if for each unitary $\lb\in K^*$ there exists $\mu\in K^*$ such that $\lb=\overline\mu \mu\m$. In particular, this is the case for $K=\CC$ and $\overline{\phantom{c}}:\CC\to\CC$ being the complex conjugation.
\end{corollary}

		\section*{Acknowledgments}

        The authors declare that no artificial intelligence (AI) tools were used to obtain or develop the mathematical results presented in this paper. The ReasLab platform and Claude (Anthropic) were used to assist in revising the manuscript, ChatGPT (OpenAI) assisted in drafting the introduction and abstract, and Gemini (Google) helped to solve some compilation issues. 
        
        The authors thank Eliezer Batista and Samuel Lopes for useful ideas that motivated this work. 
	
\bibliography{bibl}{}

@Book{Kassel,
 Author = {Kassel, Christian},
 Title = {Quantum groups},
 FSeries = {Graduate Texts in Mathematics},
 Series = {Grad. Texts Math.},
 ISSN = {0072-5285},
 Volume = {155},
 ISBN = {0-387-94370-6},
 Year = {1995},
 Publisher = {New York, NY: Springer-Verlag}
}

@Article{Alev-Chamarie,
 Author = {Alev, J. and Chamarie, M.},
 Title = {Dérivations et automorphismes de quelques algèbres quantiques},
 FJournal = {Communications in Algebra},
 Journal = {Commun. Algebra},
 ISSN = {0092-7872},
 Volume = {20},
 Number = {6},
 Pages = {1787--1802},
 Year = {1992}
}

@misc{Faddeev-Reshetikhin-Takhtadzhan89,
 author = {Faddeev, L. D. and Reshetikhin, N. Yu. and Takhtadzhan, L. A.},
 title = {Quantization of {Lie} groups and {Lie} algebras},
 year = {1989},
 language = {English},
 howpublished = {Algebraic analysis, {Pap}. {Dedicated} to {Prof}. {Mikio} {Sato} on the {Occas}. of his {Sixtieth} {Birthday}, {Vol}. 1, 129--139}
}

@book{Brown-Goodearl,
 author = {Brown, Ken A. and Goodearl, Ken R.},
 title = {Lectures on algebraic quantum groups},
 fseries = {Advanced Courses in Mathematics -- CRM Barcelona},
 series = {Adv. Courses in Math. -- CRM Barc.},
 issn = {2297-0304},
 isbn = {3-7643-6714-8},
 year = {2002},
 publisher = {Basel: Birkh{\"a}user}
}

@book{Cohn-Skew,
 author = {Cohn, P. M.},
 title = {Skew fields. {Theory} of general division rings.},
 edition = {Paperback reprint of the hardback edition 1995},
 fseries = {Encyclopedia of Mathematics and Its Applications},
 series = {Encycl. Math. Appl.},
 issn = {0953-4806},
 volume = {57},
 isbn = {978-0-521-06294-7},
 year = {2008},
 publisher = {Cambridge: Cambridge University Press}
}

@article{Takeuchi90,
    AUTHOR = {Takeuchi, M.},
     TITLE = {A two-parameter quantization of {${\rm GL}(n)$} (summary)},
   JOURNAL = {Proc. Japan Acad. Ser. A Math. Sci.},
  FJOURNAL = {Japan Academy. Proceedings. Series A. Mathematical Sciences},
    VOLUME = {66},
      YEAR = {1990},
    NUMBER = {5},
     PAGES = {112--114},
      ISSN = {0386-2194},
   MRCLASS = {16W30 (17B37 20F05)},
  MRNUMBER = {1065785},
MRREVIEWER = {Richard\ Dipper},
       URL = {http://projecteuclid.org/euclid.pja/1195512514},
}

@book {Lam_LMR,
    AUTHOR = {Lam, T. Y.},
     TITLE = {Lectures on modules and rings},
    SERIES = {Graduate Texts in Mathematics},
    VOLUME = {189},
 PUBLISHER = {Springer-Verlag, New York},
      YEAR = {1999},
     PAGES = {xxiv+557},
      ISBN = {0-387-98428-3},
   MRCLASS = {16-01},
  MRNUMBER = {1653294},
MRREVIEWER = {Jonathan\ Golan},
       DOI = {10.1007/978-1-4612-0525-8},
       URL = {https://doi.org/10.1007/978-1-4612-0525-8},
}

@article{FKLS,
	author = "Fornaroli, {\'E}rica Z. and Khrypchenko, Mykola and Lopes, Samuel A. and Santulo Jr., Ednei A.",
	journal = "\href{https://arxiv.org/abs/2512.19664}{\tt arXiv:2512.19664v3}",
	title = "{Quantum upper triangular matrix algebras}",
	year = "2026"
}

@Article{LLO25pr,
 Author = {Launois, Stéphane and Lopes, Samuel A. and Oppong, Isaac},
 Title = {Derivations and {H}ochschild cohomology of quantum nilpotent algebras},
 Journal = {\href{https://arxiv.org/abs/2505.06205}{\tt arXiv:2505.06205}},
 Year = {2025}
}

@article{OP95,
	author = {Osborn, J. Marshall and Passman, D. S.},
	journal = {J. Algebra},
	number = {2},
	pages = {417--448},
	title = {Derivations of skew polynomial rings},
	volume = {176},
	year = {1995}}
\bibliographystyle{acm}
		
	\end{document}